\documentclass[12pt]{amsart}
\usepackage{lmodern,amsmath,amssymb,amsthm,mathtools}
\usepackage[letterpaper,textwidth=6in,textheight=9in,centering]{geometry}
\usepackage[hidelinks]{hyperref}

\hypersetup{pdftitle={Smooth Compactification and Sharp Topological Bounds for Complete Euclidean Immersions with finite total curvature}}
\newtheorem{theorem}{Theorem}[section]
\newtheorem{proposition}[theorem]{Proposition}
\newtheorem{lemma}[theorem]{Lemma}
\newtheorem{corollary}[theorem]{Corollary}
\theoremstyle{definition}
\newtheorem{definition}[theorem]{Definition}
\theoremstyle{remark}
\newtheorem{remark}[theorem]{Remark}
\numberwithin{equation}{section}
\newcommand{\R}{\mathbb R}
\newcommand{\Sph}{\mathbb S}
\newcommand{\Ztwo}{\mathbb{Z}_2}
\newcommand{\dd}{\,\mathrm d}
\newcommand{\Hm}{\mathbf H}
\DeclareMathOperator{\Vol}{Vol}
\DeclareMathOperator{\ind}{ind}
\DeclareMathOperator{\Id}{Id}
\DeclareMathOperator{\sech}{sech}
\DeclareMathOperator{\tr}{tr}
\DeclareMathOperator{\arcosh}{arcosh}
\DeclareMathOperator{\arsinh}{arsinh}
\DeclareMathOperator{\Hess}{Hess}
\DeclareMathOperator{\spt}{spt}
\DeclareMathOperator{\rank}{rank}
\DeclareMathOperator{\divg}{div}
\title[Finite total curvature Euclidean Immersions]
{Smooth Compactification and Sharp Topological Bounds for Complete Euclidean Immersions with finite total curvature}
\author{Jiuru Zhou}
\address{School of Mathematics, Yangzhou University, Yangzhou, 225002, China}
\email{zhoujiuru@yzu.edu.cn}
\thanks{Partially supported by
	NSFC Grants 12171417.}
\begin{document}
	
\begin{abstract}
	For a complete connected noncompact immersion $F:M^n\to\R^{n+p}$, where $n\ge3$ and $p\ge1$,
	we show that if the total curvature $\int_M|A|^n\dd v_g$ is finite,
	then the intrinsic and extrinsic distances from a fixed point are
	asymptotic and $F$ is proper. Moreover, $M$ is diffeomorphic to a
	closed smooth manifold with finitely many points removed, one for each
	end.
	We also prove that for any field $\mathbb K$,
	\[
	\begin{aligned}
		\int_M|A|^n\dd v_g\ge{}&n^{n/2}\Vol(\Sph^n)\bigg(e(M)-1+
		\rank\pi_1(M)+\frac12\sum_{j=2}^{n-2}
		\dim_{\mathbb K}H_j(M;\mathbb K)\bigg),
	\end{aligned}
	\]
	where $e(M)=e$ is the number of ends and $\rank\pi_1(M)$ is the
	minimum number of generators of the fundamental group of $M$.
	Equality holds if and only if the immersion is an affine plane or a rotational hypersurface
	with catenary profile in an affine $(n+1)$-plane.
\end{abstract}
\maketitle

\section{Introduction}
Relations between geometry and topology are central problems in differential
geometry. Let
$F:(M^n,g)\longrightarrow\R^{n+p}$ be a smooth isometric immersion, and
denote by $A$ and $H=\frac1n\tr_g A$ the second fundamental form and the
mean curvature vector of the immersion, respectively. We say that $F$
has finite total curvature if
\[
\int_M |A|^n\dd v_g<\infty.
\]
The relation between this integral and the number of ends $e(M)$ of $M$
has been studied by many authors.

In dimension two, for a complete oriented noncompact minimal surface
of finite total curvature, the Chern--Osserman inequality
\cite{ChernOsserman} says that
\[
\frac{1}{2\pi}\int_M K\dd v_g\le\chi(M)-e(M).
\]
Since $2K=-|A|^2$ and $\chi(M)\le2-e(M)$, one gets
$8\pi(e(M)-1)\le\int_M|A|^2\dd v_g$. In fact this inequality holds
without the assumption of minimality. To see this, recall that the
Gauss equation gives $2|K|\le |A|^2$ for an immersed surface. Thus,
by Huber's theorem~\cite{Huber}, a complete surface with finite
$\int_M|A|^2\dd v_g$ is of finite topological type. For a complete
oriented surface in $\R^3$ with this curvature bound, White
\cite[Theorem~3]{White} proved that an end on which the Gaussian curvature
has a fixed sign is properly immersed and that the Gauss map extends
continuously across its puncture. M\"uller and
\v{S}ver\'ak~\cite[Corollary~4.2.5]{MullerSverak} showed
that the immersion of such an oriented surface is proper, that the
intrinsic and extrinsic distances from a fixed point are asymptotic,
and that
\[
\int_M K\dd v_g=2\pi\left(\chi(M)-\sum_{i=1}^{e(M)}m_i\right),
\]
where $m_i\ge1$ is the multiplicity of the $i$-th end. It follows that
\begin{equation}\label{eq:surface-number-of-ends}
	\int_M|A|^2\dd v_g
	\ge-2\int_M K\dd v_g
	\ge4\pi(e(M)-\chi(M))
	\ge8\pi(e(M)-1).
\end{equation}
Equality is attained by an affine plane and the classical catenoid.

In view of these results in dimension two, we focus on the
higher-dimensional case. Unless explicitly stated otherwise, we assume
throughout the paper that $n\ge3$ and $p\ge1$.

For higher-dimensional minimal submanifolds of Euclidean space,
Anderson~\cite{Anderson} proved that the finiteness of
$\int_M|A|^n\dd v_g$ implies properness and finite topological type;
see also Ding and Zhang~\cite[Theorem~3.2]{DingZhang} for the geometry
of the ends in the minimal case. Ni~\cite[Theorem~B]{Ni} showed that
a complete connected minimal submanifold of dimension $n\ge3$ has
only one end provided its total curvature is bounded by a sufficiently small constant $C(n)$.
The sharp inequality in the minimal case was obtained by
Zhou~\cite{ZhouSignature}:
\[
\int_M |A|^n\dd v_g\ge
\frac{[n(n-1)]^{n/2}}{n-1}\Vol(\Sph^n)(e(M)-1).
\]
Equality is attained by an affine plane and the minimal $n$-catenoid.

It is natural to consider similar questions for submanifolds which
are not necessarily minimal. Bessa, Jorge and Montenegro
\cite[Theorem~1.1]{BessaJorgeMontenegro} proved properness and finite
topological type under the assumption
\[
\limsup_{d_g(o,x)\to\infty}d_g(o,x)|A(x)|<1.
\]
They asked in \cite[p.~727]{BessaJorgeMontenegro} whether the same
conclusions hold if one assumes only that $\int_M|A|^n\dd v_g$ is
finite. For complete orientable hypersurfaces, do Carmo and Elbert
\cite[Theorem~1.1]{DoCarmoElbert} proved properness and smooth
compactification by finitely many points under the weighted Sobolev
condition $|A|\in W^{1,q}_{-1}(M)$ for some $q>n$, which controls
weighted integrals of $|A|$ and $\nabla|A|$. If the Gauss--Kronecker
curvature has a fixed sign near
each puncture, they also proved that the Gauss map extends continuously
there. In this paper we show that the assumption of finite total curvature is
indeed sufficient for properness and finite topological type. In fact, we
obtain a smooth compactification by finitely many points in arbitrary
codimension, as well as the asymptotic distance formula of M\"uller and
\v{S}ver\'ak in higher dimensions. Our first result is the following
theorem, which answers the question of Bessa, Jorge and Montenegro for
$n\ge3$.

\begin{theorem}\label{thm:proper}
	Let $F:(M^n,g)\to\R^{n+p}$ be a smooth isometric immersion of a complete
	connected noncompact manifold without boundary, where $n\ge3$ and $p\ge1$.
	If $\int_M|A|^n\dd v_g<\infty$, then for every $o\in M$,
	\begin{equation}\label{eq:chord-ratio}
		\lim_{d_g(o,x)\to\infty}\frac{|F(x)-F(o)|}{d_g(o,x)}=1.
	\end{equation}
	In particular, $F$ is proper. Moreover, $M$ has finitely many ends, say
	$e=e(M)$, and there exist a closed connected smooth $n$-manifold
	$\widehat M$ and distinct points $q_1,\ldots,q_e\in\widehat M$ such that
	\begin{equation}\label{eq:compactification}
		M\cong_{\mathrm{diff}}\widehat M\setminus\{q_1,\ldots,q_e\}.
	\end{equation}
	In particular, each end of $M$ has a neighborhood diffeomorphic to
	$\Sph^{n-1}\times(0,\infty)$.
\end{theorem}

Our next aim is to estimate the number of ends and the topology of $M$
in terms of $\int_M|A|^n\dd v_g$. For compact immersed manifolds,
Chern--Lashof theory relates the total absolute curvature to the Betti
numbers through the critical points of height functions; see
\cite{CL,ShiohamaXu,Vlachos}. For related results on noncompact manifolds,
we refer to van Gemmeren~\cite{VanGemmeren1996,VanGemmeren1998}. Since the
immersion in Theorem~\ref{thm:proper} is proper, the sublevel sets of
$\frac12|F-y|^2$ are compact for each $y\in\R^{n+p}$. By applying Morse
theory to these sets and integrating with respect to $y$, we obtain an
indexwise Chern--Lashof inequality (Proposition~\ref{prop:index}).

Moreover, by Theorem~\ref{thm:proper}, each end of $M$ has a neighborhood
diffeomorphic to $\Sph^{n-1}\times(0,\infty)$, which is simply connected
since $n\ge3$. Considering the handle decomposition of a compact
Morse sublevel set in the reverse order, we show that its number of
handles of index $n-1$ controls not only the number of ends but also the
minimum number of generators of the fundamental group of $M$.

For convenience, denote by $\rank\pi_1(M)$ the minimum number of
generators of the fundamental group $\pi_1(M)$. We use
ordinary singular homology and have the following result.

\begin{theorem}\label{thm:main}
	Let $F:(M^n,g)\to\R^{n+p}$ be as in Theorem~\ref{thm:proper}, with
	$\int_M|A|^n\dd v_g<\infty$. Then, for any field $\mathbb K$,
	\begin{equation}\label{eq:topological-energy}
			\frac{1}{n^{n/2}\Vol(\Sph^n)}\int_M|A|^n\dd v_g
			\geq e(M)-1+\rank\pi_1(M)
			+\frac12\sum_{j=2}^{n-2}\dim_{\mathbb K}H_j(M;\mathbb K),
	\end{equation}
	where the sum is understood to be zero for $n=3$. In particular,
	\begin{equation}\label{eq:end}
		\int_M|A|^n\dd v_g\ge n^{n/2}\Vol(\Sph^n)(e(M)-1).
	\end{equation}
	Equality in  \eqref{eq:topological-energy},
	or equality in
	\eqref{eq:end}, holds if and only if one of the following is true:
	\begin{enumerate}
		\item $F$ is an affine $n$-plane.
		\item $F$ is the immersion in $\R^{n+1}\subseteq\R^{n+p}$ given by
		\begin{equation}\label{eq:model}
			F_a(t,\theta)=(a\cosh t\,\theta,at),\qquad
			(t,\theta)\in\R\times\Sph^{n-1},\quad a>0.
		\end{equation}
	\end{enumerate}
\end{theorem}

During the preparation of the current paper, we noted that
Zhang~\cite[Theorem~1.1]{ZhangTopology} obtained the inequality
\[
e(M)\le 1+C(n)\int_M|A|^n\dd v_g
\]
for general complete immersions by a heat-kernel method, where $C(n)$ is
a constant depending only on $n$. Here the constant in \eqref{eq:end}
is optimal, and our method of proof is different. We should also point
out that in the estimate for the Betti numbers in
\cite[Theorem~1.2]{ZhangTopology}, the ends are assumed to be
single-sheeted asymptotically planar graphs, whereas no such assumption
is made in Theorem~\ref{thm:main}. We refer also to
Fu and Li~\cite{FuLi} and Fu and Xu~\cite{FuXu} for related results
on the number of ends obtained by means of $L^2$ harmonic forms.

Finally we consider the optimality of \eqref{eq:topological-energy}
when both the number of ends and the minimum number of generators of
the fundamental group are prescribed. Except for the case of two
ends and trivial fundamental group, equality in the lower bound
cannot hold for immersions with at least two ends, by
Theorem~\ref{thm:main}. Nevertheless we have the following result.

\begin{theorem}\label{thm:prescribed}
	Let $e\ge2$ and $r\ge0$ be integers. Among the immersions of
	Theorem~\ref{thm:main} with $e(M)=e$ and $\rank\pi_1(M)=r$, one has
	\begin{equation}\label{eq:infimum}
		\inf\int_M|A|^n\dd v_g=n^{n/2}\Vol(\Sph^n)(e-1+r).
	\end{equation}
	It is attained if and only if $(e,r)=(2,0)$, in which case the
	minimizers are precisely the immersions \eqref{eq:model}, up to a
	reparametrization and a Euclidean motion. There is a family of complete
	properly embedded hypersurfaces
	$M_{e,r,L}\subset\R^{n+1}\subseteq\R^{n+p}$ with exactly $e$ planar ends
	and with fundamental group isomorphic to the free group on $r$ generators,
	such that
	\begin{equation}\label{eq:approximation}
		\begin{aligned}
			0<&\int_{M_{e,r,L}}|A|^n\dd v_g
			-n^{n/2}\Vol(\Sph^n)(e-1+r)\le C L^{-n}
		\end{aligned}
	\end{equation}
	for all sufficiently large $L$, where $C$ is independent of $L$.
\end{theorem}

In particular, taking $r=0$, we see that the lower bound in \eqref{eq:end}
is the infimum of $\int_M|A|^n\dd v_g$ for any prescribed number
of ends greater than one. Theorem~\ref{thm:prescribed} shows also
that the coefficients of $e(M)-1$ and $\rank\pi_1(M)$ in
\eqref{eq:topological-energy} are both optimal. It would be interesting
to determine the infimum for immersions with one end and nontrivial
fundamental group. We have not settled the optimality of the estimates
for the higher Betti numbers under additional topological constraints.

The paper is organized as follows. In Section~\ref{pr:section} we prove
the local volume and distance estimate, \eqref{eq:chord-ratio}, and
properness; the compactness arguments needed in this section are
given in the appendix. In the same section we show
that the ends of $M$ are finite in number and spherical, which gives the
smooth compactification in Theorem~\ref{thm:proper}, and we prove the
Gauss map extension for hypersurfaces. The indexwise Chern--Lashof inequality
is proved in Section~\ref{ix:section}. In Section~\ref{sec:lower} we
prove the curvature inequalities in Theorem~\ref{thm:main} and obtain
further estimates for the Betti numbers
(Proposition~\ref{prop:betti}). The equality case of
Theorem~\ref{thm:main} is proved in Section~\ref{sec:rigid}.
Section~\ref{sec:many} is devoted to the proof of
Theorem~\ref{thm:prescribed}.

\section{Properness and compactification}\label{pr:section}
In this section, we form several steps to prove Theorem \ref{thm:proper}. 
\subsection{Properness}
For the constant $\varepsilon_A$ in Allard's regularity theorem
(Theorem~\ref{thm:allard-reg}), we choose a fixed constant $\delta\in(0,1/4)$ such that
\begin{equation}\label{pr:delta}
	(1+\delta)(1-\delta)^{-n}<1+\varepsilon_A\le2 ,
\end{equation}

\begin{definition}\label{pr:good-def}
	Let $G:(M,g)\to\R^{n+p}$ be an isometric immersion and $z\in M$. We say that
	$s>0$ is a good radius at $z$ for $G$ if
	\begin{eqnarray}
		(1-\delta)\,\omega_n s^n
		&\leq&\Vol_g B_g(z,s)\le(1+\delta)\,\omega_n s^n,
		\label{pr:volume}\\
		|G(w)-G(z)|&\geq&(1-\delta)s
		\qquad\text{for every }w\in M\text{ with }d_g(z,w)=s.
		\label{pr:chord}
	\end{eqnarray}
	Otherwise $s$ is called a bad radius at $z$. The good-radius function is defined by
	\[
	\eta_G(z)=\inf\{s>0:\ s\text{ is a bad radius at }z\}\in(0,\infty].
	\]
	If there are no bad radii at $z$, we define $\eta_G(z)=\infty$.
\end{definition}

Note that 
\begin{equation}\label{pr:lip}
	|G(p)-G(q)|\le d_g(p,q)\qquad(p,q\in M).
\end{equation}

\begin{lemma}\label{pr:scaling}
	Let $G:(M,g)\to\R^{n+p}$ be an isometric immersion, $q\in M$ and $s>0$. Put
	\[
	\widetilde g=s^{-2}g,\qquad \widetilde G=s^{-1}\bigl(G-G(q)\bigr).
	\]
	Then $\widetilde G$ is an isometric immersion of $(M,\widetilde g)$, and
	\begin{equation}\label{pr:scale-rules}
		d_{\widetilde g}=s^{-1}d_g,\qquad
		|\widetilde A|_{\widetilde g}=s|A|_g,\qquad
		\dd v_{\widetilde g}=s^{-n}\dd v_g .
	\end{equation}
    Moreover,
	\begin{enumerate}
		\item for every measurable set $E\subseteq M$,
		\begin{equation}\label{pr:scale-inv}
			\int_E|\widetilde A|^n_{\widetilde g}\dd v_{\widetilde g}
			=\int_E|A|^n_g\dd v_g ;
		\end{equation}
		\item $\rho$ is a good radius at $z$ for $\widetilde G$ if and only if
		$s\rho$ is a good radius at $z$ for $G$; in particular
		$\eta_{\widetilde G}(z)=s^{-1}\eta_G(z)$.
	\end{enumerate}
\end{lemma}

\begin{proof}
	For (2), note that $B_{\widetilde g}(z,\rho)=B_g(z,s\rho)$ and that
	$d_{\widetilde g}(z,w)=\rho$ if and only if $d_g(z,w)=s\rho$. Moreover,
	\[
	\frac{\Vol_{\widetilde g}B_{\widetilde g}(z,\rho)}{\omega_n\rho^n}
	=\frac{\Vol_gB_g(z,s\rho)}{\omega_n(s\rho)^n},\qquad
	\frac{|\widetilde G(w)-\widetilde G(z)|}{\rho}
	=\frac{|G(w)-G(z)|}{s\rho}.
	\]
	Hence \eqref{pr:volume} and \eqref{pr:chord} hold for $(\widetilde G,\rho)$
	if and only if they hold for $(G,s\rho)$.
\end{proof}

\begin{lemma}\label{pr:small-radii}
	Let $G:(M,g)\to\R^{n+p}$ be an isometric immersion of a complete manifold and
	let $K\subseteq M$ be compact. Then $\inf_K\eta_G>0$.
\end{lemma}

\begin{proof}
	The injectivity radius of $g$ is strictly positive 
	on $K$, and
	\[
	\frac{\Vol_gB_g(x,s)}{\omega_ns^n}\longrightarrow1\qquad(s\to0)
	\quad\text{uniformly for }x\in K .
	\]
	So there is $s_1>0$ such that \eqref{pr:volume} holds for all $x\in K$ and
	$0<s<s_1$.
	
	Choose $K_1:=\{y\in M:~d_g(y,K)\leq 1\}$, it is compact. Put $\Lambda=\max\{\sup_{K_1}|A|,1\}$. Let $x\in K$,
	$0<s\le1$, and $w\in M$ with $d_g(x,w)=s$. Take a unit-speed minimizing
	geodesic $\gamma:[0,s]\to M$ from $x$ to $w$, and put $\alpha=G\circ\gamma$.
	Then $\gamma([0,s])\subseteq K_1$ and $|\alpha'|=1$. Since $\gamma$ is a
	geodesic, the Gauss formula gives
	\[
	\alpha''(t)=A\bigl(\dot\gamma(t),\dot\gamma(t)\bigr),\qquad
	|\alpha''(t)|\le\Lambda .
	\]
	Hence $|\alpha'(t)-\alpha'(0)|\le\Lambda t$, and
	\[
	\langle\alpha'(t),\alpha'(0)\rangle
	=1+\langle\alpha'(t)-\alpha'(0),\alpha'(0)\rangle
	\ge1-\Lambda t .
	\]
	Thus
	\begin{eqnarray}\label{pr:taylor}
		|G(w)-G(x)|&=&|\alpha(s)-\alpha(0)||\alpha'(0)|\\\nonumber
		&\geq&\langle\alpha(s)-\alpha(0),\alpha'(0)\rangle\\\nonumber
		&=&\int_0^s\langle\alpha'(t),\alpha'(0)\rangle\dd t
		\geq s-\frac{\Lambda}{2}s^2.\nonumber
	\end{eqnarray}
	If $s\le s_2=2\delta/\Lambda\ (\le1)$, the right-hand side of
	\eqref{pr:taylor} is at least $(1-\delta)s$, so \eqref{pr:chord} holds.
	
	Therefore every $0<s<\min\{s_1,s_2\}$ is good at every point of $K$, and
	$\inf_K\eta_G\ge\min\{s_1,s_2\}>0$.
\end{proof}

\begin{proposition}\label{pr:local-energy}
	There are $\varepsilon>0$ and $c\in(0,1)$, depending only on $n,p,\delta$,
	with the following property. Let $F:(M^n,g)\to\R^{n+p}$ be a smooth isometric
	immersion. If $x\in M$,
	$R>0$ and
	\begin{equation}\label{pr:small-energy}
		\int_{B_g(x,R)}|A|^n\dd v_g<\varepsilon ,
	\end{equation}
	then $\eta_F(x)\ge cR$. In particular, for every $0<s<cR$,
	\[
	\begin{aligned}
		(1-\delta)\omega_ns^n&\le\Vol_g B_g(x,s)\le(1+\delta)\omega_ns^n,\\
		|F(w)-F(x)|&\ge(1-\delta)s\qquad(d_g(x,w)=s).
	\end{aligned}
	\]
	For any fixed $\delta\in(0,1)$ the same conclusion follows by
	using a smaller distortion parameter satisfying \eqref{pr:delta}.
\end{proposition}

\begin{proof}
	We argue by contradiction.	
	Suppose that no pair $(\varepsilon,c)$ has the stated property. Then for
	$\varepsilon=c=1/i$, $i\ge2$, there are complete isometric immersions
	$F_i:(M_i,g_i)\to\R^{n+p}$ and balls $B_{g_i}(x_i,R_i)$ such that
	\begin{equation}\label{pr:counter}
		\int_{B_{g_i}(x_i,R_i)}|A_i|^n\dd v_{g_i}<\frac1i,\qquad
		\eta_i(x_i)<\frac{R_i}{i},
	\end{equation}
	where $A_i$ is the second fundamental form of $F_i$ and
	$\eta_i:=\eta_{F_i}$. The manifolds and the immersions may depend on
	$i$, since the estimate to be proved is uniform over all immersions.
	
	For the point $x_i$ in \eqref{pr:counter}, $\eta_i(x_i)$ need not equal to $\inf_{B_{g_i}(x_i,R_i)}\eta_i(z)$. For $z\in B_{g_i}(x_i,R_i)$ put
	\[
	e_i(z)=R_i-d_{g_i}(x_i,z)\in(0,R_i],\qquad
	\lambda_i=\inf_{z\in B_{g_i}(x_i,R_i)}\frac{\eta_i(z)}{e_i(z)} .
	\]
	By Lemma~\ref{pr:small-radii}, we have
	$m_i:=\inf_{\overline B_{g_i}(x_i,R_i)}\eta_i>0$. Since $e_i\le R_i$ and
	$e_i(x_i)=R_i$, \eqref{pr:counter} gives
	\begin{equation}\label{pr:lambda}
		0<\frac{m_i}{R_i}\le\lambda_i\le\frac{\eta_i(x_i)}{R_i}<\frac1i .
	\end{equation}
	Since $0<\lambda_i<\infty$, there exists $q_i\in B_{g_i}(x_i,R_i)$ with
	\begin{equation}\label{pr:qi}
		\eta_i(q_i)\le2\lambda_ie_i(q_i).
	\end{equation}
	In particular $0<\eta_i(q_i)<\infty$. By the definition of
	$\eta_i(q_i)$ there is a bad radius $s_i$ at $q_i$ with
	\begin{equation}\label{pr:si}
		\eta_i(q_i)\le s_i\le\Bigl(1+\frac1i\Bigr)\eta_i(q_i).
	\end{equation}
	Combining \eqref{pr:lambda}, \eqref{pr:qi} and \eqref{pr:si}, we obtain
	\begin{equation}\label{pr:ratio}
		\frac{s_i}{e_i(q_i)}\le2\Bigl(1+\frac1i\Bigr)\lambda_i
		<\frac{4}{i}\longrightarrow0 .
	\end{equation}
	
	Fix $L>0$. By \eqref{pr:ratio}, $Ls_i<e_i(q_i)$ for large $i$. If
	$d_{g_i}(q_i,z)\le Ls_i$, then
	\[
	d_{g_i}(x_i,z)\le d_{g_i}(x_i,q_i)+Ls_i=R_i-e_i(q_i)+Ls_i<R_i ,
	\]
	so that
	\begin{equation}\label{pr:inclusion}
		\overline B_{g_i}(q_i,Ls_i)\subseteq B_{g_i}(x_i,R_i),\qquad
		e_i(z)\ge e_i(q_i)-Ls_i\quad\text{on }\overline B_{g_i}(q_i,Ls_i).
	\end{equation}
	For such $z$, the definition of $\lambda_i$, \eqref{pr:qi}, \eqref{pr:si}
	and \eqref{pr:inclusion} give
	\[
	\eta_i(z)\ge\lambda_ie_i(z)
	\ge\frac{\eta_i(q_i)}{2e_i(q_i)}\bigl(e_i(q_i)-Ls_i\bigr)
	\ge\frac{s_i}{2(1+1/i)}\Bigl(1-\frac{Ls_i}{e_i(q_i)}\Bigr).
	\]
	By \eqref{pr:ratio} the right-hand side tends to $s_i/2$ as $i\to\infty$, so $\eta_i(z)\geq s_i/3$ for large $i$.
	Hence, for any fixed $L>0$ and all sufficiently large $i$,
	\begin{equation}\label{pr:uniform-good}
		\eta_i(z)\ge\frac{s_i}{3}\qquad\text{for all }
		z\in\overline B_{g_i}(q_i,Ls_i).
	\end{equation}
	
	Put
	\[
	\widehat g_i=s_i^{-2}g_i,\qquad G_i=s_i^{-1}\bigl(F_i-F_i(q_i)\bigr),
	\]
	and let $\widehat A_i$ be the second fundamental form of $G_i$. By
	Lemma~\ref{pr:scaling}, \eqref{pr:counter}, \eqref{pr:inclusion} and
	\eqref{pr:uniform-good}, the sequence $G_i$ has the following properties.
	\begin{enumerate}
		\item[(a)] $G_i(q_i)=0$.
		\item[(b)] For every $L>0$ and all sufficiently large $i$, every radius
		$0<\rho<1/3$ is good for $G_i$ at every point of
		$B_{\widehat g_i}(q_i,L)$. Indeed, $\eta_{G_i}(z)=s_i^{-1}\eta_i(z)\ge1/3$
		there.
		\item[(c)] For every $L>0$,
		\[
		\int_{B_{\widehat g_i}(q_i,L)}|\widehat A_i|^n\dd v_{\widehat g_i}
		=\int_{B_{g_i}(q_i,Ls_i)}|A_i|^n\dd v_{g_i}
		\le\int_{B_{g_i}(x_i,R_i)}|A_i|^n\dd v_{g_i}
		<\frac1i\longrightarrow0 .
		\]
		\item[(d)] The radius $1$ is bad at $q_i$ for $G_i$, because $s_i$ is bad
		at $q_i$ for $F_i$.
	\end{enumerate}
	
	By (a), (b) and (c), the sequence $G_i$ satisfies the global hypothesis
	\textup{(G)} of Appendix~\ref{app:compactness} with $z_i=q_i$ and $a=1/3$,
	together with the curvature assumption of Lemma~\ref{pr:flat-limit}. By that
	lemma, after passing to a subsequence, the following hold.
	\begin{itemize}
		\item The pointed spaces $(M_i,\widehat d_i,q_i)$, where
		$\widehat d_i=d_{\widehat g_i}$, converge to a pointed space $(X,d,z)$. All of
		them are realized in a common proper metric space $(Z,d_Z)$, as in
		Lemma~\ref{pr:realization}.
		\item The volume measures $\mu_i$ of $\widehat g_i$ converge weakly to a
		measure $\mu$ with $\mu(Z\setminus X)=0$.
		\item The limit map $G:X\to\R^{n+p}$ is an isometry onto a linear $n$-plane
		$P$, and $G_\#\mu=\mathcal H^n\llcorner P$.
		\item The uniform estimate \eqref{pr:uniform} holds.
	\end{itemize}
	We now show that $1$ is a good radius at $q_i$ for $G_i$ when $i$ is large.
	This contradicts~(d).
	
	Since $G$ is an isometry onto $P$ and $G_\#\mu=\mathcal H^n\llcorner P$,
	\begin{equation}\label{pr:limit-ball}
		\mu\bigl(B_d(z,r)\bigr)=\mu\bigl(\overline B_d(z,r)\bigr)=\omega_nr^n
		\qquad(r>0).
	\end{equation}
	Let $0<C<1$. Since $q_i\to z$ in $Z$, we have $d_Z(q_i,z)<C$ for large
	$i$. By the triangle inequality,
	\[
	B_Z(z,1-C)\cap M_i\subseteq B_{\widehat g_i}(q_i,1)
	\subseteq\overline B_Z(z,1+C).
	\]
	Now $\mu_i\rightharpoonup\mu$, $\mu$ is concentrated on $X$, and closed balls
	of $Z$ are compact. The measure of an open set is lower semicontinuous and
	the measure of a compact set is upper semicontinuous under weak convergence.
	Together with \eqref{pr:limit-ball}, this gives
	\begin{align*}
		(1-\eta)^n\omega_n
		=\mu\bigl(B_d(z,1-\eta)\bigr)
		&\le\liminf_{i\to\infty}\Vol_{\widehat g_i}B_{\widehat g_i}(q_i,1)\\
		&\le\limsup_{i\to\infty}\Vol_{\widehat g_i}B_{\widehat g_i}(q_i,1)\\
		&\le\mu\bigl(\overline B_d(z,1+\eta)\bigr)=(1+\eta)^n\omega_n .
	\end{align*}
	Since $\eta$ is arbitrary,
	\[
	\lim_{i\to\infty}\Vol_{\widehat g_i}B_{\widehat g_i}(q_i,1)=\omega_n .
	\]
	Hence \eqref{pr:volume} holds for $G_i$ at $q_i$ with $s=1$ when $i$ is
	large.
	
	Put
	\[
	\epsilon_i=\sup_{u,v\in\overline B_{\widehat g_i}(q_i,2)}
	\bigl(\widehat d_i(u,v)-|G_i(u)-G_i(v)|\bigr).
	\]
	By \eqref{pr:uniform} with $R=2$, $\epsilon_i\to0$. If
	$\widehat d_i(q_i,w)=1$, then $q_i,w\in\overline B_{\widehat g_i}(q_i,2)$,
	and hence
	\[
	|G_i(w)-G_i(q_i)|\ge\widehat d_i(q_i,w)-\epsilon_i=1-\epsilon_i .
	\]
	This bound is uniform in $w$, and $1-\epsilon_i\ge1-\delta$ for large $i$.
	So \eqref{pr:chord} holds for $G_i$ at $q_i$ with $s=1$.
	
	By \eqref{pr:volume} and \eqref{pr:chord}, $1$ is a good radius at $q_i$ for
	$G_i$ when $i$ is large. This contradicts~(d) and proves the proposition.
\end{proof}

As an immediate consequence, we have

\begin{corollary}\label{cor:bilipschitz}
	Under the hypotheses of Proposition~\ref{pr:local-energy}, if
	$\int_M |A|^n\dd v_g<\varepsilon(n,p,\delta)$, then $F$ is a proper
	bi-Lipschitz embedding and
	\[
	(1-\delta)d_g(x,y)\le |F(x)-F(y)|\le d_g(x,y)
	\qquad(x,y\in M).
	\]
	The volume bounds \eqref{pr:volume} hold at every center and every radius.
\end{corollary}

\begin{proof}
	Let $x\in M$ and $s>0$. Since $\int_{B_g(x,R)}|A|^n\dd v_g<\varepsilon$ for
	every $R$, by Proposition~\ref{pr:local-energy}, if $R>s/c$, then $s$ is
	good at $x$. Thus \eqref{pr:volume} and \eqref{pr:chord} hold at every center
	and every radius. Taking $s=d_g(x,y)$ in \eqref{pr:chord} and using
	\eqref{pr:lip}, we obtain 
	\[
	(1-\delta)d_g(x,y)\le |F(x)-F(y)|\le d_g(x,y)
	\qquad(x,y\in M).
	\]
    Hence $F$ is a bi-Lipschitz
	embedding. It is proper, since $M$ is complete and
	$d_g(x,y)\le(1-\delta)^{-1}|F(x)-F(y)|$.
\end{proof}
We next prove the first two parts of Theorem \ref{thm:proper}.
\begin{proof}[Proof of \eqref{eq:chord-ratio} and properness]
	We fix $o\in M$ and write $\eta=\eta_F$.
	
	Let $D=d_g(o,x)>0$, then for $w\in B_g(x,D/2)$,
	\[
	d_g(o,w)\ge D-d_g(x,w)>D/2 .
	\]
	Hence
	\[
	\int_{B_g(x,D/2)}|A|^n\dd v_g
	\le\int_{M\setminus B_g(o,D/2)}|A|^n\dd v_g\longrightarrow0
	\qquad(D\to\infty),
	\]
	since $\int_M|A|^n\dd v_g<\infty$. In particular, for $D$ large the left-hand
	side is less than the constant $\varepsilon$ of
	Proposition~\ref{pr:local-energy}. Applying that proposition with $R=D/2$ and
	putting $c_0=c/2$, we obtain $D_0>0$ such that
	\begin{equation}\label{pr:scale}
		\eta(x)\ge c_0\,d_g(o,x)\qquad\text{whenever }d_g(o,x)\ge D_0 .
	\end{equation}
	
	Let $\{x_i\}$ be any sequence with $r_i=d_g(o,x_i)\to\infty$. Put
	\[
	g_i=r_i^{-2}g,\qquad d_i=d_{g_i},\qquad G_i=r_i^{-1}\bigl(F-F(o)\bigr).
	\]
	The underlying manifold and the immersion $F$ are fixed. The metrics $g_i$
	are complete and $d_i(o,x_i)=1$. Let $\theta_i:[0,1]\to M$ be a unit-speed
	minimizing $g_i$-geodesic from $o$ to $x_i$, then
	\begin{equation}\label{pr:geod}
		d_i\bigl(\theta_i(u),\theta_i(v)\bigr)=|u-v|\qquad(u,v\in[0,1]).
	\end{equation}
	Put $\gamma_i=G_i\circ\theta_i$. By \eqref{pr:lip} and \eqref{pr:geod},
	\[
	\gamma_i(0)=0,\qquad |\gamma_i(u)-\gamma_i(v)|\le|u-v| .
	\]
	Thus the curves $\gamma_i$ are uniformly bounded and equicontinuous. By the
	Arzel\`a--Ascoli theorem, a subsequence of $\gamma_i$
	converges uniformly to a $1$-Lipschitz curve $\gamma:[0,1]\to\R^{n+p}$ with
	$\gamma(0)=0$. For simplicity, we still denote it by $\gamma_i$. Since
	\[
	|\gamma_i(1)|=\frac{|F(x_i)-F(o)|}{d_g(o,x_i)},
	\]
	it suffices to show that $|\gamma(1)|=1$. Next, we prove that
	$\gamma(u)=ue$ for a unit vector $e\in\R^{n+p}$.
	
	Fix $t\in(0,1)$ and choose
	\begin{equation}\label{pr:choice-a}
		0<a<\min\Bigl\{\frac{c_0t}{1+4c_0},\ \frac t4,\ 1-t\Bigr\}.
	\end{equation}
	Then $4a<t$, $a<1-t$ and $c_0(t-4a)>a$. Put $z_i=\theta_i(t)$, so that
	$d_g(o,z_i)=tr_i$. Let $z'\in B_{g_i}(z_i,4a)$. Then $d_g(z_i,z')<4ar_i$, and by
	the triangle inequality
	\[
	d_g(o,z')\ge(t-4a)r_i .
	\]
	Since $(t-4a)r_i\to\infty$ as $r_i\to\infty$, then for large $i$, $(t-4a)r_i\geq D_0$. Thus, for any $z'\in B_{g_i}(z_i,4a)$, $d_g(o,z')\geq (t-4a)r_i\geq D_0$. By \eqref{pr:scale}, we have 
	\begin{eqnarray*}
		\eta(z')&\geq&c_0 d_g(o,z')\\
		 &\geq&c_0(t-4a)r_i>ar_i.
	\end{eqnarray*}
	
	By Lemma~\ref{pr:scaling}(2), $\eta_{G_i}(z')=r_i^{-1}\eta(z')>a$. So
	every radius $0<\rho<a$ is good for $G_i$ at every point of
	$B_{g_i}(z_i,4a)$. Moreover, by \eqref{pr:scale-inv},
	\begin{align*}
		\int_{B_{g_i}(z_i,4a)}|A_i|^n\dd v_{g_i}
		&=\int_{B_g(z_i,4ar_i)}|A|^n\dd v_g\\
		&\le\int_{M\setminus B_g(o,(t-4a)r_i)}|A|^n\dd v_g\longrightarrow0 ,
	\end{align*}
	where $A_i$ is the second fundamental form of $G_i$. Hence the 
	immersions $G_i-G_i(z_i)$ satisfy the local hypothesis \textup{(L)} of
	Appendix~\ref{app:compactness}, together with the curvature assumption of the
	local assertion of Lemma~\ref{pr:flat-limit}. After passing to a further
	subsequence, the compact spaces
	\[
	Y_i=\overline B_{g_i}(z_i,2a),\quad\text{with the restricted distance }d_i,
	\]
	converge to a compact space $(X,d,z)$, realized in a common compact space $Z$.
	Moreover, there is an open neighborhood $W$ of $z$ in $X$ such that the limit
	map $G$ restricted to $W$ is an isometry onto an open disk in an affine
	$n$-plane.
	
	For $u\in[t-a,t+a]\subseteq[0,1]$, \eqref{pr:geod} gives
	$d_i(z_i,\eta_i(u))=|u-t|\le a$. So $\eta_i([t-a,t+a])\subseteq Y_i$.
	Regarded as maps into $Z$, the curves $\eta_i|_{[t-a,t+a]}$ are
	$1$-Lipschitz. By the Arzel\`a--Ascoli theorem and
	Lemma~\ref{pr:realization}, a further subsequence converges uniformly to a
	curve $\eta:[t-a,t+a]\to X$ with $\eta(t)=z$. Letting $i\to\infty$ in
	\eqref{pr:geod}, we get
	\begin{equation}\label{pr:limit-geod}
		d\bigl(\eta(u),\eta(v)\bigr)=|u-v|\qquad(u,v\in[t-a,t+a]).
	\end{equation}
	Choose an open interval $J\ni t$ with $\eta(J)\subseteq W$. By
	Lemma~\ref{pr:convergence}(2), applied to $G_i-G_i(z_i)$, and the uniform
	convergence $\gamma_i\to\gamma$,
	\[
	G\bigl(\eta(u)\bigr)
	=\lim_{i\to\infty}\bigl(G_i(\eta_i(u))-G_i(z_i)\bigr)
	=\lim_{i\to\infty}\bigl(\gamma_i(u)-\gamma_i(t)\bigr)
	=\gamma(u)-\gamma(t)\qquad(u\in J).
	\]
	Since $G|_W$ is an isometry, \eqref{pr:limit-geod} gives
	\begin{equation}\label{pr:segment}
		|\gamma(u)-\gamma(v)|=d\bigl(\eta(u),\eta(v)\bigr)=|u-v|
		\qquad(u,v\in J).
	\end{equation}
	Now let $u<v<w$ be points of $J$. By \eqref{pr:segment},
	\[
	|\gamma(w)-\gamma(u)|=w-u=(v-u)+(w-v)
	=|\gamma(v)-\gamma(u)|+|\gamma(w)-\gamma(v)| .
	\]
	This is equality in the Euclidean triangle inequality. So
	$\gamma(v)-\gamma(u)$ and $\gamma(w)-\gamma(v)$ are positive multiples of
	each other, with lengths $v-u$ and $w-v$. Thus the difference quotients
	$(\gamma(v)-\gamma(u))/(v-u)$, $u<v$ in $J$, are all equal to one unit
	vector. Hence $\gamma$ is a unit-speed straight line on $J$.
	
	The limit $\gamma$ was fixed before the further subsequences associated
	with $t$ were taken. Thus $\gamma$ is a unit-speed straight line near every
	$t\in(0,1)$. Hence
	$\gamma'$ exists on $(0,1)$ and is locally constant, hence constant, equal to
	a unit vector $e$. Since $\gamma$ is continuous and $\gamma(0)=0$,
	\[
	\gamma(u)=ue\qquad(u\in[0,1]),\qquad |\gamma(1)|=1 .
	\]
	We have proved that every sequence $x_i$ with $d_g(o,x_i)\to\infty$ has a
	subsequence along which $|F(x_i)-F(o)|/d_g(o,x_i)\to1$. This proves
	\eqref{eq:chord-ratio}.
	
	Finally, by \eqref{eq:chord-ratio} there is $D_1>0$ such that
	\[
	d_g(o,x)\le2|F(x)-F(o)|\qquad\text{whenever }d_g(o,x)\ge D_1 .
	\]
	Let $K\subseteq\R^{n+p}$ be compact. Then $|F(x)-F(o)|$ is bounded on
	$F^{-1}(K)$, so $F^{-1}(K)$ is bounded in $(M,d_g)$. It is closed, since $F$
	is continuous. By Hopf--Rinow, $F^{-1}(K)$ is compact. Hence $F$ is proper.
\end{proof}

\subsection{Compactification}
Recall that a smooth function on $M$ is called an exhaustion if it is
proper and bounded from below. The level sets of the exhaustion
constructed below are the preimages under $F$ of the spheres of radius
$t$ centered at $ta$, $t>0$, for a suitable vector $a$ with $|a|<1/2$.
The vector $a$ is chosen, by an averaging argument, so that the number
of critical points is controlled by the total curvature.

\begin{proposition}\label{pr:finite-exhaustion}
	Let $F:M^n\to\R^{n+p}$ be a smooth isometric immersion of a connected
	noncompact manifold with $\int_M|A|^n\dd v_g<\infty$. Then $M$
	admits a smooth Morse exhaustion $t$ with finitely many critical
	points. More precisely, $t$ can be chosen so that the number $m_+$ of its
	critical points of positive index satisfies
	\[
	m_+\leq \frac{2^n\Vol(\Sph^{p-1})}{\Vol(B_{1/2}^{n+p})}\int_M|A|^n\dd v_g,
	\]
	and the number of its local minima is at most $m_++1$. Consequently, $M$
	is diffeomorphic to the interior of a compact smooth manifold with
	boundary; in particular, $M$ has finitely many ends.
\end{proposition}

\begin{proof}
	Write $N=n+p$. Since $n<N$, the image of $F$ has measure zero by Sard's
	theorem. After a translation we may assume that $0\notin F(M)$.
	For $a\in B_{1/2}(0)\subset\R^N$ consider the spheres of center $ta$
	and radius $t>0$. For each $x\in M$ the equation
	\begin{eqnarray*}
		&&|F(x)-ta|=t\\
		&\Longleftrightarrow&
		(1-|a|^2)t^2+2\langle F(x),a\rangle t-|F(x)|^2=0	
	\end{eqnarray*}
	has exactly one positive solution $t=t_a(x)$, which is smooth and satisfies
	\begin{equation}\label{pr:sphere-radii}
		\tfrac23|F(x)|\le t_a(x)\le 2|F(x)|.
	\end{equation}
	Since $F$ is proper, $t_a$ is a proper exhaustion.
	
	Put $\nu=a-F(x)/t$ at $t=t_a(x)$, so $|\nu|=1$. Differentiating
	$H(x,t):=\tfrac12(|F-ta|^2-t^2)=0$ in a tangent direction $X$, we get
	\[
	(1-\langle a,\nu\rangle)\,dt_a(X)=-\langle\nu,dF(X)\rangle\Longrightarrow dt_a(X)=-\frac{\langle\nu,dF(X)\rangle}{(1-\langle a,\nu\rangle)}.
	\]
	Thus $x$ is critical precisely when $\nu$ is normal at $x$. At such
	a point, 
	\[
	 H(x,t_a(x))=0,\quad dt_a=0.
	\]
    Then for any vector field $X,Y\in\Gamma(TM)$, $s=t(x)$, differential $H(x,t(x))=0$ along $Y$, 
	\[
	 0=d_xH(Y)+\partial_s H\cdot Yt.
	\]
	Differentiate a second time,
	\begin{eqnarray*}
		0&=&X(d_xH(Y))+X(\partial_sH\cdot Yt)\\
		&=&\Hess_xH(X,Y)+d_xH(\nabla_XY)+d_x(\partial_sH)(Y)\cdot Xt\\
		&&+X(\partial_sH)\cdot Yt+\partial_sH\cdot X(Yt)\\
		&=&\Hess_xH(X,Y)+d_x(\partial_s H)(Y)\cdot dt(X)+d_x(\partial_s H)(X)\cdot dt(Y)\\
		&&+\partial_{ss}H\cdot dt(X)\cdot dt(Y)+\partial_sH\cdot\Hess t(X,Y). 
	\end{eqnarray*}
	At the critical point $x$, $dt_a(x)=0$, then
	\[
	 0=\Hess_xH(X,Y)+\partial_sH\cdot\Hess t_a(X,Y),
	\]
	where
	\begin{eqnarray*}
		\partial_sH&=&\langle F(x-sa),-a\rangle-s\\
		&=&-\langle -s\nu,a \rangle-s\\
		&=&-s(1-\langle a,\nu\rangle),
	\end{eqnarray*}
	and 
	\begin{eqnarray*}
		\Hess_xH(X,Y)&=&X(d_xH(Y))-d_xH(\nabla_XY)\\
		&=&X(\langle F-sa,dF(Y)\rangle)-\langle F-sa,dF(\nabla_XY)\rangle\\
		&=&\langle dF(X),dF(Y)\rangle+\langle F-sa,\overline{\nabla}_XdF(Y)-dF(\nabla_XY)\\
		&=&g(X,Y)+\langle F-sa,A(X,Y)\rangle.
	\end{eqnarray*}
	Hence, at $s=t_a(x)$, 	
	\[
	t_a(1-\langle a,\nu\rangle)\Hess t_a(X,Y)
	=g(X,Y)-t_a\langle A(X,Y),\nu\rangle .
	\]
	Write $g(S_\nu X,Y)=\langle A(X,Y),\nu\rangle$. Since
	$1-\langle a,\nu\rangle>0$, $\Hess t_a$ has the same index as
	$t^{-1}\Id-S_\nu$.
	
	On the unit normal bundle $UNM=\{(x,\nu):~x\in M,~\nu\in N_xM,~|\nu|=1\}$, define
	\[
	\Phi:UNM\times(0,\infty)\longrightarrow\R^N,\qquad
	\Phi(x,\nu,t)=F(x)/t+\nu .
	\]
	If $x$ is a critical point of $t=t_a$, $\nu=a-F(x)/t$, then $\Phi(x,\nu,t)=F(x)/t+\nu=a$.
	The reverse side is similar, i.e.
	for $|a|<1/2$, the fiber $\Phi^{-1}(a)$ corresponds bijectively to the
	critical points of $t_a$. Moreover, if the eigenvalues of $S_\nu$ are $\kappa_1,\cdots,\kappa_n$, then the corresponding eigenvalues of $\Hess t_a$ are 
	\[
	\lambda_j=\frac{t^{-1}-\kappa_j}{1-\langle a,\nu\rangle}
	\]
	Moreover, if the eigenvalues of $S_\nu$ are $\kappa_1,\cdots,\kappa_n$, then the corresponding eigenvalues of $\Hess t_a$ are 
	\[
	\lambda_j=\frac{t^{-1}-\kappa_j}{1-\langle a,\nu\rangle}~\textrm{and}~\ind_x(t_a)=\#\{j:~\kappa_j>t^{-1}\}.
	\]
	
	For $X\in T_xM$, let $X^H$ be its horizontal lift, then by the Weingarten
	formula 
	\begin{eqnarray*}
		d\Phi(X^H)&=&\frac{1}{t}dF(X)+D_X\nu\\
		&=&\frac{1}{t}dF(X)-dF(S_\nu X)\\
		&=&dF((t^{-1}\Id-S_\nu)X)
	\end{eqnarray*}
	For fixed $x,t$, $T_\nu\mathbb{S}(N_xM)=N_xM\cap\nu^{\perp}$, then for any $V\in N_xM\cap\nu^{\perp}$, we have $d\Phi(V)=V$.
	For fixed $x,\nu$, $\partial_t\Phi=\frac{\partial}{\partial t}(F(x)/t+\nu)=-F(x)/t^2$. Hence,
	\[
	 d\Phi=
	 \begin{pmatrix}
	 	t^{-1}I_n-S_\nu & 0 & \ast\\
	 	0 & I_{p-1} & \ast\\
	 	0 & 0 & -\frac{\langle F,\nu\rangle}{t^2}
	 \end{pmatrix}
	\]
    Hence, with volume element
	$\dd v_g\dd\nu\dd t$,
	\[
	J\Phi=|\det(t^{-1}\Id-S_\nu)|\,\frac{|\langle F,\nu\rangle|}{t^2},
	\]
	where $|\langle F,\nu\rangle|=t(1-\langle a,\nu\rangle)>0$ on $\Phi^{-1}(a)$. 
	Thus, the Hessian formula above shows that $t_a$ is Morse for each
	regular value $a$ of $\Phi$.
	
	Let $m_+(a)=\#\{x\in\mathrm{Crit}(t_a):~\ind_x(t_a)\geq 1\}$. At a point of
	positive index there, exists an eigenvalue of $S_\nu$, say $\kappa_j>t^{-1}$, and $|\kappa_i|\leq|A(x)|$ for all $i$, we have
	\[
	|\det(t^{-1}\Id-S_\nu)|=\prod_{i=1}^n|t^{-1}-\kappa_i|\le (t^{-1}+|A(x)|)^n\le 2^n|A(x)|^n .
	\]
	Hence,
	\[
	 J\Phi=|\det(t^{-1}\Id-S_\nu)|\frac{|F(x)|}{t^2}\leq 2^n|A(x)|^n\frac{|F(x)|}{t^2}.
	\]
	Let $E_+:=\{(x,\nu,t):~\Phi(x,\nu,t)\in B_{1/2}(0),~\lambda_{\max}(S_\nu)>t^{-1}\}$, then $\#(E_+\cap\Phi^{-1}(a))=m_+(a)$. Apply the area formula~\cite[Sect.~3.2]{Federer} to $\Phi$ on this
	part of $\Phi^{-1}(B_{1/2}(0))$,
	\[
	 \int_{B_{1/2}(0)}m_+(a)\dd a=\int_{E_+}J\Phi\dd v_g\dd\nu\dd t.
	\]
    By \eqref{pr:sphere-radii},
	\begin{align*}
		\int_{B_{1/2}(0)}m_+(a)\dd a
		&\le 2^n\int_M |A|^n
		\int_{\Sph(N_xM)}\int_{2|F|/3}^{2|F|}
		\frac{|F|}{t^2}\dd t\dd\nu\dd v_g\\
		&=2^n\Vol(\Sph^{p-1})\int_M |A|^n\dd v_g<\infty,
	\end{align*}
	since $\int_{\frac{2}{3}|F|}^{2|F|}\frac{|F|}{t^2}\dd t=|F|(-\frac{1}{t})|_{\frac{2}{3}|F|}^{2|F|}=1$. 
	For $p=1$ the normal sphere
	carries counting measure. 
	Hence, $m_+(a)<\infty$ for almost every $a\in B_{1/2}(0)$. In particular, 
    there exists a regular
	parameter $a$ for which 
	\[
	 m_+(a)\leq \frac{2^n\Vol(\Sph^{p-1})}{\Vol(B_{1/2}^{n+p})}\int_M|A|^n\dd v_g.
	\]
	
	From now on we fix such a parameter $a$ and write $t=t_a$. We next
	bound the number of local minima of $t$. Given any $k$ distinct minima $\{x_1,\cdots,x_k\}$,
	choose paths $\sigma_j:~[0,1]\to M,~j=2,\cdots,k$ such that $\sigma_j(0)=x_1,~\sigma_j(1)=x_j$ and take $\Gamma=\bigcup_{j=2}^k \sigma_j([0,1])$ which is compact. Choose a regular value $c>\max_{\Gamma}t$, then the regular sublevel set
	$\{t\le c\}:=M_c$ containing $\Gamma$ in its interior. This sublevel set $M_c$
	is compact and $t$ is Morse, so it contains only finitely many critical points. As the
	level increases, each minimum creates a new component, while a handle of
	index one joins at most two components and handles of higher index join
	none~\cite[\S3]{Milnor}. Since the paths lie in a single component of
	$M_c$, at least $k-1$ critical points of index one occur in this
	sublevel set. Hence $k-1\le m_+(a)$, that is, $t$ has at most
	$m_+(a)+1$ local minima.
	
	Finally, choose $T>\max_{x\in\mathrm{Crit}(t)}t(x)$ and put
	$L=t^{-1}(T)$, then $L$ is a compact   smooth $n-1$ dimensional manifold. On $\{t\ge T\}$ there are no critical points, then set $\nabla t/|\nabla t|^2:=V$. Let $\phi_s$ be the flow of $V$, then
	\begin{eqnarray*}
		\frac{d}{ds}t(\phi_s(x))&=&dt_{\phi_s(x)}(V)\\
		&=&g(\nabla t,\frac{\nabla t}{|\nabla t|^2})\\
		&=&1.
	\end{eqnarray*}
	Hence, $t(\phi_s(x))=T+s$ and its flow exists between any two finite
	levels since the intervening region is compact. Define
	\begin{eqnarray*}
		\Psi:~L\times[T,\infty)&\longrightarrow&\{t\geq T\},\\
		(y,r)&\longmapsto&\phi_{r-T}(y),
	\end{eqnarray*}
	then $t(\Psi(y,r))=r$.
	
	For any $x\in\{t\geq T\}$, let $r=t(x)$, then flow backward for time $r-T$, we get $y=\phi_{-(r-T)}(x)\in L$. Hence, the inverse
	\[
	 \Psi^{-1}(x)=(\phi_{T-t(x)}(x),t(x)).
	\]
	Thus, $L \times [T, \infty) \overset{\text{diff}}{\cong} \{t \ge T\}$.
	Since the regular level set $L$ is compact, it 
	has finitely many connected components $L_1,\ldots,L_e$. Since the
	sublevel sets of $t$ exhaust $M$, the products
	$V_i=L_i\times(T,\infty)$, $1\le i\le e$, are neighborhoods of the $e$
	ends of $M$. The sublevel set $\{t\le T\}$ is connected, because $M$ is
	connected and attaching the disjoint collars $V_i$ cannot join different
	components of $\{t\le T\}$. Its interior is diffeomorphic to $M$ by
	stretching a boundary collar. This completes the proof.
\end{proof}

By Proposition~\ref{pr:finite-exhaustion}, each end of $M$ has a
neighborhood $L_i\times(T,\infty)$, where $L_i$ is a closed connected
$(n-1)$-manifold. It remains to show that $L_i$ is diffeomorphic to
$\Sph^{n-1}$. The main step is the following lemma, which reduces the
problem to an estimate on round $(n-1)$-dimensional balls. Since the
cross-section is not known a priori, we cannot use a Sobolev inequality
on it with a uniform constant. Instead, we use local inverses of a
projection onto a round sphere to transfer the $L^n$-bound to round
balls, on which Morrey's inequality holds with a uniform constant.

For a linear subspace $P\subset\R^N$, we write $\Sph(P)$ for its unit
sphere. The norms of derivatives of orthogonal projections below are
Hilbert--Schmidt norms. 

\begin{lemma}\label{pr:spherical-slice}
	Let $X:\Sigma^{n-1}\to\Sph^{N-1}$ be an immersion of a closed connected
	manifold, $n\ge3$, and use the metric induced by $X$. Let $G:\Sigma\to\mathrm{Gr}(n,N)$ be a smooth map such that $dX_x(T_x\Sigma)\subset G_x:=G(x)$ for every $x\in\Sigma$. Denote by $Q(x):\R^N\to\R^N$ 
	the orthogonal projection onto the $n$-plane $G_x$. Given $\kappa>0$, there is an
	$\varepsilon=\varepsilon(n,N,\kappa)>0$ with the following property.
	If $|Q(x_0)X(x_0)|\ge\kappa$ at some $x_0\in\Sigma$ and
	\[
	E:=\int_\Sigma |dQ|^n\dd v_\Sigma<\varepsilon ,
	\]
	then $\Sigma$ is diffeomorphic to $\Sph^{n-1}$ and
	$\sup_\Sigma |Q-Q(x_0)|\le C(n,N,\kappa)E^{1/n}$.
\end{lemma}

\begin{proof}
	The argument is based on the continuation of local inverse branches
	of a suitable spherical projection. It is analogous in spirit to
	the graphical representation method used by Langer~\cite{Langer}
	and Breuning~\cite{Breuning} in their study of immersions with
	integral bounds on the second fundamental form. Here, however,
	the projection is onto a round sphere, and the quantity controlled
	is the variation of the auxiliary plane field.
	
	Throughout the proof, all constants depend only on $n$, $N$ and
	$\kappa$, unless otherwise specified.
	
	\medskip
	\noindent
	\textit{Step 1. Local invertibility of the spherical projection.}
	
	Let $P=G_{x_0}$ and let $\Pi=Q(x_0)$ be the orthogonal projection
	onto $P$. Define
	\[
	h=(\Id-\Pi)X,\qquad h_0=h(x_0).
	\]
	By the assumption at $x_0$ and the orthogonal decomposition of $X$,
	we have
	\[
	|h_0|^2=1-|\Pi X(x_0)|^2\le 1-\kappa^2.
	\]
	For a small constant $\eta>0$ to be fixed below, consider the open set
	\[
	U=\{x\in\Sigma:
	|Q(x)-\Pi|<\eta,\ |h(x)-h_0|<\eta\}.
	\]
	$U$ is nonempty, since $x_0\in U$. Since
	\[
	|\Pi X|^2=1-|h|^2
	\ge 1-|h_0|^2-2\eta
	\ge \kappa^2-2\eta
	\qquad\text{on }U,
	\]
	we choose $\eta$ sufficiently small that
	$|\Pi X|\ge\kappa/2$ on $U$. Thus the map
	\[
	q:U\longrightarrow\Sph(P),\qquad
	q(x)=\frac{\Pi X(x)}{|\Pi X(x)|},
	\]
	is well defined and smooth.
	
	We claim that $q$ is a local diffeomorphism with uniformly controlled
	differential. To see this, fix $x\in U$ and $V\in T_x\Sigma$, and set
	$v=dX(V)$. Since $dX(T_x\Sigma)\subset G_x$ and $|X|=1$, we have
	\[
	Q(x)v=v,\qquad \langle v,X\rangle=0.
	\]
	Hence,
	\[
	|(\Id-\Pi)v|=|(Q-\Pi)v|\le\eta|v|.
	\]
	Moreover, by the orthogonal decompositions of $v$ and $X$, we have
	\begin{eqnarray*}
		0&=&\langle v,X\rangle\\
		&=&\langle \Pi v+(\Id-\Pi)v,\Pi X+h \rangle\\
		&=&\langle \Pi v,\Pi X\rangle+\langle \Pi v,h \rangle+\langle (\Id-\Pi)v,\Pi X\rangle+\langle (\Id-\Pi)v,h \rangle\\
		&=&\langle\Pi v,\Pi X\rangle+\langle (\Id-\Pi)v,h \rangle.
	\end{eqnarray*}
	Hence,
	\[
	\langle\Pi v,\Pi X\rangle
	=-\langle(\Id-\Pi)v,h\rangle.
	\]
	It follows that
	\[
	|\langle\Pi v,q\rangle|
	\le\frac{|(\Id-\Pi)v|\,|h|}{|\Pi X|}
	\le\frac{2\eta}{\kappa}|v|.
	\]
	
	Note that $\Pi=Q(x_0)$, we have $d\Pi=0$. Hence, differentiating $q$, we get
	\begin{eqnarray*}
		dq(V)&=&d(\frac{\Pi X}{|\Pi X|})(V)\\
		&=&\frac{d(\Pi X)(V)}{|\Pi X|}-\frac{\Pi X}{|\Pi X|^2}d|\Pi X|(V)\\
		&=&\frac{\Pi dX(V)}{|\Pi X|}-\frac{\Pi X}{|\Pi X|^2}\frac{\langle \Pi X,\Pi dX(V)\rangle}{|\Pi X|}\\
		&=&\frac{\Pi v}{|\Pi X|}-\frac{\Pi X}{|\Pi X|^2}\langle \Pi v,q\rangle\\
		&=&\frac{1}{|\Pi X|}(\Pi v-\langle \Pi v,q\rangle q).
	\end{eqnarray*}
    Hence,
	\[
	|\Pi X|\,dq(V)
	=\Pi v-\langle\Pi v,q\rangle q.
	\]
	Since 
	\begin{eqnarray*}
		 \langle |\Pi X|\,dq(V),q \rangle&=&\langle \Pi v-\langle\Pi v,q\rangle q,q \rangle\\
		 &=&\langle \Pi v,q\rangle-\langle \Pi v,q\rangle \langle q,q \rangle=0,
	\end{eqnarray*}
	we have
	\begin{eqnarray*}
		|\Pi X|^2|dq(V)|^2
		&=&|\Pi v|^2-|\langle\Pi v,q\rangle|^2\\
		&=&|v|^2-|(\Id-\Pi)v|^2-|\langle\Pi v,q\rangle|^2\\
		&\geq&\left(1-\eta^2-\frac{4\eta^2}{\kappa^2}\right)|v|^2.
	\end{eqnarray*}
	Decreasing $\eta$ if necessary, we may assume that the coefficient
	on the right is at least $1/2$. On the other hand,
	\[
	|dq(V)|\le\frac{|\Pi v|}{|\Pi X|}
	\le\frac{2}{\kappa}|v|.
	\]
    Since the metric on $\Sigma$ is induced by $X$, we have $|v|=|V|$.
	By $|\Pi X|\le1$, the above estimates yield
	\begin{eqnarray}\label{eq:dq}
		\frac{1}{\sqrt{2}}|V|
		\le |dq(V)|
		\le\frac{2}{\kappa}|V|
		\qquad (x\in U,\ V\in T_x\Sigma).
	\end{eqnarray}

	In particular, $dq$ is invertible at every point of $U$, because
	$\Sigma$ and $\Sph(P)$ have the same dimension. Hence $q$ is a
	local diffeomorphism.
	
	\medskip
	\noindent
	\textit{Step 2. Uniform estimates on inverse branches.}
	
	Fix $R_*=3\pi/4$. Let
	\[
	Y:B_\rho(u_*)\longrightarrow U,\qquad 0<\rho\le R_*,
	\]
	be an inverse branch of $q$, where $B_\rho(u_*)$ is a geodesic ball
	in the round sphere $\Sph(P)$. Thus
	\[
	q\circ Y=\Id,\qquad x_*:=Y(u_*).
	\]
	The estimates (\ref{eq:dq}) in Step 1 imply that the differentials of $Y$
	satisfies $\frac{\kappa}{2}|W|\leq |dY(W)|\leq \sqrt{2}|W|$. Since $Y$ is injective and $q$ is its inverse
	on $Y(B_\rho(u_*))$, by the chain rule and the change-of-variables
	formula 
	\begin{align*}
		\int_{B_\rho(u_*)}|d(Q\circ Y)|^n\dd v
		&\le C\int_{B_\rho(u_*)}|dQ|^n\circ Y\dd v\\
		&= C\int_{Y(B_\rho(u_*))}
		|dQ|^n J_q\dd v_\Sigma\\
		&\le CE,
	\end{align*}
	where $J_q$ denotes the absolute Jacobian of $q$, which is uniformly
	bounded (\ref{eq:dq}).
	
	The advantage of this estimate is that its domain is a ball in a
	fixed round sphere, rather than a region of the a priori unknown
	manifold $\Sigma$. Since $R_*<\pi$, the exponential coordinates on
	$B_\rho(u_*)$ identify it with a Euclidean ball
	in $\R^{n-1}$, with the pullback metric uniformly
	equivalent to the Euclidean metric, independently
	of $u_*$ and $\rho\le R_*$.
	
	Applying Morrey's inequality
	(see \cite[Theorem 4.10]{EvansGariepy})
	componentwise to the matrix-valued map $Q\circ Y$,
	with dimension $m=n-1$ and exponent $p=n>m$,
	we obtain
	\begin{eqnarray*}
		&&\sup_{B_\rho(u_*)}|Q\circ Y-Q(x_*)|\\
		&\leq& C\rho^{1-(n-1)/n}
		\left(
		\int_{B_\rho(u_*)}|d(Q\circ Y)|^n\dd v
		\right)^{1/n}\\
		&\leq& C\rho^{1/n}E^{1/n},
	\end{eqnarray*}
	where $C$ is independent of the radius $\rho$,
	the center $u_*$, and the choice of inverse branch.
	
	In particular, since $\rho\le R_*$ and $|Q(Y(u))-\Pi|
	\leq |Q(Y(u))-Q(x_*)|+|Q(x_*)-\Pi|$,
	\[
	\sup_{B_\rho(u_*)}|Q\circ Y-\Pi|
	\leq |Q(x_*)-\Pi|+CE^{1/n}.
	\]
	
	We next estimate the normal component $h$. Using
	$Q\,dX(V)=dX(V)$ and $(\Id-\Pi)\Pi=0$, we obtain
	\[
	dh(V)=(\Id-\Pi)(Q-\Pi)dX(V).
	\]
	Hence
	\[
	|dh(V)|\le |Q-\Pi|\,|V|.
	\]
	By the bound on $dY$, this gives
	\begin{eqnarray*}
		|d(h\circ Y)_u(W)| &=& |dh_{Y(u)}(dY_u(W))|\\
		&=& |Q(Y(u))-\Pi||dY_u(W)|\\
		&\leq&|Q(Y(u))-\Pi|\cdot \sqrt{2}|W|.
	\end{eqnarray*}
	Hence, 
	\[
	|d(h\circ Y)|\le C|Q\circ Y-\Pi|.
	\]
	Integrating along the radial minimizing geodesic from $u_*$ to
	$u\in B_\rho(u_*)$, whose length is at most $R_*$, we get that
	\begin{eqnarray*}
		|h(Y(u))-h_0|
		&\leq& |h(x_*)-h_0|+|h(Y(u))-h(x_*)|\\
		&\leq& |h(x_*)-h_0|
		+CR_*\sup_{B_\rho(u_*)}|Q\circ Y-\Pi|\\
		&\leq& C\bigl(|h(x_*)-h_0|+|Q(x_*)-\Pi|+E^{1/n}\bigr).
	\end{eqnarray*}
	
	Combining these estimates, we obtain
	\begin{equation}\label{pr:branch-control}
		\begin{aligned}
			&\sup_{B_\rho(u_*)}
			\bigl(|Q\circ Y-\Pi|+|h\circ Y-h_0|\bigr)\\
			&\qquad\le
			C_0\bigl(|Q(x_*)-\Pi|+|h(x_*)-h_0|+E^{1/n}\bigr),
		\end{aligned}
	\end{equation}
	where $C_0\ge1$ is independent of the radius $\rho$, the center
	$u_*$ and the choice of inverse branch.
	
	\medskip
	\noindent
	\textit{Step 3. Continuation of inverse branches.}
	
	We show that if $x_*\in U$, $u_*=q(x_*)$ and
	\[
	C_0\bigl(|Q(x_*)-\Pi|+|h(x_*)-h_0|+E^{1/n}\bigr)
	<\frac{\eta}{2},
	\]
	then the local inverse branch through $x_*$ extends to the whole
	ball $B_{R_*}(u_*)$, with image contained in $U$.
	
	By local invertibility, such a branch exists on a sufficiently
	small ball about $u_*$. For any two inverse branches through $x_*$, $Y_1: B_{\rho_1}(u_*)\to U,~Y_2: B_{\rho_1}(u_*)\to U$ where $0<\rho_1,\rho_2\leq R_*$, $Y_1(u_*)=Y_2(u_*)=x_*$. Then $q\circ Y_1=\Id_{B_{\rho_1}(u_*)},~q\circ Y_2=\Id_{B_{\rho_2}(u_*)}$. Let $r=\min\{\rho_1,\rho_2\}$, then define $B=B_{\rho_1}(u_*)\cap B_{\rho_2}(u_*)=B_{r}(u_*)$. Define $A=\{u\in B:~Y_1(u)=Y_2(u)\}\subseteq B$, it is nonempty and closed. Since $Y_1,Y_2$ are local invertible, $A$ is also open. Hence $A=B$.
	
	Let $\rho$ be the supremum of the radii, $\rho\leq R_*$, for
	which an inverse branch through $x_*$ with image in $U$ exists.
	By the preceding uniqueness, these branches fit together to
	give an inverse branch
	\[
	Y:B_\rho(u_*)\longrightarrow U.
	\]
	Next, we prove $\rho=R_*$. Suppose $\rho< R_*$.
	Since $\rho< R_*<\pi$, the exponential map
	\[
	\exp_{u_*}:B_\rho(0)\subset T_{u_*}\Sph(P)
	\longrightarrow B_\rho(u_*)
	\]
	is a diffeomorphism. Set
	\[
	\widetilde Y=Y\circ\exp_{u_*}.
	\]
	By the uniform bound on $dY$ and the uniform
	equivalence of the spherical and Euclidean
	metrics in exponential coordinates, we have
	\[
	|d\widetilde Y(Z)|\le C|Z|.
	\]
	For any $\xi_1,\xi_2\in B_\rho(0)$, consider
	the straight segment
	\[
	\sigma(t)=(1-t)\xi_1+t\xi_2,
	\qquad t\in[0,1].
	\]
	Since the Euclidean ball $B_\rho(0)$ is convex,
	this segment is entirely contained in $B_\rho(0)$.
	Consequently,
	\begin{align*}
		d_\Sigma(\widetilde Y(\xi_1),
		\widetilde Y(\xi_2))
		&\le \int_0^1
		|d\widetilde Y_{\sigma(t)}(\sigma'(t))|
		\dd t\\
		&\le C|\xi_1-\xi_2|.
	\end{align*}
	Thus $\widetilde Y$ is Lipschitz with respect to
	the Euclidean distance on its domain and the
	intrinsic distance on $\Sigma$.
	Since $\Sigma$ is compact and hence complete,
	$\widetilde Y$ extends continuously to
	$\overline B_\rho(0)$. Returning to spherical
	coordinates, we obtain a continuous extension
	\[
	\overline Y:\overline B_\rho(u_*)
	\longrightarrow\Sigma.
	\]
	
	By \eqref{pr:branch-control} and $\rho< R_*$,
	the compact set
	\[
	K=\overline Y(\overline B_\rho(u_*))
	\]
	satisfies
	\[
	|Q-\Pi|+|h-h_0|\le\frac{\eta}{2}
	\qquad\text{on }K.
	\]
	In particular, $K\subset U$. By continuity,
	$q\circ\overline Y=\Id$ on $\overline B_\rho(u_*)$, so $q$ is
	injective on $K$.
	
	We claim that $q$ is injective on some open neighborhood $W$ of
	$K$ contained in $U$. Otherwise, there would exist distinct points
	$x_j,y_j\in U$ such that
	\[
	q(x_j)=q(y_j),\qquad
	d_\Sigma(x_j,K)+d_\Sigma(y_j,K)\longrightarrow0.
	\]
	By compactness, after passing to a subsequence we have
	$x_j\to x$ and $y_j\to y$ for some $x,y\in K$. Since $q$ is continues,
	$q(x)=q(y)$. Also, $q$ is injective on $K$, then $x=y$.
	For large $j$, both $x_j$ and $y_j$ will belong to a
	neighborhood of $x$ on which $q$ is injective, contradicting
	$x_j\ne y_j$.
	
	Since $q$ is a local diffeomorphism on $U$, its restriction to
	$W$ is a diffeomorphism onto the open set $q(W)$. Moreover,
	\[
	\overline B_\rho(u_*)=q(K)\subset q(W).
	\]
	By compactness of the closed ball, $q(W)$ contains
	$B_{\rho+\tau}(u_*)$ for some $\tau>0$, which may be chosen so that
	$\rho+\tau<R_*$. The inverse of $q|_W$ therefore extends $Y$
	to this larger ball, contradicting the definition of $\rho$.
	
	Thus $\rho=R_*$, proving the continuation assertion.
	
	\medskip
	\noindent
	\textit{Step 4. Construction of a global inverse.}
	
	Choose $\varepsilon>0$ sufficiently small that
	\[
	C_0(C_0+1)\varepsilon^{1/n}<\frac{\eta}{2}.
	\]
	We shall construct two inverse branches whose domains cover
	$\Sph(P)$.
	
	First put $u_0=q(x_0)$. Since $Q(x_0)=\Pi$ and $h(x_0)=h_0$,
	the continuation assertion gives an inverse branch
	\[
	Y_0:B_{R_*}(u_0)\longrightarrow U,\qquad
	Y_0(u_0)=x_0.
	\]
	By \eqref{pr:branch-control},
	\[
	\sup_{B_{R_*}(u_0)}
	\bigl(|Q\circ Y_0-\Pi|+|h\circ Y_0-h_0|\bigr)
	\le C_0E^{1/n}.
	\]
	
	Choose a point $u_1\in\Sph(P)$ at distance $2\pi/3$ from $u_0$.
	Since $2\pi/3<R_*$, the point
	\[
	x_1=Y_0(u_1)
	\]
	is well defined, and it satisfies
	\[
	|Q(x_1)-\Pi|+|h(x_1)-h_0|\le C_0E^{1/n}.
	\]
	Our choice of $\varepsilon$ ensures that
	\[
	C_0\bigl(|Q(x_1)-\Pi|+|h(x_1)-h_0|+E^{1/n}\bigr)
	\le C_0(C_0+1)E^{1/n}<\frac{\eta}{2}.
	\]
	Applying the continuation assertion, we obtain a second
	inverse branch
	\[
	Y_1:B_{R_*}(u_1)\longrightarrow U,\qquad
	Y_1(u_1)=x_1.
	\]
	
	We now verify that the two branches can be glued. The complement
	of $B_{R_*}(u_j)$ in $\Sph(P)$ is the closed spherical cap of
	radius $\pi/4$ centered at $-u_j$. These two caps are disjoint,
	because the distance between their centers is $2\pi/3>\pi/2$.
	Thus,
	\[
	B_{R_*}(u_0)\cup B_{R_*}(u_1)=\Sph(P).
	\]
	Their intersection is the complement of two disjoint closed
	spherical caps and is connected, since $\dim\Sph(P)=n-1\ge2$.

	By construction,
	\[
	Y_0(u_1)=x_1=Y_1(u_1).
	\]
	Local uniqueness of the inverse of $q$, together with the
	connectedness of the intersection, implies that $Y_0$ and $Y_1$
	agree throughout their common domain. Hence, they define a
	smooth map
	\[
	Y:\Sph(P)\longrightarrow U\subseteq\Sigma
	\]
	satisfying $q\circ Y=\Id$.
	
	This identity implies that $Y$ is injective and that its
	differential is invertible everywhere. Thus its image is open
	in $\Sigma$. The image is also compact, hence closed, because
	$\Sph(P)$ is compact. Since $\Sigma$ is connected, we conclude
	that
	\[
	Y(\Sph(P))=\Sigma.
	\]
	It follows that $Y$ is a diffeomorphism and hence that $\Sigma$
	is diffeomorphic to $\Sph^{n-1}$.
	
	Finally, applying \eqref{pr:branch-control} to the two inverse
	branches and using that their images cover $\Sigma$, we obtain
	\[
	\sup_\Sigma\bigl(|Q-\Pi|+|h-h_0|\bigr)
	\le C_0(C_0+1)E^{1/n}.
	\]
	Since $\Pi=Q(x_0)$, this proves the asserted estimate
	\[
	\sup_\Sigma|Q-Q(x_0)|\le CE^{1/n}.
	\]
	The proof is complete.
\end{proof}

We can now complete the proof of Theorem~\ref{thm:proper}. The idea is
to find, on each end, a level set of $t$ to which
Lemma~\ref{pr:spherical-slice} applies after rescaling. The lower bound
on $|Q(x_0)X(x_0)|$ in the lemma is obtained from \eqref{eq:chord-ratio},
and the smallness of the energy $E$ from the finiteness of the total
curvature.

\begin{proof}[Proof of the compactification assertion of Theorem~\ref{thm:proper}]
	Let $t=t_a$ and $T$ be as in the proof of
	Proposition~\ref{pr:finite-exhaustion}, and fix $o\in M$ with $t(o)<T$.
	Let $V$ be one of the components $V_1,\ldots,V_e$ of $\{t>T\}$. Its level
	sets $L_s=V\cap\{t=s\}$, $s>T$, are connected, and they are diffeomorphic
	to each other by the gradient flow of $t$. Therefore it suffices to show
	that one of them is diffeomorphic to $\Sph^{n-1}$.
	
	Let $Q$ denote the orthogonal projection onto $dF(TM)$, and put
	$\omega=F/t-a$, so that $|\omega|=1$. Differentiating the equation
	$|F-ta|=t$ as in the proof of Proposition~\ref{pr:finite-exhaustion},
	we obtain
	\[
	dF(\nabla t)=\frac{Q\omega}{1+\langle a,\omega\rangle},
	\qquad |\nabla t|\le2 .
	\]
	
	We first find levels $s$ on which $|Q\omega|$ is bounded from below at
	some point. For $R>T$ choose $z_R\in L_{3R}$. By \eqref{pr:sphere-radii}
	and \eqref{eq:chord-ratio}, a unit-speed minimizing geodesic $\gamma$
	from $o$ to $z_R$ has length at most $DR$ for a constant $D$ independent
	of $R$, provided $R$ is sufficiently large. After its last crossing of
	$\{t=T\}$, the geodesic $\gamma$ stays in $V$. Write $h=t\circ\gamma$ on
	this final segment; its image contains $[R,2R]$. Choose
	$0<\sigma<1/(4D)$. By the one-dimensional area formula, the image of
	$\{|h'|<\sigma\}$ has length at most $\sigma DR<R/4$. Hence there is a set
	$J_R\subset[R,2R]$ of measure at least $3R/4$ such that every $s\in J_R$
	has a point $x_s\in L_s$ with $|\nabla t(x_s)|\ge|h'|\ge\sigma$. Since
	$|a|<1/2$, it follows that
	\[
	|Q(x_s)\omega(x_s)|\ge\sigma/2\qquad(s\in J_R).
	\]
	
	Next we choose $s\in J_R$ so that the total curvature on $L_s$ is small.
	Since $|\nabla t|\le2$, the coarea formula gives
	\[
	\int_R^{2R}\int_{L_s}|A|^n\dd v_{L_s}\dd s
	\le 2\int_{\{t\ge R\}}|A|^n\dd v_g\longrightarrow0
	\qquad(R\to\infty).
	\]
	Since $J_R$ has measure at least $3R/4$, there is $s\in J_R$ such that
	$s\int_{L_s}|A|^n\dd v_{L_s}=o(1)$ as $R\to\infty$.
	
	Now let $N=n+p$ and consider the immersion $X=F/s-a$ of $L_s$ into
	$\Sph^{N-1}$, which induces the metric $\widetilde g=s^{-2}g|_{L_s}$.
	The tangent planes $dF(T_xM)$, $x\in L_s$, contain $dX(T_xL_s)$. In the
	splitting into tangent and normal parts, the two off-diagonal blocks of
	$dQ(Z)$ are $A(Z,\cdot)$ and its adjoint, and the diagonal blocks vanish.
	Indeed, differentiating $Q\,dF(Y)=dF(Y)$ gives the normal block, and
	$Q=Q^*=Q^2$ gives the others. Hence $|dQ|_g^2=2|A|^2$ on $M$. Restricting
	to $L_s$ and rescaling its $(n-1)$-dimensional volume, we obtain
	\[
	\int_{L_s}|dQ|_{\widetilde g}^n\dd v_{\widetilde g}
	\le 2^{n/2}s\int_{L_s}|A|^n\dd v_{L_s}=o(1)
	\qquad(R\to\infty).
	\]
	Moreover, $X(x_s)=\omega(x_s)$, so that $|Q(x_s)X(x_s)|\ge\sigma/2$.
	Thus, for $R$ sufficiently large, Lemma~\ref{pr:spherical-slice} applies
	to $X$ with $\kappa=\sigma/2$, and $L_s$ is diffeomorphic to
	$\Sph^{n-1}$. Applying this to each end and flowing back to the level
	$T$, we obtain diffeomorphisms $\phi_i:L_i\to\Sph^{n-1}$,
	$1\le i\le e$.
	
	It remains to construct $\widehat M$. Adjoin a point $q_i$ to each
	$V_i=L_i\times(T,\infty)$, and define, in the product coordinates,
	\[
	\Psi_i(y,s)=e^{T-s}\phi_i(y)\quad (s>T),\qquad \Psi_i(q_i)=0 .
	\]
	By polar coordinates, $\Psi_i$ is a diffeomorphism from $V_i$ onto
	$B_1^n\setminus\{0\}$. Taking $\Psi_i$ as a chart onto $B_1^n$, we thus
	extend the smooth structure of $M$ across $q_i$. Since the collars $V_i$
	are disjoint, these charts define a smooth manifold
	$\widehat M=M\cup\{q_1,\ldots,q_e\}$ without boundary. It is compact,
	since it is covered by the compact sublevel set $\{t\le T+\log2\}$ and
	the closed coordinate balls $\Psi_i^{-1}(\overline B_{1/2}^n)$,
	$1\le i\le e$. This proves \eqref{eq:compactification}.
\end{proof}

We consider an oriented hypersurface. Combining the
estimate on the level sets obtained above with the spherical image
theorem of Hartman and Nirenberg, we show that the Gauss map extends
continuously across each point $q_i$ near which the Gauss--Kronecker
curvature does not change sign. This is the analogue of the result of
do Carmo and Elbert~\cite[Theorem~1.1]{DoCarmoElbert} mentioned in the
introduction.

\begin{corollary}\label{cor:gauss-extension}
	Assume the hypotheses of Theorem~\ref{thm:proper}, with $p=1$ and $M$ oriented.
	Let $\mathcal N:M\to\Sph^n$ be the unit normal Gauss map. At each point
	$q_i\in\widehat M$ given by \eqref{eq:compactification} for which the Gauss--Kronecker curvature $\det S_{\mathcal N}$ has a
	fixed sign in a punctured neighborhood of $q_i$, the map $\mathcal N$
	extends continuously to $q_i$.
\end{corollary}

\begin{proof}
	Fix such a point $q_i$, and let $V=V_i$ be the corresponding end, with
	the level sets $L_s$ and the projection $Q$ as in the preceding proof.
	Letting $R\to\infty$ in that proof and applying the estimate for
	$\sup|Q-Q(x_0)|$ in Lemma~\ref{pr:spherical-slice}, we obtain levels
	$s_j\uparrow\infty$ and points $x_j\in L_{s_j}$ such that
	\[
	\sup_{L_{s_j}}|Q-Q(x_j)|\longrightarrow0 .
	\]
	In codimension one $\Id-Q=\mathcal N\otimes\mathcal N$. Thus the
	normals on $L_{s_j}$ lie in two shrinking antipodal caps centered at
	$\pm\mathcal N(x_j)$. Since $L_{s_j}$ is connected, its image lies in
	the cap about $\mathcal N(x_j)$ for all large $j$. Passing to a
	subsequence, assume that $\mathcal N(x_j)\to\xi\in\Sph^n$.
	
	Let $W_j=V\cap\{s_j\le t\le s_{j+1}\}$ for consecutive levels of
	this subsequence. This is a compact connected slab whose boundary is
	$L_{s_j}\cup L_{s_{j+1}}$. The Jacobian of $\mathcal N$ has fixed
	sign on $W_j$ for large $j$. The spherical image theorem of Hartman
	and Nirenberg~\cite[Theorem~II$'$]{HartmanNirenberg} gives
	\[
	\partial\bigl(\mathcal N(W_j)\bigr)
	\subseteq\mathcal N(\partial W_j)
	\]
	with boundary taken in $\Sph^n$. Fix $0<\delta<\pi/2$. For large $j$
	the boundary image is contained in the spherical ball $B_\delta(\xi)$.
	On the connected set $D=\Sph^n\setminus\overline B_\delta(\xi)$ the
	set $\mathcal N(W_j)\cap D$ therefore has empty relative boundary.
	If it meets $D$, it contains $D$. On the other hand, the area formula
	and the arithmetic--geometric mean inequality give
	\[
	\Vol_n\bigl(\mathcal N(W_j)\bigr)
	\le\int_{W_j}|\det S_{\mathcal N}|\dd v_g
	\le n^{-n/2}\int_{\{t\ge s_j\}}|A|^n\dd v_g\longrightarrow0 .
	\]
	Since $D$ has positive volume, $\mathcal N(W_j)\subset
	\overline B_\delta(\xi)$ for all large $j$. The consecutive slabs
	cover a neighborhood of the puncture. Letting $\delta\downarrow0$
	proves that $\mathcal N$ extends there with value $\xi$.
\end{proof}

The sign condition in Corollary~\ref{cor:gauss-extension} cannot simply
be dropped. The following example, mentioned in the introduction, shows
that the Gauss map need not extend continuously in general, even for an
entire graph.

\begin{remark}
	Let $b(r)$ be smooth, constant near zero, and equal to
	$\sin(\log\log r)$ for $r\ge e^2$. Consider the entire graph in
	$\R^{n+1}$ of $f(x)=x_1 b(|x|)$, with its upward unit normal.
	Writing $r=|x|$, we have $|Df|\le C$ and, for $r\ge e^2$,
	\[
	|D^2f|\le C\bigl(|b'(r)|+r|b''(r)|\bigr)\le\frac{C}{r\log r}.
	\]
	The graph metric dominates the Euclidean metric and its volume density
	is bounded. Since $|A|\le|D^2 f|$, the graph is complete and its
	curvature integral outside $r=e^2$ is bounded by
	$C\int_{e^2}^\infty dr/(r(\log r)^n)<\infty$. It has one end.
	At $x=re_2$ its normal is $(-b(r)e_1,1)/\sqrt{1+b(r)^2}$. Taking
	sequences $r_k\to\infty$ with $b(r_k)=1$ and with $b(r_k)=-1$, we obtain
	two distinct limits of the normal at the same point of $\widehat M$.
\end{remark}

\section{Indexwise Chern--Lashof inequality}\label{ix:section}

For a compact immersed manifold the Chern--Lashof inequality~\cite{CL} is
obtained by counting the critical points of height functions. For the
corresponding integrals with prescribed index, see Shiohama and
Xu~\cite{ShiohamaXu} and Vlachos~\cite{Vlachos}. For noncompact manifolds
with finitely many ends, we refer to Van
Gemmeren~\cite{VanGemmeren1996,VanGemmeren1998}.

Our situation is the following. By Theorem~\ref{thm:proper} the immersion $F$
is proper, so the sublevel sets of
\[
f_y=\tfrac12|F-y|^2,\qquad y\in\R^{n+p},
\]
are compact. We apply Morse theory to these sets and then average over $y$.
Unlike the height-function approach on a compact core, this requires neither a
description of the geometry of the ends nor a priori finiteness of the
topology. 

For a normal vector $\nu$ we write $S_\nu$ for the shape operator, defined by
\[
g(S_\nu X,Y)=\langle A(X,Y),\nu\rangle ,
\]
and $\ind S_\nu$ for the number of its negative eigenvalues, counted with
multiplicity.

\begin{proposition}\label{prop:index}
	Let $F:(M^n,g)\to\R^{n+p}$ be a smooth proper isometric immersion of a
	manifold without boundary, and let $\int_M|A|^n\dd v_g<\infty$. Then, for
	every field $\mathbb K$ and every $1\le j\le n-1$,
	\begin{equation}\label{ix:betti}
		\dim_{\mathbb K}H_j(M;\mathbb K)
		\le \frac{1}{\Vol(\Sph^{n+p-1})}
		\int_M\int_{\substack{\nu\in\Sph(N_xM)\\\ind S_\nu=j}}
		|\det S_\nu|\dd\nu\dd v_g <\infty .
	\end{equation}
\end{proposition}

By Theorem~\ref{thm:proper}, \eqref{ix:betti} holds for every complete
connected noncompact immersion of finite total curvature. Note that
Proposition~\ref{prop:index} requires only the properness of $F$; in
particular, its proof does not use the compactification
\eqref{eq:compactification}.

\subsection{The indexwise integrals}

For $0\le j\le n$ put
\begin{equation}\label{ix:tau}
	\tau_j=\frac{1}{\Vol(\Sph^{n+p-1})}
	\int_M\int_{\substack{\nu\in\Sph(N_xM)\\\ind S_\nu=j}}
	|\det S_\nu|\dd\nu\dd v_g .
\end{equation}
The measure on the unit normal sphere $\Sph(N_xM)$ is the round measure, and
the counting measure when $p=1$. Take an
orthonormal tangent frame $\{e_i\}$,
\begin{equation}\label{ix:Sv}
	|S_v|^2=\sum_{i,j=1}^n\langle A(e_i,e_j),v\rangle^2\le|v|^2|A|^2
	\qquad(v\in N_xM),
\end{equation}
and each eigenvalue of $S_v$ is bounded in absolute value by $|S_v|$. Hence
\begin{equation}\label{ix:detbound}
	|\det S_\nu|\le|S_\nu|^n\le|A|^n\qquad(|\nu|=1).
\end{equation}
Taking integration, we get that (\ref{ix:tau}) is finite.

Replacing $\nu$ by $-\nu$ in \eqref{ix:tau} and using
$\ind(-S_\nu)=n-\ind S_\nu$ when $\det S_\nu\ne0$, we obtain
\begin{equation}\label{ix:pair}
	\tau_j=\tau_{n-j},\qquad
	\sum_{j=0}^n\tau_j=
	\frac{1}{\Vol(\Sph^{n+p-1})}
	\int_M\int_{\Sph(N_xM)}|\det S_\nu|\dd\nu\dd v_g .
\end{equation}

\subsection{Averaging the critical points}

Let $B_T$ be the ball of radius $T$ about the origin in $\R^{n+p}$.

\begin{proposition}
	\label{prop:average}
	Let $F$ be as in Proposition~\ref{prop:index}. For each $y$ for which $f_y$ is
	Morse, let $m_{j,T}(y)$ be the number of its index-$j$ critical points $x$
	with $|F(x)-y|\le2T$; put $m_{j,T}(y)=0$ at the remaining centers $y$. Then,
	for $1\le j\le n$,
	\begin{equation}\label{ix:limit}
		\lim_{T\to\infty}\frac{1}{\Vol(B_T)}\int_{B_T}m_{j,T}(y)\dd y=\tau_j .
	\end{equation}
\end{proposition}

\begin{proof}
	Let $NM$ be the normal bundle and
	\[
	\Psi:NM\longrightarrow\R^{n+p},\qquad \Psi(x,v)=F(x)+v .
	\]
	
	For a tangent vector $X$,
	\[
	X(f_y)=\langle F-y,dF(X)\rangle .
	\]
	Hence $x$ is a critical point of $f_y$ if and only if $v=y-F(x)$ is normal at
	$x$, that is, $\Psi(x,v)=y$. Thus
	\begin{equation}\label{ix:bijection}
		x\longmapsto(x,y-F(x))
	\end{equation}
	is a bijection from the critical points of $f_y$ onto $\Psi^{-1}(y)$.
	Distinct points of $M$ with the same image are counted separately.
	
	Let $\overline\nabla$ be the
	Euclidean connection. By the Gauss formula
	$\overline\nabla_XdF(Y)=dF(\nabla_XY)+A(X,Y)$. At a critical point, with
	$v=y-F(x)$,
	\begin{align*}
		\Hess f_y(X,Y)
		&=X(Y(f_y))-(\nabla_XY)(f_y)\\
		&=\langle dF(X),dF(Y)\rangle
		+\langle F-y,\overline\nabla_XdF(Y)-dF(\nabla_XY)\rangle\\
		&=g(X,Y)+\langle F-y,A(X,Y)\rangle
		=g\bigl((\Id-S_v)X,Y\bigr).
	\end{align*}
	Therefore the critical point is nondegenerate if and only if
	$\det(\Id-S_v)\ne0$, and in that case
	\begin{equation}\label{ix:index}
		\text{Morse index of }f_y\text{ at }x=\ind(\Id-S_v).
	\end{equation}
	
	Split $T_{(x,v)}NM$
	into horizontal and vertical subspaces by means of the normal connection. The
	connection metric identifies them isometrically with $T_xM$ and $N_xM$, and
	makes them orthogonal. Let $X\in T_xM$ and $W\in N_xM$. Take a curve $\gamma$
	with $\gamma(0)=x$, $\gamma'(0)=X$, and a parallel normal field $v(t)$ along
	$\gamma$ with $v(0)=v$. The lifts are
	\[
	X^H=\frac{\dd}{\dd t}\Big|_{t=0}\bigl(\gamma(t),v(t)\bigr),\qquad
	W^V=\frac{\dd}{\dd t}\Big|_{t=0}(x,v+tW).
	\]
	Since $\nabla^\perp_{\gamma'}v=0$, the Weingarten formula gives
	\[
	d\Psi(X^H)=dF(X)+\overline\nabla_Xv=dF\bigl((\Id-S_v)X\bigr),\qquad
	d\Psi(W^V)=W .
	\]
	In orthonormal tangent and normal frames the matrix of $d\Psi$ is block
	diagonal, with blocks $\Id-S_v$ and $\Id$. Hence, with respect to the volume
	element $\dd v\dd v_g$ of $NM$,
	\begin{equation}\label{ix:jacobian}
		J\Psi(x,v)=|\det(\Id-S_v)| .
	\end{equation}
	
	By \eqref{ix:index}, $y$ is
	a regular value of $\Psi$ if and only if $f_y$ is Morse. By Sard's theorem
	almost every $y$ is such a value; the remaining centers form a null set, so
	the convention $m_{j,T}=0$ there does not affect any integral. For a regular
	value $y$ the critical points of $f_y$ form a closed discrete set, and the
	region $|F-y|\le2T$ is compact by properness of $F$. Hence $m_{j,T}(y)$ is
	finite.
	
	By \eqref{ix:bijection} and \eqref{ix:index}, $m_{j,T}(y)$ is the number of
	points of $\Psi^{-1}(y)$ in the measurable set
	\[
	\bigl\{(x,v)\in NM:\ |v|\le2T,\ \ind(\Id-S_v)=j\bigr\}.
	\]
	The area formula~\cite[Sect.~3.2]{Federer} and \eqref{ix:jacobian} therefore
	give
	\begin{equation}\label{ix:area}
		\int_{B_T}m_{j,T}(y)\dd y
		=\int_M\int_{\substack{v\in N_xM,\ |v|\le2T\\
				|F(x)+v|<T,\ \ind(\Id-S_v)=j}}
		|\det(\Id-S_v)|\dd v\dd v_g .
	\end{equation}
	
	Put $v=Tw$ in each normal fiber.
	Then
	\[
	\Id-S_v=T\bigl(T^{-1}\Id-S_w\bigr),\qquad \dd v=T^p\dd w,
	\]
	\[
	|\det(\Id-S_v)|=T^n|\det(T^{-1}\Id-S_w)| .
	\]
	Multiplication by $T>0$ preserves the index. Since
	$\Vol(B_T)=T^{n+p}\Vol(B_1^{n+p})$, the factors $T^n$ and $T^p$ cancel, and
	\eqref{ix:area} becomes
	\begin{equation}\label{ix:average}
		\frac{1}{\Vol(B_T)}\int_{B_T}m_{j,T}(y)\dd y
		=\frac{1}{\Vol(B_1^{n+p})}\int_M
		\int_{\substack{w\in N_xM,\ |w|\le2\\
				|w+F(x)/T|<1\\ \ind(T^{-1}\Id-S_w)=j}}
		|\det(T^{-1}\Id-S_w)|\dd w\dd v_g .
	\end{equation}
	
	Suppose that
	$\ind(T^{-1}\Id-S_w)=j\ge1$. Then at least one eigenvalue of $S_w$ exceeds
	$T^{-1}$, so $T^{-1}<|S_w|$, and by \eqref{ix:Sv}
	\begin{equation}\label{ix:majorant}
		|\det(T^{-1}\Id-S_w)|\le\bigl(T^{-1}+|S_w|\bigr)^n
		\le2^n|S_w|^n\le4^n|A(x)|^n\qquad(|w|\le2).
	\end{equation}
	Here the hypothesis $j\ge1$ is essential: for $j=0$ the bound $T^{-1}<|S_w|$
	may fail. Extending the integrand of \eqref{ix:average} by zero outside its
	domain, we see that it is dominated by
	$4^n|A(x)|^n\mathbf1_{\{|w|\le2\}}$, whose integral is
	\[
	4^n2^p\Vol(B_1^p)\int_M|A|^n\dd v_g<\infty .
	\]
	
	Fix $x$ and $w$ with
	$|w|\ne1$. The condition $|w+F(x)/T|<1$ becomes $|w|<1$ as $T\to\infty$, and
	the sphere $|w|=1$ is a null set in each fiber. If $\det S_w\ne0$, then for
	large $T$ the negative eigenvalues of $T^{-1}\Id-S_w$ are exactly those
	corresponding to the positive eigenvalues of $S_w$, so its index is
	$n-\ind S_w$. If $S_w$ is singular, the determinant tends to zero whatever the
	index. By the integrable majorant above and dominated convergence we may let
	$T\to\infty$ in
	\eqref{ix:average}. Writing $w=r\nu$ in polar coordinates, so that
	$S_w=rS_\nu$, $|\det S_w|=r^n|\det S_\nu|$ and $\dd w=r^{p-1}\dd r\dd\nu$, and
	using
	\[
	\int_0^1r^{n+p-1}\dd r=\frac1{n+p},\qquad
	(n+p)\Vol(B_1^{n+p})=\Vol(\Sph^{n+p-1}),
	\]
	we obtain
	\[
	\lim_{T\to\infty}\frac1{\Vol(B_T)}\int_{B_T}m_{j,T}(y)\dd y
	=\frac1{\Vol(\Sph^{n+p-1})}
	\int_M\int_{\substack{\nu\in\Sph(N_xM)\\\ind S_\nu=n-j}}
	|\det S_\nu|\dd\nu\dd v_g
	=\tau_{n-j}=\tau_j ,
	\]
	the last equality by \eqref{ix:pair}.
\end{proof}

\subsection{Proof of Proposition~\ref{prop:index}}

\begin{proof}[Proof of Proposition~\ref{prop:index}]
	The finiteness of the integral in \eqref{ix:betti} follows from
	\eqref{ix:detbound}. Fix $1\le j\le n-1$, and let $q$ be the number of some
	linearly independent classes in $H_j(M;\mathbb K)$. We must show
	$q\le\tau_j$.
	
	Choose cycles representing these classes and let $K$ be the union of their
	supports. Singular cycles are finite chains, so $K$ is compact. Take $T$ so
	large that $|F|\le T/2$ on $K$. For $y\in B_T$ and $x\in K$,
	\begin{equation}\label{ix:K}
		|F(x)-y|\le|F(x)|+|y|\le\frac{3T}{2},\qquad
		f_y(x)\le\frac12\Bigl(\frac{3T}{2}\Bigr)^2 .
	\end{equation}
	Let $y\in B_T$ be a regular value of $\Psi$. The critical values of $f_y$
	below $\frac12(2T)^2$ are finite in number, as shown in the proof of
	Proposition~\ref{prop:average}.
	So we may choose a regular value $c$ of $f_y$ with
	\begin{equation}\label{ix:c}
		\frac12\Bigl(\frac{3T}{2}\Bigr)^2<c<\frac12(2T)^2 .
	\end{equation}
	Put $M_c=\{f_y\le c\}$. It is compact, and $K\subset\operatorname{int}M_c$ by
	\eqref{ix:K}.
	
	The $q$ classes stay linearly
	independent in $H_j(M_c;\mathbb K)$: a relation among them in $M_c$ would push
	forward to the same relation in $M$. We do not need the inclusion to be
	injective on the whole homology group. By Morse
	theory~\cite[Theorem~3.5]{Milnor}, $M_c$ has the homotopy type of a CW complex
	with one $k$-cell for each critical point of $f_y$ of index $k$ in $M_c$;
	critical points sharing a critical value are handled in disjoint
	neighborhoods. The $j$-th cellular chain group has one basis element per
	$j$-cell, so $\dim_{\mathbb K}H_j(M_c;\mathbb K)$ is at most the number of
	such cells. By \eqref{ix:c}, every point of $M_c$ satisfies
	$|F-y|\le\sqrt{2c}<2T$, so all these critical points are counted by
	$m_{j,T}(y)$. Hence
	\[
	q\le\dim_{\mathbb K}H_j(M_c;\mathbb K)\le m_{j,T}(y)
	\]
	for every regular value $y\in B_T$ of $\Psi$.
	
	Integrating over $B_T$ and letting
	$T\to\infty$, Proposition~\ref{prop:average} gives
	\[
	q\le\lim_{T\to\infty}\frac1{\Vol(B_T)}\int_{B_T}m_{j,T}(y)\dd y=\tau_j .
	\]
	Since $q$ was arbitrary, the proposition follows.
\end{proof}

\section{Curvature estimates and Betti numbers}\label{sec:lower}

In this section we prove the inequalities in Theorem~\ref{thm:main} by
combining Proposition~\ref{prop:index} with the structure of the ends given
by Theorem~\ref{thm:proper}. For $j=n-1$, Proposition~\ref{prop:index} only
bounds the $(n-1)$st Betti number of $M$. Since the ends of $M$ are
spherical, this estimate can be improved to a bound involving the number of
ends and the minimum number of generators of the fundamental group
(Proposition~\ref{prop:rank-index}).

\subsection{The compact core and reverse handles}

\begin{lemma}\label{lem:compact-core}
	Let $M$ and $\widehat M$ be as in Theorem~\ref{thm:proper}, and $e=e(M)$.
	The inclusion into $\widehat M$ induces an isomorphism on fundamental groups
	and on homology in degrees $0\le j\le n-2$ (with any field coefficients).
	If $\mathbb K$ has characteristic two, or $\widehat M$ is orientable over
	$\mathbb K$, then
	\begin{equation}\label{eq:spherical-core}
		b_{n-1}(M;\mathbb K)=b_{n-1}(\widehat M;\mathbb K)+e-1
		=b_1(\widehat M;\mathbb K)+e-1.
	\end{equation}
\end{lemma}

\begin{proof}
	Remove disjoint open coordinate balls about the punctures to obtain a
	compact connected core $K$, with $\partial K$ the union of $e$ spheres
	$\Sph^{n-1}$. The inclusion $K\hookrightarrow M$ is a homotopy equivalence
	by the product structure of the ends. Since $\widehat M$ is obtained by
	attaching $n$-balls along simply connected spheres ($n\ge3$), van Kampen's
	theorem gives the assertion for fundamental groups. Excision gives
	$H_i(\widehat M,K;\mathbb K)=0$ for $i\ne n$ and
	$H_n(\widehat M,K;\mathbb K)\cong\mathbb K^e$, so the long exact sequence
	gives the homology isomorphisms for $i\le n-2$. Under the stated coefficient
	condition, the fundamental class of $\widehat M$ maps to a nonzero vector
	in $\mathbb K^e$ (each local coefficient is a unit). Since $H_n(K)=0$,
	exactness yields the first equality of \eqref{eq:spherical-core}; Poincar\'e
	duality gives the second.
\end{proof}

\begin{lemma}\label{lem:reverse-handles}
	Let $M$ be the interior of a compact connected smooth $n$-manifold with
	$e$ spherical ends, $n\ge3$. Fix a compact connected core $K$ with complement
	consisting of $e$ open spherical collars. Suppose a compact connected
	smooth submanifold $W$ with boundary contains $K$ in its interior and has a
	handle decomposition with $h_j$ handles of index $j$. Then
	\begin{equation}\label{eq:reverse-count}
		h_{n-1}\ge e-1+\rank\pi_1(M).
	\end{equation}
\end{lemma}

\begin{proof}
	Set $U=M\setminus\operatorname{int}W$. Every component of $U$ lies in a
	single end collar because $K\subset\operatorname{int}W$. Each of the $e$
	ends contains a tail disjoint from $W$, hence $U$ has at least $e$ components.
	There are finitely many components: each must meet $\partial W$ by
	connectedness of $M$, and a collar of a boundary component belongs to a
	single component of $U$. Write $c=\#\pi_0(U)\ge e$. Each component of $U$
	has trivial image in $\pi_1(M)$ (with any basepoint path), since it is
	contained in a simply connected spherical collar. It need not itself be
	simply connected.
	
	Turn the handle decomposition of $W$ upside down, and attach its dual
	handles to $U$. The relative indices are $n-j$ for original index $j$.
	Thus there are $h_n$ new zero-handles and $h_{n-1}$ one-handles. After the
	zero- and one-handles, the resulting space must be connected, since
	higher-index handles have connected attaching regions and cannot connect
	different components. The graph with vertices given by the $c$ components
	of $U$ and the $h_n$ zero-handles, and edges given by the one-handles, is
	therefore connected. A spanning tree uses $c+h_n-1$ of its edges. By van
	Kampen, after killing the images of the fundamental groups of the initial
	components, the fundamental group of the space obtained using these handles
	is generated by the remaining $h_{n-1}-(c+h_n-1)$ edges. Attaching handles of
	index two only imposes relations, and higher-index handles do not introduce
	new generators. Since the initial component groups have trivial image in
	$\pi_1(M)$, it follows that
	\[
	\rank\pi_1(M)\le h_{n-1}-c-h_n+1\le h_{n-1}-e+1.
	\]
	This is \eqref{eq:reverse-count}.
\end{proof}

\begin{proposition}\label{prop:rank-index}
	Under the hypotheses of Theorem~\ref{thm:proper}, the integrals
	$\tau_j$ defined in \eqref{ix:tau} satisfy
	\begin{equation}\label{eq:rank-index}
		\tau_1=\tau_{n-1}\ge e(M)-1+\rank\pi_1(M).
	\end{equation}
\end{proposition}

\begin{proof}
	Fix a compact connected core $K$ as in Lemma~\ref{lem:reverse-handles}.
	For all sufficiently large $T$, $|F|\le T/2$ on $K$. For every regular
	center $y\in B_T$, the construction in the proof of
	Proposition~\ref{prop:index} gives a regular value $c_y$ satisfying
	\eqref{ix:c}. The connected component $W$ of $\{f_y\le c_y\}$ containing
	$K$ is compact and contains $K$ in its interior. Its handle decomposition
	is provided by the Morse critical points of $f_y$ in $W$, all of which
	satisfy $|F-y|<2T$. Lemma~\ref{lem:reverse-handles} implies
	\[
	m_{n-1,T}(y)\ge h_{n-1}(W)\ge e(M)-1+\rank\pi_1(M).
	\]
	This holds for almost every $y\in B_T$. Average over $B_T$ and use
	Proposition~\ref{prop:average} as $T\to\infty$. Symmetry
	\eqref{ix:pair} yields \eqref{eq:rank-index}.
\end{proof}

\subsection{The fiberwise curvature estimate}

The next inequality is due to Zhou~\cite[Lemma~4.3]{ZhouSignature}. We give
the proof, including the equality case, for a general submanifold. Recall that
the first normal space at $x$ is
\[
N_1(x)=\operatorname{span}\{A(X,Y):X,Y\in T_xM\}\subset N_xM .
\]

\begin{lemma}\label{lem:moment}
	For every $x\in M$,
	\begin{equation}\label{eq:moment}
		\int_{\Sph(N_xM)}|S_\nu|^n\dd\nu
		\le\frac{2\Vol(\Sph^{n+p-1})}{\Vol(\Sph^n)}\,|A(x)|^n .
	\end{equation}
	If $A(x)\ne0$, equality holds if and only if $\dim N_1(x)=1$.
\end{lemma}

\begin{proof}
	We may assume $A(x)\ne0$. Take orthonormal frames $\{e_i\}$ of $T_xM$ and
	$\{\xi_\alpha\}$ of $N_xM$, and put
	$h_{ij}^\alpha=\langle A(e_i,e_j),\xi_\alpha\rangle$.
	
	The matrix
	\[
	B_{\alpha\beta}=\sum_{i,j=1}^nh_{ij}^\alpha h_{ij}^\beta
	\]
	is symmetric and nonnegative definite, and for
	$\nu=\sum_\alpha\nu_\alpha\xi_\alpha$,
	\begin{equation}\label{eq:B}
		|S_\nu|^2=\sum_{\alpha,\beta=1}^pB_{\alpha\beta}\nu_\alpha\nu_\beta,
		\qquad \tr B=\sum_{\alpha,i,j}(h_{ij}^\alpha)^2=|A|^2 .
	\end{equation}
	Choose the normal frame so that
	$B_{\alpha\beta}=\lambda_\alpha\delta_{\alpha\beta}$ with $\lambda_\alpha\ge0$;
	then $\sum_\alpha\lambda_\alpha=|A|^2$. Since $u\mapsto u^{n/2}$ is convex,
	Jensen's inequality for the weights $\lambda_\alpha/|A|^2$ gives
	\begin{equation}\label{eq:jensen}
		|S_\nu|^n
		=|A|^n\Bigl(\sum_{\alpha=1}^p
		\frac{\lambda_\alpha}{|A|^2}\nu_\alpha^2\Bigr)^{n/2}
		\le|A|^{n-2}\sum_{\alpha=1}^p\lambda_\alpha|\nu_\alpha|^n .
	\end{equation}
	
	By rotational invariance,
	$\int_{\Sph^{p-1}}|\nu_\alpha|^n\dd\nu$ does not depend on $\alpha$. Let
	$p\ge2$ and write $\nu=(u,\sqrt{1-u^2}\,\omega)$ with $-1<u<1$ and
	$\omega\in\Sph^{p-2}$. The round metric is
	$(1-u^2)^{-1}\dd u^2+(1-u^2)g_{\Sph^{p-2}}$, so its volume element is
	$(1-u^2)^{(p-3)/2}\dd u\dd\omega$. The substitution $v=u^2$ on $0<u<1$ turns
	the integral into a beta integral. Using
	$B(\mathfrak a,\mathfrak b)=\Gamma(\mathfrak a)\Gamma(\mathfrak b)/
	\Gamma(\mathfrak a+\mathfrak b)$ and
	$\Vol(\Sph^d)=2\pi^{(d+1)/2}/\Gamma((d+1)/2)$, we get
	\begin{align}
		\int_{\Sph^{p-1}}|\nu_1|^n\dd\nu
		&=2\Vol(\Sph^{p-2})\int_0^1u^n(1-u^2)^{(p-3)/2}\dd u
		=\Vol(\Sph^{p-2})\,B\Bigl(\frac{n+1}{2},\frac{p-1}{2}\Bigr)\nonumber\\
		&=\frac{2\pi^{(p-1)/2}\,\Gamma((n+1)/2)}{\Gamma((n+p)/2)}
		=\frac{2\Vol(\Sph^{n+p-1})}{\Vol(\Sph^n)} .\label{eq:beta}
	\end{align}
	For $p=1$ the integral equals $2$, and \eqref{eq:beta} again holds.
	
	Integrating \eqref{eq:jensen} over
	$\Sph(N_xM)$ and using \eqref{eq:beta} and $\sum_\alpha\lambda_\alpha=|A|^2$,
	\[
	\int_{\Sph(N_xM)}|S_\nu|^n\dd\nu
	\le|A|^{n-2}\frac{2\Vol(\Sph^{n+p-1})}{\Vol(\Sph^n)}
	\sum_{\alpha=1}^p\lambda_\alpha
	=\frac{2\Vol(\Sph^{n+p-1})}{\Vol(\Sph^n)}|A|^n .
	\]
	
	Since $n>2$, the function $u^{n/2}$ is
	strictly convex. If $\lambda_\alpha\lambda_\beta>0$ for some
	$\alpha\ne\beta$, then \eqref{eq:jensen} is strict on the open set
	$\nu_\alpha^2\ne\nu_\beta^2$, which has positive measure. Hence equality in
	\eqref{eq:moment} holds if and only if exactly one $\lambda_\alpha$ is
	positive, that is, $\rank B=1$. By \eqref{eq:B}, for
	$v=\sum_\alpha v_\alpha\xi_\alpha$,
	\[
	\sum_{\alpha,\beta}B_{\alpha\beta}v_\alpha v_\beta
	=\sum_{i,j}\langle A(e_i,e_j),v\rangle^2 ,
	\]
	so $\ker B=N_1(x)^\perp$ and $\rank B=\dim N_1(x)$.
\end{proof}

\begin{proposition}\label{prop:fiber}
	For every $x\in M$,
	\begin{equation}\label{eq:fiber}
		\int_{\Sph(N_xM)}|\det S_\nu|\dd\nu
		\le\frac{2\Vol(\Sph^{n+p-1})}{n^{n/2}\Vol(\Sph^n)}\,|A(x)|^n.
	\end{equation}
	If $A(x)\ne0$, equality holds if and only if $N_1(x)$ is a line and the shape
	operator in a unit direction of that line has eigenvalues of a common absolute
	value.
\end{proposition}

\begin{proof}
	Let $\kappa_1,\ldots,\kappa_n$ be the
	eigenvalues of $S_\nu$, $|\nu|=1$. By the arithmetic--geometric mean
	inequality,
	\begin{equation}\label{eq:amgm}
		|\det S_\nu|
		=\Bigl(\prod_{i=1}^n\kappa_i^2\Bigr)^{1/2}
		\le\Bigl(\frac1n\sum_{i=1}^n\kappa_i^2\Bigr)^{n/2}
		=n^{-n/2}|S_\nu|^n ,
	\end{equation}
	with equality if and only if $\kappa_1^2=\cdots=\kappa_n^2$. Integrating and
	applying Lemma~\ref{lem:moment},
	\begin{equation}\label{eq:fiber-chain}
		\int_{\Sph(N_xM)}|\det S_\nu|\dd\nu
		\le n^{-n/2}\int_{\Sph(N_xM)}|S_\nu|^n\dd\nu
		\le\frac{2\Vol(\Sph^{n+p-1})}{n^{n/2}\Vol(\Sph^n)}|A|^n .
	\end{equation}
	
	Let $A(x)\ne0$ and assume equality in
	\eqref{eq:fiber}. Both differences in \eqref{eq:fiber-chain} are nonnegative,
	so both inequalities are equalities. By Lemma~\ref{lem:moment},
	$N_1(x)=\R\xi$ for a unit vector $\xi$. Then
	$A(X,Y)=\langle A(X,Y),\xi\rangle\xi$, whence
	\begin{equation}\label{eq:S-prop}
		S_\nu=\langle\nu,\xi\rangle S_\xi .
	\end{equation}
	Both $|S_\nu|^n$ and $|\det S_\nu|$ thus acquire the factor
	$|\langle\nu,\xi\rangle|^n$, so equality in the first inequality of
	\eqref{eq:fiber-chain} reads
	\[
	\bigl(n^{-n/2}|S_\xi|^n-|\det S_\xi|\bigr)
	\int_{\Sph(N_xM)}|\langle\nu,\xi\rangle|^n\dd\nu=0 .
	\]
	The integral is positive, so $n^{-n/2}|S_\xi|^n=|\det S_\xi|$. By the equality
	case of \eqref{eq:amgm}, the eigenvalues of $S_\xi$ have a common absolute
	value. Conversely, these two conditions give equality in both inequalities of
	\eqref{eq:fiber-chain}.
\end{proof}

\subsection{Proof of the curvature inequalities}

\begin{proof}[Proof of the inequalities in Theorem~\ref{thm:main}]
	Integrating Proposition~\ref{prop:fiber} and using \eqref{ix:pair} gives
	\begin{equation}\label{eq:tau-sum}
		\sum_{j=0}^n\tau_j\le\frac{2}{n^{n/2}\Vol(\Sph^n)}\int_M|A|^n\dd v_g.
	\end{equation}
	By Proposition~\ref{prop:rank-index}, and since $1\ne n-1$,
	\[
	\tau_1+\tau_{n-1}\ge2(e(M)-1+\rank\pi_1(M)).
	\]
	For $2\le j\le n-2$ we have $\tau_j\ge\dim_{\mathbb K}H_j(M;\mathbb K)$ by
	Proposition~\ref{prop:index}. Adding these inequalities, and using
	$\tau_0,\tau_n\ge0$, gives
	\[
	\sum_{j=0}^n\tau_j\ge2(e(M)-1+\rank\pi_1(M))+\sum_{j=2}^{n-2}\dim_{\mathbb K}H_j(M;\mathbb K).
	\]
	Together with \eqref{eq:tau-sum} this proves \eqref{eq:topological-energy}
	and \eqref{eq:end}.
\end{proof}

\begin{proposition}\label{prop:betti}
	Let $F$ satisfy the hypotheses of Theorem~\ref{thm:main}.
	For a field $\mathbb K$, write $b_j(M;\mathbb K)=\dim_{\mathbb K}H_j(M;\mathbb K)$
	and $b_j=b_j(M;\mathbb K)$. If $n$ is odd, then
	\begin{equation}\label{eq:paired-odd}
		\begin{aligned}
			&\frac{1}{n^{n/2}\Vol(\Sph^n)}\int_M|A|^n\dd v_g\ge\frac12\sum_{j=0}^n\tau_j\\
			&\qquad\ge e(M)-1+\rank\pi_1(M)+\sum_{j=2}^{(n-1)/2}\max\{b_j,b_{n-j}\},
		\end{aligned}
	\end{equation}
	and if $n$ is even, then
	\begin{equation}\label{eq:paired-even}
		\begin{aligned}
			&\frac{1}{n^{n/2}\Vol(\Sph^n)}\int_M|A|^n\dd v_g\ge\frac12\sum_{j=0}^n\tau_j\\
			&\qquad\ge e(M)-1+\rank\pi_1(M)+\sum_{j=2}^{n/2-1}\max\{b_j,b_{n-j}\}
			+\tfrac12 b_{n/2}.
		\end{aligned}
	\end{equation}
	For coefficients in characteristic two, or if $\widehat M$ is orientable,
	these estimates imply
	\begin{equation}\label{eq:compactification-bound}
		\begin{aligned}
			&\frac{1}{n^{n/2}\Vol(\Sph^n)}\int_M|A|^n\dd v_g\ge\frac12\sum_{j=0}^n\tau_j\\
			&\qquad\ge e(M)-1+\frac12\sum_{j=1}^{n-1}b_j(\widehat M;\mathbb K).
		\end{aligned}
	\end{equation}
	Moreover, for every field $\mathbb K$ (without an orientability assumption),
	\begin{equation}\label{eq:total-betti}
		\sum_{j=0}^n b_j(M;\mathbb K)+e(M)-2\le\sum_{j=0}^n\tau_j.
	\end{equation}
\end{proposition}

\begin{proof}
	For $1\le j\le n-1$, \eqref{ix:pair} and Proposition~\ref{prop:index} give
	$\tau_j=\tau_{n-j}\ge\max\{b_j,b_{n-j}\}$. Pair the indices other than $1$
	and $n-1$, use \eqref{eq:rank-index} for that pair, and apply
	\eqref{eq:tau-sum}. This proves \eqref{eq:paired-odd} and
	\eqref{eq:paired-even}. In every coefficient field,
	$\rank\pi_1(M)\ge b_1(M;\mathbb K)$ since a generating set of $\pi_1(M)$
	also generates its abelianization and hence its first homology with field
	coefficients. By Lemma~\ref{lem:compact-core} and Poincar\'e duality on
	$\widehat M$, under the coefficient condition we have
	\[
	b_1(M;\mathbb K)=b_1(\widehat M;\mathbb K)=b_{n-1}(\widehat M;\mathbb K),
	\qquad b_j(M;\mathbb K)=b_j(\widehat M;\mathbb K)\quad(2\le j\le n-2).
	\]
	Substitution into \eqref{eq:topological-energy} gives
	\eqref{eq:compactification-bound}. To prove \eqref{eq:total-betti} without an orientability assumption, use
	\eqref{eq:rank-index} for $\tau_1$ and Proposition~\ref{prop:index}
	for $\tau_{n-1}$:
	\[
	\tau_1+\tau_{n-1}\ge e(M)-1+b_1(M;\mathbb K)+b_{n-1}(M;\mathbb K).
	\]
	Adding the estimates for $2\le j\le n-2$ and using $b_0(M)=1$ and
	$b_n(M)=0$ proves the asserted inequality for every field.
\end{proof}

\begin{remark}\label{rem:surface}
	When $n=2$, the arguments for properness, asymptotic distance and the
	compact core apply directly. Each boundary component of a compact
	surface is a circle, so capping it by a disk gives the compactification
	\eqref{eq:compactification}. In $\R^3$ the corresponding Gauss map assertion follows
	from White~\cite[Theorem~3]{White}. Proposition~\ref{prop:index} also applies,
	but the fiberwise estimate degenerates. Indeed, by symmetry
	the average of $\nu_\alpha\nu_\beta$ over $\Sph^{p-1}$ vanishes for
	$\alpha\ne\beta$ and equals $1/p$ for $\alpha=\beta$, since $|\nu|=1$. Hence
	\[
	\int_{\Sph^{p-1}}|S_\nu|^2\dd\nu=\frac{\Vol(\Sph^{p-1})}{p}|A|^2
	=\frac{2\Vol(\Sph^{p+1})}{\Vol(\Sph^2)}|A|^2
	\]
	always, and equality in \eqref{eq:moment} no longer forces
	$\dim N_1(x)=1$: the function $u^{n/2}$ is linear for $n=2$, so the strict
	convexity argument in the proof of Lemma~\ref{lem:moment} is unavailable. Moreover $1=n-1$, and the
	indexwise estimate and the integrated fiberwise inequality only give
	\[
	e(M)-1\le\dim_{\Ztwo}H_1(M;\Ztwo)\le\frac{1}{4\pi}\int_M|A|^2\dd v_g .
	\]
	For the sharp inequality in dimension two, see
	\eqref{eq:surface-number-of-ends}.
\end{remark}

\section{The equality case}\label{sec:rigid}

\subsection{The model immersion}

\begin{proposition}\label{prop:neck}
	The map $F_a$ of \eqref{eq:model} is a complete proper embedding with two
	ends, and
	\[
	\int_{\R\times\Sph^{n-1}}|A|^n\dd v_g=n^{n/2}\Vol(\Sph^n).
	\]
\end{proposition}

\begin{proof}
	For $V\in T_\theta\Sph^{n-1}$,
	\[
	dF_a(\partial_t)=(a\sinh t\,\theta,a),\qquad dF_a(V)=(a\cosh t\,V,0).
	\]
	Since $\langle\theta,V\rangle=0$ and $1+\sinh^2t=\cosh^2t$, these vectors are
	orthogonal with squared lengths $a^2\cosh^2t$ and $a^2\cosh^2t|V|^2$. Hence
	\[
	g=a^2\cosh^2t\,(\dd t^2+g_{\Sph^{n-1}}),\qquad
	\nu=(-\sech t\,\theta,\tanh t)
	\]
	is a unit normal. As $\cosh t\ge1$, the metric dominates $a^2$ times the
	complete product metric, so $g$ is complete. The last coordinate determines
	$t$, and then the first $n$ coordinates determine $\theta$; moreover
	$|F_a(t,\theta)|\ge a\cosh t\to\infty$ as $|t|\to\infty$. So $F_a$ is a proper
	embedding, and the two ends of the product are represented by the two exterior
	components of $[-R,R]\times\Sph^{n-1}$.
	
	Let $s=a\sinh t$ be the arclength
	parameter of the meridian, so that $F_a(s,\theta)=(r(s)\theta,z(s))$ with
	\[
	r=\sqrt{a^2+s^2},\quad z=a\arsinh(s/a),\quad
	r'=\frac sr,\quad z'=\frac ar,\quad
	r''=\frac{a^2}{r^3},\quad z''=-\frac{as}{r^3},
	\]
	and $(r')^2+(z')^2=1$. In terms of $s$ we have $\nu=(-z'\theta,r')$.
	Differentiating along a spherical vector $V$ gives $d\nu(V)=(-z'V,0)$, while
	$dF_a(V)=(rV,0)$; by the Weingarten formula the spherical principal curvature
	is $z'/r$, with multiplicity $n-1$. Along the meridian the acceleration is
	$(r''\theta,z'')$, so the remaining principal curvature is
	\[
	\bigl\langle(r''\theta,z''),(-z'\theta,r')\bigr\rangle
	=-r''z'+r'z''=-\frac{a}{r^2} .
	\]
	Hence the principal curvatures are
	\begin{equation}\label{eq:neck-spectrum}
		-k,k,\ldots,k,\qquad k=\frac{a}{a^2+s^2}=\frac{1}{a\cosh^2t} .
	\end{equation}
	In particular $|A|^2=nk^2$ and $H=\frac{n-2}{n}k\nu$.
	
	Thus $|A|^n=n^{n/2}k^n=n^{n/2}a^{-n}\sech^{2n}t$, while
	$\dd v_g=a^n\cosh^nt\dd t\dd v_{\Sph^{n-1}}$. Hence
	\[
	|A|^n\dd v_g=n^{n/2}\sech^nt\dd t\dd v_{\Sph^{n-1}},
	\]
	which is independent of $a$, in agreement with scale invariance. Substituting $u=\tanh t$, so that
	$\dd u=\sech^2t\dd t$ and $\sech^2t=1-u^2$,
	\begin{align*}
		\int_{\R\times\Sph^{n-1}}|A|^n\dd v_g
		&=n^{n/2}\Vol(\Sph^{n-1})\int_{-\infty}^\infty\sech^nt\dd t
		=n^{n/2}\Vol(\Sph^{n-1})\int_{-1}^1(1-u^2)^{(n-2)/2}\dd u\\
		&=n^{n/2}\Vol(\Sph^{n-1})B\bigl(\tfrac12,\tfrac n2\bigr)
		=n^{n/2}\frac{2\pi^{n/2}}{\Gamma(n/2)}
		\frac{\sqrt\pi\,\Gamma(n/2)}{\Gamma((n+1)/2)}
		=n^{n/2}\Vol(\Sph^n),
	\end{align*}
	where the beta integral follows by symmetry and the substitution $v=u^2$.
\end{proof}

\begin{remark}
	By \eqref{eq:neck-spectrum}, the scalar curvature of $F_a$ is
	\[
	n^2|H|^2-|A|^2=\bigl((n-2)^2-n\bigr)k^2=(n-1)(n-4)k^2 ,
	\]
	so $F_a$ is scalar flat exactly when $n=4$. More generally, for a scalar-flat
	four-dimensional hypersurface the Gauss equation gives $|A|^2=16|H|^2$, and
	Theorem~\ref{thm:main} yields
	\[
	\int_M|H|^4\dd v_g\ge\frac{4^2\Vol(\Sph^4)}{4^4}(e(M)-1)
	=\frac{\pi^2}{6}(e(M)-1),
	\]
	with equality for $F_a$ with $n=4$. For related results on complete
	hypersurfaces with zero scalar curvature we refer to Li, Xu and
	Zhou~\cite{LiXuZhou}.
\end{remark}

\subsection{Reduction of the equality problem}

We now classify equality in the stronger absolute-curvature inequality
\eqref{eq:tau-sum}. The equality cases in the two topological energy bounds
of Theorem~\ref{thm:main} are then determined by the chain of inequalities. The
argument proceeds in four steps.
\begin{enumerate}
	\item[(i)] Equality forces equality in \eqref{eq:fiber} at every point. By
	Proposition~\ref{prop:fiber} the second fundamental form is then pointwise
	determined, up to a line field, by one function $k>0$
	(Lemma~\ref{lem:pointwise}).
	\item[(ii)] The Codazzi and Gauss equations turn this pointwise description
	into a system of first-order equations for $k$ and for the geometry of the
	eigendistributions (Lemma~\ref{lem:codazzi}).
	\item[(iii)] That system has a first integral $k/(b^2+k^2)=a$. It shows that
	the zero set of $A$ is empty and that $F$ takes values in an affine
	$(n+1)$-plane (Lemma~\ref{lem:first-integral}).
	\item[(iv)] Integrating the system produces an axis of rotation and spherical
	sections, and recovers $F_a$ globally (Lemma~\ref{lem:global}).
\end{enumerate}

We first dispose of the flat case. If $A\equiv0$, then for a parallel tangent
field $Y$ along any curve the Gauss formula gives $\overline\nabla dF(Y)=0$.
Hence $dF(T_xM)=P$ for all $x$, for a fixed linear $n$-plane $P$, and
integrating $dF$ along curves gives $F(M)\subset F(x_0)+P$. Since $M$ is
complete, the local isometry $F:M\to F(x_0)+P$ is a covering
map~\cite[Chapter~IV, Theorem~4.6]{KobayashiNomizu}, and the plane is simply
connected, so $F$ is an isometry onto the whole plane. \emph{In the rest of
	this section we assume that $A$ does not vanish identically.}

\subsection{The pointwise shape of \texorpdfstring{$A$}{A}}

\begin{lemma}\label{lem:pointwise}
	Suppose equality holds in \eqref{eq:tau-sum}, and put $U=\{x:A(x)\ne0\}$.
	On $U$ the first normal space is spanned by the smooth unit field
	$\nu=H/|H|$. Put $k=|A|/\sqrt n$. Then there is a smooth line field $E$
	such that, for every local unit section $e$ of $E$,
	\begin{equation}\label{eq:rigid-spectrum}
		A(X,Y)=k\bigl(\langle X,Y\rangle
		-2\langle X,e\rangle\langle Y,e\rangle\bigr)\nu,
		\qquad H=\frac{n-2}{n}k\nu .
	\end{equation}
\end{lemma}

\begin{proof}
	The continuous nonnegative difference
	between the two sides of \eqref{eq:fiber} integrates to zero by
	\eqref{eq:tau-sum}, hence vanishes everywhere. Continuity follows by
	identifying the normal spheres in a smooth local normal frame and integrating
	the continuous function $|\det S_\eta|$. By Proposition~\ref{prop:fiber},
	on $U$ the first normal space is a smooth line bundle and the spectrum of
	$S_\xi$ for a local unit section $\xi$ of this bundle consists of $k$ and
	$-k$, with multiplicities whose sum is $n$. The smoothness of the line
	bundle follows locally by choosing any nonzero smooth component of $A$.
	The positive function $k=|A|/\sqrt n$ is smooth on $U$, and the multiplicities
	are locally constant for a fixed local choice of $\xi$.
	
	Write
	$A(X,Y)=g(SX,Y)\xi$, $S=S_\xi$. Taking the normal components of the Codazzi
	equation along and perpendicular to $\xi$ gives
	\begin{equation}\label{eq:general-codazzi}
		(\nabla_X S)Y=(\nabla_Y S)X,\qquad
		g(SY,Z)\nabla_X^\perp\xi=g(SX,Z)\nabla_Y^\perp\xi.
	\end{equation}
	At any point choose an orthonormal principal frame. For $X$ a principal
	vector and $Y=Z$ an orthogonal principal vector, the second identity gives
	$\pm k\nabla_X^\perp\xi=0$. Hence $\nabla^\perp\xi=0$ and $S$ is a
	Codazzi tensor on every such neighborhood.
	
	If $S$ is definite at a point,
	then, choosing the sign of $\xi$ so that $S=k\Id$, this remains true on the
	connected component of $U$ containing the point, with the globally defined
	unit normal $\xi=H/|H|$. Indeed the unordered multiplicities of $\pm k$
	are locally constant on $U$. The first identity of
	\eqref{eq:general-codazzi} gives $X(k)Y=Y(k)X$ for all $X,Y$, so $k$ is a
	positive constant there. Such a component is closed in $M$: at a limit point
	$k$ retains its positive value, and a connected neighborhood in $U$ meets the
	component. Thus it is all of $M$. The Weingarten formula and parallelness of
	$\xi$ give $d(F+k^{-1}\xi)=0$, so $F(M)$ is contained in a sphere of radius
	$1/k$. By properness from Theorem~\ref{thm:proper}, $M$ is compact, a
	contradiction.
	
	Let $D_+$ and $D_-$
	be the local eigendistributions for $k$ and $-k$. If both ranks are at least
	two, projecting the Codazzi equation for two vectors in the same distribution
	onto that distribution shows that the derivative of $k$ vanishes along it.
	More explicitly, for orthogonal unit sections $X,Y\in D_+$ the projection
	of $(\nabla_X S)Y=(\nabla_Y S)X$ gives $X(k)Y=Y(k)X$; the identical argument
	with $-k$ applies to $D_-$. Thus $k$ is locally constant. For
	$X\in D_+$ and $Y\in D_-$, the mixed Codazzi equation becomes
	\[
	-2k\operatorname{pr}_{D_+}\nabla_XY
	=2k\operatorname{pr}_{D_-}\nabla_YX.
	\]
	Both sides vanish because they belong to orthogonal distributions. Metric
	compatibility then shows that both distributions are parallel in every
	direction. Their mixed sectional curvature is therefore zero, whereas the
	Gauss equation gives $K(X,Y)=-k^2$ for orthonormal $X\in D_+$, $Y\in D_-$.
	This is a contradiction.
	
	It follows that one of the two
	multiplicities is one. Since $n\ge3$, orient the first normal line by
	$\nu=H/|H|$; then the eigenvalue $-k$ is simple and $k$ has multiplicity
	$n-1$. The field $H$ never vanishes on $U$ in this case, so $\nu$ is smooth.
	The orthogonal projection $\frac12(\Id-k^{-1}S_\nu)$ defines a smooth line
	field $E$ and yields \eqref{eq:rigid-spectrum}.
\end{proof}

\subsection{The structure equations}

\begin{lemma}\label{lem:codazzi}
	Assume \eqref{eq:rigid-spectrum} on a component $U_0$ of $U$. Then
	$\nabla^\perp\nu=0$. For a local unit section $e$ of $E$ put $D=E^\perp$ and
	$b=-e(k)/(2k)$. Then, for every $X\in D$,
	\begin{gather}
		X(k)=X(b)=0,\qquad \nabla_ee=0,\qquad \nabla_Xe=bX,
		\label{eq:codazzi1}\\
		e(k)=-2bk,\qquad e(b)=k^2-b^2 .
		\label{eq:codazzi2}
	\end{gather}
\end{lemma}

\begin{proof}
	Write $S=S_\nu$, so that $A(X,Y)=\langle SX,Y\rangle\nu$,
	\begin{equation}\label{eq:SD}
		Se=-ke,\qquad S|_D=k\Id .
	\end{equation}
	
	By \eqref{eq:general-codazzi},
	$\nabla^\perp\nu=0$, and for $S=S_\nu$ we have
	\begin{equation}\label{eq:codazzi-split}
		(\nabla_X S)Y=(\nabla_Y S)X.
	\end{equation}
	
	Let $X,Y\in D$. By \eqref{eq:SD},
	\[
	(\nabla_XS)Y=\nabla_X(kY)-S(\nabla_XY)=X(k)Y+2k\langle\nabla_XY,e\rangle e .
	\]
	Comparing the $D$-components in the first equation of
	\eqref{eq:codazzi-split} gives $X(k)Y=Y(k)X$. Since $\dim D=n-1\ge2$, for a
	unit $X\in D$ we may take a unit $Y\in D$ perpendicular to $X$, and the inner
	product with $Y$ gives $X(k)=0$.
	
	For $X\in D$ we have
	$\nabla_Xe\in D$, since $|e|=1$. Using $X(k)=0$ and
	$\langle\nabla_eX,e\rangle=-\langle X,\nabla_ee\rangle$,
	\[
	(\nabla_XS)e=\nabla_X(-ke)-S(\nabla_Xe)=-2k\nabla_Xe,\qquad
	(\nabla_eS)X=e(k)X-2k\langle X,\nabla_ee\rangle e .
	\]
	By \eqref{eq:codazzi-split} the right-hand sides agree:
	\[
	-2k\nabla_Xe=e(k)X-2k\langle X,\nabla_ee\rangle e .
	\]
	The left-hand side lies in $D$, so $\langle X,\nabla_ee\rangle=0$ for all
	$X\in D$, while $\langle e,\nabla_ee\rangle=0$ because $|e|=1$. Comparing the
	$D$-components of the remaining terms,
	\[
	\nabla_ee=0,\qquad \nabla_Xe=-\frac{e(k)}{2k}X=bX .
	\]
	In particular the integral curves of $e$ are unit-speed geodesics.
	
	Since $\nabla_ee=0$ and $\nabla_Xe=bX$,
	\[
	\langle\nabla_eX,e\rangle=-\langle X,\nabla_ee\rangle=0,\qquad
	[X,e]=bX-\nabla_eX\in D .
	\]
	Hence, since $X(k)=0$ for $X\in D$,
	\[
	X\bigl(e(k)\bigr)=e\bigl(X(k)\bigr)+[X,e](k)=0,\qquad
	X(b)=-\frac{X(e(k))}{2k}+\frac{e(k)X(k)}{2k^2}=0 .
	\]
	We note in passing that
	$\langle[X,Y],e\rangle=-b\langle Y,X\rangle+b\langle X,Y\rangle=0$ for
	$X,Y\in D$, so $D$ is integrable, and
	$\langle\nabla_XY,e\rangle=-\langle Y,\nabla_Xe\rangle=-b\langle X,Y\rangle$
	shows that its leaves are totally umbilical in $M$.
	
	For a unit $X\in D$, the Gauss equation
	and \eqref{eq:SD} give the sectional curvature
	\[
	K(X,e)=\langle A(X,X),A(e,e)\rangle-|A(X,e)|^2
	=\langle k\nu,-k\nu\rangle=-k^2 .
	\]
	On the other hand, with the convention
	$R(X,Y)Z=\nabla_X\nabla_YZ-\nabla_Y\nabla_XZ-\nabla_{[X,Y]}Z$, the identities
	above give
	\[
	R(X,e)e=\nabla_X\nabla_ee-\nabla_e\nabla_Xe-\nabla_{[X,e]}e
	=-\nabla_e(bX)-b(bX-\nabla_eX)=-\bigl(e(b)+b^2\bigr)X .
	\]
	Hence $e(b)+b^2=k^2$, which together with the definition of $b$ gives
	\eqref{eq:codazzi2}.
\end{proof}

\subsection{A first integral}

\begin{lemma}\label{lem:first-integral}
	If \eqref{eq:rigid-spectrum} holds on a component $U_0$ of $U$, then $U_0=M$.
	There is a constant $a>0$ with $k/(b^2+k^2)=a$ on $M$, and $F(M)$ lies in an
	affine $(n+1)$-plane $\Pi$, in which $\nu$ is a unit normal to $F$.
\end{lemma}

\begin{proof}
	Put $q=b^2+k^2$. By \eqref{eq:codazzi1}
	and \eqref{eq:codazzi2}, for $X\in D$,
	\[
	X(q)=0,\qquad e(q)=2b(k^2-b^2)-4bk^2=-2bq ,
	\]
	and therefore
	\[
	X(k/q)=0,\qquad e(k/q)=\frac{-2bkq+2bkq}{q^2}=0 .
	\]
	Under $e\mapsto-e$ the function $b$ changes sign but $q$ does not, so $k/q$ is
	a well-defined smooth function on $U_0$ even if $E$ is not orientable. Its
	differential vanishes on $E$ and on $D$, so by connectedness
	\begin{equation}\label{eq:first-int}
		\frac kq=a\qquad\text{on }U_0,
	\end{equation}
	for a constant $a>0$.
	
	By \eqref{eq:codazzi1},
	$\nabla k=e(k)e$. Using $e(k)=-2bk$, \eqref{eq:first-int} and
	$2k|b|\le b^2+k^2$,
	\begin{equation}\label{eq:log-gradient}
		|\nabla\log k|=2|b|\le\frac{b^2+k^2}{k}=\frac1a\qquad\text{on }U_0 .
	\end{equation}
	
	Suppose $U_0\ne M$. Then there is a piecewise smooth curve
	$\gamma$ of finite length $L$ with $\gamma(0)=x_0\in U_0$ which leaves $U_0$;
	let $t_*$ be its first exit time and $x_1=\gamma(t_*)$. For $t<t_*$ the curve
	stays in $U_0$, so by \eqref{eq:log-gradient}
	\[
	\log k(\gamma(t))-\log k(x_0)
	=\int_0^t\langle\nabla\log k,\dot\gamma\rangle\dd u
	\ge-\frac1a\int_0^t|\dot\gamma|\dd u\ge-\frac La .
	\]
	Since $k=|A|/\sqrt n$ is continuous on all of $M$, letting $t\uparrow t_*$
	gives $k(x_1)\ge k(x_0)e^{-L/a}>0$. Hence $x_1\in U$, and a connected
	neighborhood of $x_1$ in $U$ meets $U_0$ and is therefore contained in $U_0$.
	This contradicts the choice of $x_1$. Thus $U_0=M$.
	
	Since
	$\nabla^\perp\nu=0$, the Gauss and Weingarten formulas give
	\begin{equation}\label{eq:gw}
		\overline\nabla_XdF(Y)=dF(\nabla_XY)+\langle SX,Y\rangle\nu,\qquad
		\overline\nabla_X\nu=-dF(SX).
	\end{equation}
	So the bundle $dF(TM)\oplus\R\nu$ is parallel for the Euclidean connection:
	along any curve a parallel frame of it consists of constant ambient vectors.
	Hence $dF(T_xM)\oplus\R\nu(x)=V$ for a fixed linear $(n+1)$-plane $V$. For a
	piecewise smooth curve from $x_0$ to $x$, the vector $F(x)-F(x_0)$ is the
	integral of $dF(\dot\gamma)\in V$. Thus $F(M)\subset\Pi=F(x_0)+V$, and $\nu$
	is a unit normal of $F$ within $\Pi$.
\end{proof}

\subsection{Global integration}

The rotation theorem of do Carmo and
Dajczer~\cite[Theorem~4.2]{DoCarmoDajczer} and the results of Coll and
Harrison~\cite{CollHarrison} suggest the hypersurface we are looking for.
Rather than invoking the fundamental theorem of hypersurfaces
(see~\cite[Chapter~1]{DajczerTojeiro}), we determine the immersion globally by
a direct computation. The eigenline field $E$ need not be assumed orientable.

\begin{lemma}\label{lem:global}
	Let $F:M^n\to\R^{n+1}$ be a complete connected hypersurface without boundary
	satisfying \eqref{eq:rigid-spectrum} with $k>0$ everywhere. Then, up to a
	reparametrization and a Euclidean isometry, $F=F_a$ as in \eqref{eq:model}.
\end{lemma}

\begin{proof}
	Let $\pi:\widetilde M\to M$ be
	the universal Riemannian covering and $\widetilde F=F\circ\pi$. We use the
	same notation for the lifted tensors. The lifted metric is complete. The line
	bundle $E$ has a global unit section $e$ on $\widetilde M$, since its unit
	sphere bundle is a two-sheeted covering of a simply connected space. The
	constant $a>0$ of Lemma~\ref{lem:first-integral} is unchanged.
	
	Put
	\[
	s=\frac bq,\qquad q=b^2+k^2,\qquad a=\frac kq .
	\]
	By Lemma~\ref{lem:codazzi} and the formulas for the derivatives of $q$ in the
	proof of Lemma~\ref{lem:first-integral},
	\[
	X(s)=0\quad(X\in D),\qquad
	e(s)=\frac{(k^2-b^2)q+2b^2q}{q^2}=1 ,
	\]
	that is, $\nabla s=e$. Since $e$ is a unit field on a complete manifold, its
	integral curves stay in compact intrinsic balls on bounded time intervals, by
	Hopf--Rinow. The continuation theorem for ordinary differential equations
	therefore gives a flow $\Phi_t$ defined for all $t\in\R$. From
	$\frac{\dd}{\dd t}s(\Phi_tx)=e(s)(\Phi_tx)=1$ we get $s(\Phi_tx)=s(x)+t$. Thus
	every orbit meets $\Sigma=s^{-1}(0)$ exactly once, at $\Phi_{-s(x)}x$, and
	\[
	\R\times\Sigma\longrightarrow\widetilde M,\qquad
	(t,y)\longmapsto\Phi_t(y)
	\]
	is a diffeomorphism, with inverse $x\mapsto(s(x),\Phi_{-s(x)}x)$. In
	particular $\Sigma$ is connected. It is a closed regular level set of $s$ with
	$T\Sigma=D|_\Sigma$, and it is complete: an intrinsic Cauchy sequence in
	$\Sigma$ is Cauchy in $\widetilde M$, because ambient distance is at most
	intrinsic distance, and it converges in the closed set $\Sigma$, hence also in
	the induced metric by local submanifold coordinates.
	
	From $k=aq$ and $b=sq$ we get
	$q=(a^2+s^2)q^2$. Hence, with $r=\sqrt{a^2+s^2}$,
	\begin{equation}\label{eq:rigid-kb}
		q=\frac1{r^2},\qquad k=\frac a{r^2},\qquad b=\frac s{r^2},
		\qquad ak+sb=1,\qquad ab=sk .
	\end{equation}
	In particular $k$ and $b$ depend only on $s$, and $b=0$, $k=1/a$ on the
	central level $\Sigma$.
	
	Put $T=d\widetilde F(e)$. By
	\eqref{eq:gw} and \eqref{eq:codazzi1},
	\begin{equation}\label{eq:frame-derivs}
		\begin{array}{ll}
			\overline\nabla_eT=-k\nu,&\overline\nabla_e\nu=kT,\\
			\overline\nabla_XT=b\,d\widetilde F(X),&
			\overline\nabla_X\nu=-k\,d\widetilde F(X)\quad(X\in D).
		\end{array}
	\end{equation}
	For instance $\overline\nabla_eT=d\widetilde F(\nabla_ee)+A(e,e)=-k\nu$ and
	$\overline\nabla_XT=d\widetilde F(\nabla_Xe)+A(X,e)=b\,d\widetilde F(X)$; the
	other two follow from $\overline\nabla_Z\nu=-d\widetilde F(SZ)$. Since $T$ and
	$\nu$ are orthonormal, the field
	\[
	w=\frac{aT+s\nu}{r}
	\]
	has unit length. As $X(s)=0$ for $X\in D$, \eqref{eq:rigid-kb} and
	\eqref{eq:frame-derivs} give
	\[
	\overline\nabla_Xw=\frac{ab-sk}{r}\,d\widetilde F(X)=0 ,
	\]
	and, using $e(r)=s/r=br$,
	\[
	\overline\nabla_ew=\frac{skT+(1-ak)\nu}{r}-bw
	=\frac{b(aT+s\nu)}{r}-bw=0 .
	\]
	Thus $w$ is a constant unit vector: the axis.
	
	Consider the $\R^{n+1}$-valued function
	\[
	c=\widetilde F+a\nu-sT .
	\]
	By \eqref{eq:rigid-kb} and \eqref{eq:frame-derivs}, for $X\in D$,
	\[
	\overline\nabla_Xc=(1-ak-sb)\,d\widetilde F(X)=0,\qquad
	\overline\nabla_ec=T+akT-T+sk\nu=krw=\frac ar\,w .
	\]
	Since $\Sigma$ is connected, $c=c_0$ on $\Sigma$ for a constant vector $c_0$.
	Integrating along an integral curve of $e$, where $e(s)=1$,
	\[
	c-c_0=\int_0^s\frac{a}{\sqrt{a^2+u^2}}\dd u\;w=a\arsinh(s/a)\,w ,
	\]
	independently of the starting point on $\Sigma$. Hence
	\begin{equation}\label{eq:rigid-axis}
		c=c_0+a\arsinh(s/a)\,w .
	\end{equation}
	
	Put
	\[
	\theta=\frac{\widetilde F-c}{r}=\frac{sT-a\nu}{r} .
	\]
	Since $T$ and $\nu$ are orthonormal, $|sT-a\nu|^2=s^2+a^2=r^2$ and
	$\langle sT-a\nu,aT+s\nu\rangle=sa-as=0$. So $|\theta|=1$ and
	$\langle\theta,w\rangle=0$. Moreover
	\[
	\overline\nabla_e\theta=\frac{(1-ak)T-sk\nu}{r}-b\theta
	=\frac{b(sT-a\nu)}{r}-b\theta=0 ,
	\]
	so $\theta$ is constant along the orbits of the flow. For
	$X\in T\Sigma=D|_\Sigma$ we have $\overline\nabla_Xc=0$ and $r=a$, whence
	$d\theta(X)=a^{-1}d\widetilde F(X)$. Therefore
	\[
	\widetilde F|_\Sigma=c_0+a\theta:\ \Sigma\longrightarrow
	\{c_0+av:\ v\in w^\perp,\ |v|=1\}
	\]
	is a local isometry. As $\Sigma$ is complete and connected, it is a covering
	map onto this sphere, which is simply connected for $n\ge3$; hence it is an
	isometry. We may thus use $\theta\in\Sph^{n-1}\subset w^\perp$ as the
	coordinate on $\Sigma$, and its constancy along the flow identifies every
	level of $s$ with the same sphere of directions.
	
	By \eqref{eq:rigid-axis} and the
	definition of $\theta$,
	\[
	\widetilde F(s,\theta)=c_0+\sqrt{a^2+s^2}\,\theta+a\arsinh(s/a)\,w .
	\]
	After a translation and an orthogonal transformation, and putting
	$s=a\sinh t$, this is exactly $F_a(t,\theta)$. For the metric, note that
	$r'=s/r$ and $(a\arsinh(s/a))'=a/r$, so the meridional vector
	$(s/r)\theta+(a/r)w$ is a unit vector, while a spherical tangent vector $V$
	has differential $rV$, orthogonal to $\theta$ and $w$. Hence
	\begin{equation}\label{eq:warped}
		\widetilde g=\dd s^2+(a^2+s^2)g_{\Sph^{n-1}} .
	\end{equation}
	Since $a\arsinh(s/a)$ is strictly increasing and $r>0$, the displayed map is
	one-to-one. So if $\pi(x_1)=\pi(x_2)$, then
	$\widetilde F(x_1)=\widetilde F(x_2)$ and hence $x_1=x_2$. The covering $\pi$
	is therefore a bijective local diffeomorphism, and the same parametrization
	holds on $M$.
\end{proof}

\begin{proof}[Proof of the equality assertions in Theorem~\ref{thm:main}]
	Suppose equality holds in \eqref{eq:tau-sum}. If $A\equiv0$, the argument
	above gives an affine plane. Otherwise, by Lemma~\ref{lem:pointwise},
	\eqref{eq:rigid-spectrum} holds on $U$. Lemma~\ref{lem:first-integral}
	gives $U=M$ and an affine $(n+1)$-plane containing $F(M)$.
	The global integration in Lemma~\ref{lem:global} yields \eqref{eq:model}.
	
	Conversely, both curvature integrals vanish for the plane. For $F_a$,
	Proposition~\ref{prop:neck} gives $\int_{\R\times\Sph^{n-1}}|A|^n\dd v_g=n^{n/2}\Vol(\Sph^n)$, and its shape
	operators satisfy the pointwise equality conditions of
	Proposition~\ref{prop:fiber}, also after an affine isometric inclusion in
	higher codimension. Thus it gives equality in \eqref{eq:tau-sum}.
	The domain of $F_a$ has two ends, trivial fundamental group, and
	$H_j(M;\mathbb K)=0$ for $2\le j\le n-2$; hence equality holds in
	\eqref{eq:topological-energy} and \eqref{eq:end}. If either bound is an equality,
	\eqref{eq:topological-energy} implies equality in \eqref{eq:tau-sum}.
	This completes the classification.
\end{proof}

\section{Immersions with prescribed ends and fundamental group rank}\label{sec:many}

We construct the examples of Theorem~\ref{thm:prescribed} by flattening the
two ends of $F_1$ and gluing the resulting necks between adjacent parallel
planes. A connected multigraph records which pairs of planes are joined. Write $(x,z)\in\R^n\times\R$ and $\rho=|x|$. The two branches of $F_1$
are the graphs $z=\pm f(\rho)$, where
\[
f(\rho)=\arcosh\rho,\qquad\rho\ge1 .
\]
Fix a smooth $\chi:[0,\infty)\to[0,1]$ with $\chi=1$ on $[0,5/4]$ and $\chi=0$
on $[7/4,\infty)$. For $L>2$ put $f_L=f$ on $[1,L]$ and
\begin{equation}\label{eq:fL}
	f_L(\rho)=f(L)+\int_L^\rho\chi(u/L)f'(u)\dd u\quad(\rho\ge L),
	\qquad h_L=f_L(2L).
\end{equation}

\subsection{The truncated neck}

\begin{lemma}\label{lem:modified-neck}
	The two branches $z=\pm f_L(\rho)$ form a smooth, complete, properly embedded
	hypersurface $\Sigma_L$ with two ends. It coincides with the unit neck for
	$\rho\le5L/4$, lies in $|z|\le h_L$, and coincides with the planes
	$z=\pm h_L$ for $\rho\ge7L/4$. Moreover,
	\begin{equation}\label{eq:neck-error}
		\Bigl|\int_{\Sigma_L}|A|^n\dd v_g-n^{n/2}\Vol(\Sph^n)\Bigr|\le C(n,\chi)L^{-n}.
	\end{equation}
\end{lemma}

\begin{proof}
	Since
	$\chi(\rho/L)=1$ for $\rho\le5L/4$, formula \eqref{eq:fL} gives $f_L=f$ on
	$[1,5L/4]$; in particular the two definitions agree to all orders at
	$\rho=L$. The waist $\rho=1$ is not a graph over the base, but the original
	parametrization $(\cosh t\,\theta,t)$ is unchanged near the waist, so the two
	branches join smoothly there. From \eqref{eq:fL},
	\[
	f_L'=\chi(\rho/L)f'\ge0,\qquad f_L'=0\ \text{ for }\rho\ge7L/4,
	\]
	so $0<f_L\le h_L$ for $\rho>1$ and $f_L=h_L$ for $\rho\ge7L/4$. Hence
	$\Sigma_L$ is smooth and embedded, and outside the compact part over
	$\rho\le2L$ it consists of the exteriors of two parallel $n$-disks in the
	planes $z=\pm h_L$. That compact part and the two planar exteriors, boundary
	spheres included, are closed in $\R^{n+1}$, so $\Sigma_L$ is closed and
	properly embedded. An intrinsic Cauchy sequence is Euclidean Cauchy, hence by
	properness lies in a compact subset of $\Sigma_L$, and converges intrinsically
	by local submanifold coordinates; so the induced metric is complete. The two
	planar exterior components persist as the radius grows, so $\Sigma_L$ has
	exactly two ends.
	
	For
	$L\le\rho\le2L$,
	\[
	f_L'=\frac{\chi(\rho/L)}{\sqrt{\rho^2-1}},\qquad
	f_L''=\frac{\chi'(\rho/L)}{L\sqrt{\rho^2-1}}
	-\frac{\rho\chi(\rho/L)}{(\rho^2-1)^{3/2}} .
	\]
	As $L>2$ and $\rho\ge L$, we have $\rho^2-1\ge\frac34\rho^2\ge\frac34L^2$.
	The two terms of $f_L''$ are therefore bounded by
	$C\|\chi'\|_\infty L^{-2}$ and $CL^{-2}$. Hence, with $C$ depending only on
	$\chi$,
	\begin{equation}\label{eq:fL-bounds}
		|f_L'|\le\frac CL,\qquad |f_L''|+\frac{|f_L'|}{\rho}\le\frac C{L^2}
		\qquad(L\le\rho\le2L).
	\end{equation}
	
	Let $z=u(\rho)$, $\rho>0$, and
	$\omega=x/\rho$. Then
	\[
	Du=u'\omega,\qquad
	D^2u=u''\,\omega\otimes\omega+\frac{u'}{\rho}(\Id-\omega\otimes\omega).
	\]
	The graph metric is $g_{ij}=\delta_{ij}+u_iu_j$, with eigenvalue $1+(u')^2$ in
	the radial direction and $1$ in each Euclidean spherical direction; the scalar
	second fundamental form for the upward unit normal $(-Du,1)/\sqrt{1+|Du|^2}$
	is $h_{ij}=u_{ij}/\sqrt{1+|Du|^2}$. Dividing the eigenvalues of $h$ by those
	of $g$ gives the meridional and spherical principal curvatures
	\begin{equation}\label{eq:graph-curv}
		\kappa_1=\frac{u''}{(1+(u')^2)^{3/2}},\qquad
		\kappa_2=\cdots=\kappa_n=\frac{u'}{\rho\sqrt{1+(u')^2}} .
	\end{equation}
	Also $\det g=1+(u')^2$, so
	$\dd v_g=\rho^{n-1}\sqrt{1+(u')^2}\dd\rho\dd v_{\Sph^{n-1}}$.
	
	Taking
	$u=\pm f_L$ in \eqref{eq:graph-curv} and using \eqref{eq:fL-bounds},
	\begin{align*}
		\int_{\Sigma_L\cap\{L\le\rho\le2L\}}&|A|^n\dd v_g\\
		&=2\Vol(\Sph^{n-1})\int_L^{2L}
		\Bigl\{\frac{(f_L'')^2}{(1+(f_L')^2)^3}
		+\frac{(n-1)(f_L')^2}{\rho^2(1+(f_L')^2)}\Bigr\}^{n/2}
		\sqrt{1+(f_L')^2}\,\rho^{n-1}\dd\rho\\
		&\le CL^{-2n}\int_L^{2L}\rho^{n-1}\dd\rho\le CL^{-n} .
	\end{align*}
	
	By
	\eqref{eq:neck-spectrum} with $a=1$, where $\rho=\cosh t$,
	\[
	\int_{F_1(\R\times\Sph^{n-1})\cap\{\rho\ge L\}}|A|^n\dd v_g
	=2n^{n/2}\Vol(\Sph^{n-1})\int_{t_0}^\infty\sech^nt\dd t,
	\qquad t_0=\arcosh L .
	\]
	Since $\sech t\le2e^{-t}$ and $e^{t_0}=L+\sqrt{L^2-1}\ge L$,
	\[
	\int_{t_0}^\infty\sech^nt\dd t\le\frac{2^n}{n}e^{-nt_0}
	\le\frac{2^n}{n}L^{-n} .
	\]
	
	The surfaces $\Sigma_L$ and the unit neck coincide
	on $\rho\le L$, and $\Sigma_L$ is flat on $\rho\ge2L$. Subtracting their
	curvature integrals cancels the common central part, and the difference is
	bounded by the sum of the two curvature bounds above, which is
	$O_{n,\chi}(L^{-n})$. Now \eqref{eq:neck-error} follows from
	Proposition~\ref{prop:neck}.
\end{proof}

\subsection{Construction of the examples}

\begin{proof}[Proof of Theorem~\ref{thm:prescribed}]
	Fix $e\ge2$ and $r\ge0$, and put $N_0=e-1+r$. The lower bound in
	\eqref{eq:infimum} follows from Theorem~\ref{thm:main}. By its equality
	classification, attainment is possible only for a plane or a rotational
	catenary hypersurface. The plane has one end, while the catenary has two
	ends, trivial fundamental group and total curvature $n^{n/2}\Vol(\Sph^n)$. Thus among the prescribed
	pairs with $e\ge2$ the only possible attainment is at $(2,0)$, where it indeed
	occurs. It remains to construct an approximating family for every pair.
	
	Let $\Gamma$ be the
	connected multigraph with vertices $0,\ldots,e-1$, an edge between each
	successive pair of vertices, and $r$ additional parallel edges between
	vertices $0$ and $1$. Thus it has $N_0$ edges and first Betti number $r$.
	Put $\Pi_j=\R^n\times\{2jh_L\}$, $0\le j\le e-1$, where $h_L$ is as in
	\eqref{eq:fL}. Choose one center $c_\alpha\in\R^n$ for each edge $\alpha$,
	with $|c_\alpha-c_\beta|>5L$ for distinct edges. For an edge $\alpha$ from
	$j-1$ to $j$, delete the open radius-$2L$ disks at the horizontal center
	$c_\alpha$ in $\Pi_{j-1}$ and $\Pi_j$, and insert the part of $\Sigma_L$
	with $\rho\le2L$, translated by $(c_\alpha,(2j-1)h_L)$. Denote the resulting
	hypersurface by $M_{e,r,L}$.
	
	In the collar $7L/4\le\rho\le2L$ the two sheets are exactly planar with
	the heights of the adjacent planes, so the pieces glue smoothly. Each neck
	lies in the corresponding closed slab, and its base disk is disjoint from
	all other base disks. Hence no inserted piece intersects a different neck
	or a retained planar piece except at its gluing spheres. The complement of
	finitely many open disks in $\R^n$ is connected, and $\Gamma$ is connected,
	so $M_{e,r,L}$ is a smooth connected embedded hypersurface.
	
	For $R_0>\max_\alpha(|c_\alpha|+2L)$
	and $R\ge R_0$, the part of $M_{e,r,L}$ over $\overline B_R(0)$ is compact:
	it is a finite union of closed truncated planar pieces and compact necks,
	contained in $0\le z\le2(e-1)h_L$. Outside it the hypersurface consists
	exactly of the $e$ connected planar exteriors
	\[
	(\R^n\setminus\overline B_R(0))\times\{2jh_L\},\qquad 0\le j\le e-1.
	\]
	These exhaustions show properness and that the ends are precisely the $e$
	planar ends. Completeness follows from properness and the induced metric,
	as in Lemma~\ref{lem:modified-neck}.
	
	Each retained planar piece is
	$\R^n$ with finitely many disjoint open $n$-balls removed. It is simply
	connected for $n\ge3$, as follows, for example, by filling its boundary
	spheres with balls and applying van Kampen. Each truncated neck is
	diffeomorphic to $\Sph^{n-1}\times[0,1]$ and hence is simply connected,
	as are the gluing spheres. Equivalently one may enlarge the pieces by
	small collars so that all the attaching spaces are connected and simply
	connected. Gluing first the necks corresponding to a spanning tree of
	$\Gamma$ gives a connected simply connected space by van Kampen. Each
	remaining neck joins two disjoint connected simply connected attaching
	regions in that connected space, adding one free generator and no relation
	(the graph-of-spaces form of van Kampen's theorem). Induction over the $r$
	remaining edges gives
	\[
	\pi_1(M_{e,r,L})\cong\pi_1(\Gamma)\cong\mathbb F_r.
	\]
	In particular the required rank is exactly $r$.
	
	The retained
	planar parts are flat. Each inserted piece contains the entire curvature of
	a translated copy of $\Sigma_L$, and these pieces are disjoint. By
	Lemma~\ref{lem:modified-neck},
	\[
	\int_{M_{e,r,L}}|A|^n\dd v_g=N_0\int_{\Sigma_L}|A|^n\dd v_g
	=n^{n/2}\Vol(\Sph^n)(e-1+r)+O_{n,e,r,\chi}(L^{-n}).
	\]
	For $(e,r)\ne(2,0)$, the lower bound is strict by the equality classification.
	For $(2,0)$ it is also strict on these approximants: each has an open flat
	planar end and a nonflat neck, so it is neither an affine plane nor the
	nowhere-flat catenary. This proves \eqref{eq:approximation}, and letting
	$L\to\infty$ proves \eqref{eq:infimum}. Composing with an affine isometric
	inclusion into $\R^{n+p}$ preserves the metric, the norm of $A$, and the
	fundamental group, giving the conclusion in arbitrary codimension.
\end{proof}

\appendix
\section{Compactness and recovery of intrinsic distances}\label{app:compactness}

In this appendix we prove the flat-limit lemma (Lemma~\ref{pr:flat-limit})
used in Section~\ref{pr:section}. Roughly speaking, it says the following. Let
$G_i$ be a sequence of isometric immersions for which all radii below a fixed
size are good, and suppose the total curvature tends to zero. Then a
subsequence converges, in a suitable sense, to an isometry onto a piece of an
$n$-plane. The proof is organized as follows.
\begin{itemize}
	\item In \S\ref{app:varifold} we recall Allard's compactness and regularity
	theorems, and the first variation of a ball $B\subseteq M$ immersed by $G$
	(Lemma~\ref{pr:first-var}).
	\item In \S\ref{app:metric} we prove a packing estimate
	(Lemma~\ref{pr:packing}) and realize Gromov--Hausdorff convergence inside one
	metric space (Lemma~\ref{pr:realization}).
	\item In \S\ref{app:setting} we fix the setting of blow-up sequences and
	construct the limit objects: a metric space $X$, a measure $\mu$ and a
	$1$-Lipschitz map $G:X\to\R^{n+p}$ (Lemmas~\ref{pr:gromov},
	\ref{pr:convergence} and~\ref{pr:limit-props}).
	\item In \S\ref{app:planarity} we prove two lemmas for vanishing curvature.
	The first shows that a smooth limit varifold is planar
	(Lemma~\ref{pr:planarity}). The second recovers the intrinsic distance from a
	flat limit (Lemma~\ref{pr:metric-recovery}).
	\item In \S\ref{app:flat} we combine these results to prove
	Lemma~\ref{pr:flat-limit}.
\end{itemize}
The constant $\delta$ is fixed as in \eqref{pr:delta}, and
$\omega_n=\Vol(B_1^n)$. For an isometric immersion $G$ with second fundamental
form $A$ we write $\Hm=\tr_gA$ for the mean curvature vector, so that
\begin{equation}\label{app:H-A}
	|\Hm|\le\sqrt n\,|A| .
\end{equation}

\subsection{Varifolds and the first variation}\label{app:varifold}

Let $\operatorname{Gr}(n,n+p)$ be the Grassmannian of unoriented linear
$n$-planes in $\R^{n+p}$. We identify a plane $T$ with the orthogonal
projection $P_T$ onto it. An $n$-varifold in an open set
$U\subseteq\R^{n+p}$ is a nonnegative Radon measure on
$U\times\operatorname{Gr}(n,n+p)$. It is \emph{integral} if there are a
countably $n$-rectifiable set $\Sigma\subseteq U$ and a locally
$\mathcal H^n$-integrable positive integer-valued function $\theta$ on
$\Sigma$ such that
\[
\int\varphi(\zeta,T)\dd V(\zeta,T)
=\int_\Sigma\varphi(\zeta,T_\zeta\Sigma)\,\theta(\zeta)\dd\mathcal H^n(\zeta)
\qquad\bigl(\varphi\in C_c(U\times\operatorname{Gr}(n,n+p))\bigr).
\]
Here $T_\zeta\Sigma$ is the approximate tangent plane, defined
$\mathcal H^n$-almost everywhere. The weight measure $\|V\|$ is the
pushforward of $V$ under $(\zeta,T)\mapsto\zeta$; for an integral varifold,
$\|V\|=\theta\,\mathcal H^n\llcorner\Sigma$. The first variation is
\[
\delta V(Y)=\int\divg_TY(\zeta)\dd V(\zeta,T),\qquad
\divg_TY(\zeta)=\tr\bigl(P_TDY(\zeta)\bigr),
\]
for $Y\in C_c^1(U,\R^{n+p})$.
When $\delta V$ is locally bounded with respect to $\|Y\|_\infty$, we denote
its total variation measure by $\|\delta V\|$. The varifold is
\emph{stationary} if $\delta V=0$. Convergence of varifolds means weak
convergence against $C_c(U\times\operatorname{Gr}(n,n+p))$. In particular,
the weight measures then converge weakly on $U$.

\emph{Varifolds of immersed balls.} Let $G:(M,g)\to\R^{n+p}$ be an isometric
immersion, $B\subseteq M$ open and $U\subseteq\R^{n+p}$ open. We denote by
$G_\#|B|\llcorner U$ the varifold in $U$ defined by
\begin{equation}\label{app:push}
	\int\varphi\dd\bigl(G_\#|B|\llcorner U\bigr)
	=\int_{B\cap G^{-1}(U)}\varphi\bigl(G(w),T(w)\bigr)\dd v_g(w),
	\qquad T(w)=dG(T_wM).
\end{equation}
If $G|_B$ is an embedding, this is an integral varifold of multiplicity one.

We recall Allard's compactness theorem and the stationary case of his
regularity theorem for integral $n$-varifolds in an open set
$U\subseteq\R^{n+p}$ (see \cite[Theorems~6.4 and~8.19]{Allard} and, for the
mass-ratio form of the regularity theorem, \cite[Theorem~24.2]{Simon}).

\begin{theorem}\label{thm:allard-compact}
	Let $V_i$ be integral $n$-varifolds in $U$ with
	$\sup_i\bigl(\|V_i\|(W)+\|\delta V_i\|(W)\bigr)<\infty$ for every open
	$W\Subset U$. Then a subsequence converges as varifolds in $U$ to an integral
	$n$-varifold $V$, and $\delta V(Y)=\lim_i\delta V_i(Y)$ for every
	$Y\in C^1_c(U,\R^{n+p})$.
\end{theorem}

\begin{theorem}
	\label{thm:allard-reg}
	There are constants $\varepsilon_A\in(0,1]$ and $\gamma\in(0,1)$, depending
	only on $n$ and $p$, with the following property. Let $V$ be a stationary
	integral $n$-varifold in $U$, let $y\in\spt\|V\|$, and let
	$B_{\mathrm E}(y,r)\subseteq U$ with
	\[
	\|V\|\bigl(B_{\mathrm E}(y,r)\bigr)\le(1+\varepsilon_A)\,\omega_n r^n .
	\]
	Then $\spt\|V\|\cap B_{\mathrm E}(y,\gamma r)$ is the graph of a
	$C^{1,\beta}$ function over a domain in an affine $n$-plane, for some
	$\beta=\beta(n,p)\in(0,1)$.
\end{theorem}

We shall also use the monotonicity formula for stationary varifolds
\cite{Allard,Simon}: for $\zeta\in U$ the ratio
$\|V\|(B_{\mathrm E}(\zeta,r))/(\omega_nr^n)$ is nondecreasing in $r$ as
long as $B_{\mathrm E}(\zeta,r)\subseteq U$. In particular, the density
$\Theta^n(\|V\|,\zeta)$ is bounded by each of these ratios. The density of an
integral varifold is a positive integer at $\|V\|$-almost every point of its
support.

The following identity is used three times below.

\begin{lemma}\label{pr:first-var}
	Let $G:(M,g)\to\R^{n+p}$ be a smooth isometric immersion, let $B\subseteq M$
	be open with compact closure, and let $U\subseteq\R^{n+p}$ be open with
	\begin{equation}\label{app:bdry}
		G(\partial B)\cap U=\emptyset .
	\end{equation}
	For $Y\in C^1_c(U,\R^{n+p})$, extended by zero outside $U$, let $Y^\top$ be
	the tangent vector field on $M$ determined by $dG(Y^\top)=P_{T}\,Y(G)$, where
	$T=dG(TM)$. Then, for every locally Lipschitz function $f$ on $M$,
	\begin{equation}\label{pr:ibp}
		\int_Bf\,\divg_TY\dd v_g
		=-\int_B\bigl(\langle\nabla f,Y^\top\rangle
		+f\,\langle\Hm,Y(G)\rangle\bigr)\dd v_g .
	\end{equation}
\end{lemma}

\begin{proof}
	Let $\{e_\alpha\}$ be a local orthonormal frame with $\nabla e_\alpha=0$ at a
	given point, and put $E_\alpha=dG(e_\alpha)$. Then
	$Y^\top=\sum_\alpha\langle Y(G),E_\alpha\rangle e_\alpha$. By the Gauss
	formula $e_\alpha(E_\alpha)=dG(\nabla_{e_\alpha}e_\alpha)
	+A(e_\alpha,e_\alpha)$, so at that point
	\begin{align}
		\divg_gY^\top
		&=\sum_\alpha e_\alpha\langle Y(G),E_\alpha\rangle
		=\sum_\alpha\langle DY(G)E_\alpha,E_\alpha\rangle
		+\sum_\alpha\langle Y(G),A(e_\alpha,e_\alpha)\rangle\nonumber\\
		&=\divg_TY+\langle\Hm,Y(G)\rangle .\label{pr:div}
	\end{align}
	The set $G^{-1}(\spt Y)\cap\overline B$ is compact and, by \eqref{app:bdry},
	disjoint from $\partial B$. Hence $fY^\top$ is a Lipschitz vector field with
	compact support in $B$, and it extends by zero to $M$. The divergence theorem
	gives $\int_B\divg_g(fY^\top)\dd v_g=0$, that is,
	\[
	\int_Bf\,\divg_gY^\top\dd v_g=-\int_B\langle\nabla f,Y^\top\rangle\dd v_g .
	\]
	Substituting \eqref{pr:div} into the left-hand side yields \eqref{pr:ibp}.
	No regularity of $\partial B$ is needed.
\end{proof}

With $f=1$ and $V=G_\#|B|\llcorner U$, \eqref{pr:ibp} and \eqref{app:H-A}
give
\begin{equation}\label{app:first-var}
	\delta V(Y)=-\int_B\langle\Hm,Y(G)\rangle\dd v_g,\qquad
	\|\delta V\|(U)\le\sqrt n\int_B|A|\dd v_g .
\end{equation}

\subsection{Packing and realization of metric convergence}\label{app:metric}

\begin{lemma}\label{pr:packing}
	Let $(M,g)$ be complete, $z\in M$, $a>0$ and $R>0$. Suppose that
	\eqref{pr:volume} holds at every center of $B_g(z,R+a/2)$ for every radius
	$0<s<a$. Let $0<\ell<a/8$ and
	\[
	N_0=\frac{1+\delta}{1-\delta}\,5^n .
	\]
	Then, for $0<r\le R$, the closed ball $\overline B_g(z,r)$ is covered by at
	most $N_0^{\lceil r/\ell\rceil}$ closed $\ell$-balls with centers in
	$\overline B_g(z,r)$, and
	\begin{equation}\label{app:packing-vol}
		\Vol_g\overline B_g(z,r)\le N_0^{\lceil r/\ell\rceil}(1+\delta)\,
		\omega_n(2\ell)^n .
	\end{equation}
\end{lemma}

\begin{proof}
	Let $c\in\overline B_g(z,R)$ and let
	$\{c_j\}_{j=1}^N$ be an $\ell$-separated set in $\overline B_g(c,2\ell)$.
	Then the balls $B_g(c_j,\ell/2)$ are pairwise disjoint and contained in
	$B_g(c,5\ell/2)$. The centers $c$ and $c_j$ lie in $B_g(z,R+a/2)$, since
	$2\ell<a/4$, and the radii $\ell/2$ and $5\ell/2$ are less than $a$. By
	\eqref{pr:volume},
	\[
	N(1-\delta)\,\omega_n\Bigl(\frac{\ell}{2}\Bigr)^n
	\le\sum_{j=1}^N\Vol_gB_g\Bigl(c_j,\frac{\ell}{2}\Bigr)
	\le\Vol_gB_g\Bigl(c,\frac{5\ell}{2}\Bigr)
	\le(1+\delta)\,\omega_n\Bigl(\frac{5\ell}{2}\Bigr)^n .
	\]
	Hence $N\le N_0$. Taking a maximal $\ell$-separated set in an arbitrary subset
	$S\subseteq\overline B_g(c,2\ell)$, we see that $S$ is covered by at most $N_0$
	closed $\ell$-balls with centers in $S$.
	
	For $k\ge1$ put $r_k=\min\{k\ell,r\}$ and let $N_k$
	be the minimal number of closed $\ell$-balls with centers in
	$\overline B_g(z,r_k)$ that cover $\overline B_g(z,r_k)$. Clearly $N_1=1$.
	Let $w\in\overline B_g(z,r_{k+1})$. A minimizing geodesic from $z$ to $w$
	shows that $w$ is at distance at most $\ell$ from a point of
	$\overline B_g(z,r_k)$. Hence $w$ is at distance at most $2\ell$ from one of
	the $N_k$ centers. So the $2\ell$-balls with these centers cover
	$\overline B_g(z,r_{k+1})$. Applying the covering estimate above to the
	intersection of each of them with $\overline B_g(z,r_{k+1})$, we obtain
	$N_{k+1}\le N_0N_k$.
	Therefore
	\[
	N_{\lceil r/\ell\rceil}\le N_0^{\lceil r/\ell\rceil-1}
	\le N_0^{\lceil r/\ell\rceil}.
	\]
	Each closed $\ell$-ball is contained in the open ball of radius $2\ell<a$ with
	the same center. Hence \eqref{pr:volume} gives \eqref{app:packing-vol}.
\end{proof}

\begin{lemma}\label{pr:realization}
	Suppose that pointed proper geodesic spaces $(X_i,d_i,z_i)$ converge in the
	pointed Gromov--Hausdorff sense to a proper geodesic space $(X,d,z)$. Then
	there is a proper metric space $(Z,d_Z)$ which contains isometric copies of
	$X$ and of all the $X_i$, such that:
	\begin{enumerate}
		\item $z_i\to z$ in $Z$;
		\item every point of $X$ is the limit of a sequence $w_i\in X_i$;
		\item every sequence $w_i\in X_i$ with $d_i(z_i,w_i)$ bounded has a
		subsequence converging to a point of $X$.
	\end{enumerate}
	The same conclusion holds for compact metric spaces converging in the
	Gromov--Hausdorff sense. In this case $Z$ is compact and no geodesic
	hypothesis is needed.
\end{lemma}

\begin{proof}
	By the definition of pointed
	Gromov--Hausdorff convergence (see \cite[Sects.~7.3 and~8.1]{BBI}), there
	are $\epsilon_i\downarrow0$, $R_i\uparrow\infty$, and correspondences
	$\mathfrak R_i$ between $\overline B_{d_i}(z_i,R_i)$ and
	$\overline B_d(z,R_i)$ with $(z_i,z)\in\mathfrak R_i$ and distortion at most
	$2\epsilon_i$, that is,
	\begin{equation}\label{app:dis}
		|d_i(u,u')-d(v,v')|\le2\epsilon_i\qquad
		\bigl((u,v),(u',v')\in\mathfrak R_i\bigr).
	\end{equation}
	In the compact case we take correspondences between the whole spaces.
	
	Let $Z$ be the disjoint union of $X$ and
	the $X_i$. On each space we keep its own distance. For $u\in X_i$ and $v\in X$
	we put
	\[
	d_Z(u,v)=d_Z(v,u)=\inf_{(u',v')\in\mathfrak R_i}
	\bigl(d_i(u,u')+\epsilon_i+d(v',v)\bigr),
	\]
	and for $u\in X_i$, $u'\in X_j$, $i\ne j$,
	\[
	d_Z(u,u')=\inf_{v\in X}\bigl(d_Z(u,v)+d_Z(v,u')\bigr).
	\]
	We verify that $d_Z$ restricts to $d_i$ on $X_i$, that is, that a path
	through $X$ does not shorten distances in $X_i$. For $u,\tilde u\in X_i$,
	$v\in X$ and $(u',v'),(\tilde u',\tilde v')\in\mathfrak R_i$, we have by
	\eqref{app:dis}
	\begin{align*}
		&d_i(u,u')+\epsilon_i+d(v',v)+d(v,\tilde v')+\epsilon_i
		+d_i(\tilde u',\tilde u)\\
		&\quad\ge d_i(u,u')+\bigl(d(v',\tilde v')+2\epsilon_i\bigr)
		+d_i(\tilde u',\tilde u)\\
		&\quad\ge d_i(u,u')+d_i(u',\tilde u')+d_i(\tilde u',\tilde u)
		\ge d_i(u,\tilde u).
	\end{align*}
	In the same way, \eqref{app:dis} gives $d(v,\tilde v)\le
	d_Z(v,u)+d_Z(u,\tilde v)$ for $v,\tilde v\in X$ and $u\in X_i$. These
	inequalities are the only nontrivial cases of the triangle inequality on
	$X_i\sqcup X$. The definition for $i\ne j$ is the standard gluing of the
	spaces $X_i\sqcup X$ along the common subspace $X$. Since $d_Z(u,X)\ge
	\epsilon_i>0$ for $u\in X_i$, $d_Z$ is a metric on $Z$. All the inclusions
	are isometric.
	
	Since $(z_i,z)\in\mathfrak R_i$, we have
	$d_Z(z_i,z)\le\epsilon_i\to0$. If $v\in X$, then $d(z,v)\le R_i$ for large
	$i$. Choosing $(w_i,v)\in\mathfrak R_i$ gives $d_Z(w_i,v)=\epsilon_i\to0$.
	This proves (1) and (2). Let $w_i\in X_i$ with $d_i(z_i,w_i)\le C$. For
	large $i$ there is $(w_i,v_i)\in\mathfrak R_i$, and by \eqref{app:dis}
	$d(z,v_i)\le C+2\epsilon_i$. Since $X$ is proper, a subsequence $v_i\to v\in
	X$, and then $d_Z(w_i,v)\le\epsilon_i+d(v_i,v)\to0$. This proves (3). A
	bounded sequence in $Z$ either has infinitely many terms in one space, which
	is proper, or has a subsequence as in (3). Hence $Z$ is proper. In the compact
	case $Z$ is bounded, and therefore compact.
\end{proof}

\subsection{The setting of blow-up sequences}\label{app:setting}

Throughout the rest of the appendix, $G_i:(M_i,g_i)\to\R^{n+p}$ are smooth
isometric immersions of complete connected manifolds without boundary, and
$z_i\in M_i$ with $G_i(z_i)=0$. We write $d_i=d_{g_i}$ and $A_i$, $\Hm_i$ for
the second fundamental form and the mean curvature vector of $G_i$. We fix
$a>0$ and consider two cases.

\begin{itemize}
	\item[\textup{(G)}] \emph{Global hypothesis.} For every $R>0$ and all
	sufficiently large $i$, every radius $0<s<a$ is good for $G_i$ at every
	point of $B_{g_i}(z_i,R)$. In this case we put $Y_i=M_i$ with the distance
	$d_i$.
	\item[\textup{(L)}] \emph{Local hypothesis.} For all sufficiently large $i$,
	every radius $0<s<a$ is good for $G_i$ at every point of
	$B_{g_i}(z_i,4a)$. In this case we put
	$Y_i=\overline B_{g_i}(z_i,2a)$. The distance on $Y_i$ is the restriction
	of $d_i$, not the length distance of $Y_i$.
\end{itemize}
In both cases $\mu_i$ is the Riemannian volume measure of $g_i$ restricted
to $Y_i$.

\begin{lemma}\label{pr:gromov}
	After passing to a subsequence, $(Y_i,d_i,z_i)$ converges to a pointed
	metric space $(X,d,z)$. Under \textup{(G)} the convergence is pointed
	Gromov--Hausdorff and $X$ is proper and geodesic. Under \textup{(L)} the
	convergence is Gromov--Hausdorff and $X$ is compact. By
	Lemma~\ref{pr:realization}, all these spaces are contained in a common proper
	metric space $(Z,d_Z)$.
\end{lemma}

\begin{proof}
	Under \textup{(G)}, fix $R>0$. For large $i$, the hypotheses of
	Lemma~\ref{pr:packing} hold on $B_{g_i}(z_i,R+a/2)$. Under \textup{(L)} we
	take $R=2a$. Then the centers needed in Lemma~\ref{pr:packing} lie in
	$B_{g_i}(z_i,5a/2)\subseteq B_{g_i}(z_i,4a)$. In either case, for every
	$0<\ell<a/8$, $\overline B_{g_i}(z_i,R)$ is covered by at most
	$N_0^{\lceil R/\ell\rceil}$ balls of radius $\ell$. This bound is independent
	of $i$. For a larger scale $\ell$ we use the covering at a scale below $a/8$.
	Hence the balls of each fixed radius are uniformly totally bounded. By
	Gromov's compactness theorem \cite[Sects.~7.4 and~8.1]{BBI}, a subsequence
	converges. Under \textup{(G)} the spaces are complete length spaces, and so
	is the limit. Since the limit is also proper, it is geodesic.
\end{proof}

From now on we work in $Z$. Convergence of points always means convergence
in $Z$. We also put
\[
\Omega=X\quad\text{under \textup{(G)}},\qquad
\Omega=B_d(z,a)\quad\text{under \textup{(L)}}.
\]

\begin{lemma}\label{pr:convergence}
	After passing to a further subsequence, the following hold.
	\begin{enumerate}
		\item The measures $\mu_i$ converge weakly, against $C_c(Z)$, to a Radon
		measure $\mu$ on $Z$ with $\mu(Z\setminus X)=0$.
		\item There is a $1$-Lipschitz map $G:X\to\R^{n+p}$ with $G(z)=0$ and
		$G_i(w_i)\to G(w)$ whenever $w_i\in Y_i$ and $w_i\to w\in X$.
		\item Let $f_i$ be Borel functions on $Y_i$ with $\sup_i\sup|f_i|<\infty$
		that vanish outside $B_{d_i}(z_i,R_0)$ for a fixed $R_0$. Let $f:X\to\R$ be
		continuous, and suppose that $f_i(w_i)\to f(w)$ whenever $w_i\to w\in X$.
		Then
		\[
		\int f_i\dd\mu_i\longrightarrow\int_Xf\dd\mu .
		\]
	\end{enumerate}
\end{lemma}

\begin{proof}
	(1) A compact set $Q\subseteq Z$ lies in some ball $B_Z(z,R)$. So
	$Q\cap Y_i\subseteq B_{d_i}(z_i,R+1)$ for large $i$, and by
	\eqref{app:packing-vol} the masses $\mu_i(Q)$ are bounded. Hence a
	subsequence of $\mu_i$ converges weakly to a Radon measure $\mu$. Let
	$Q\subseteq Z\setminus X$ be compact. Then $Q$ meets only finitely many of the
	$Y_i$. Otherwise, by Lemma~\ref{pr:realization}(3), points of $Q\cap Y_i$
	would accumulate at a point of $X\cap Q$. Thus $\mu(Q)\le\limsup_i\mu_i(Q)=0$.
	By inner regularity, $\mu(Z\setminus X)=0$.
	
	(2) Let $\{p_k\}$ be a countable dense subset of $X$ with $p_1=z$. By
	Lemma~\ref{pr:realization}(2) we may choose $p_{k,i}\in Y_i$ with
	$p_{k,i}\to p_k$, and $p_{1,i}=z_i$. By \eqref{pr:lip},
	$|G_i(p_{k,i})|\le d_i(z_i,p_{k,i})$, which is bounded in $i$. By a diagonal
	argument, we may assume that $G_i(p_{k,i})$ converges, say to $G(p_k)$, for
	every $k$. Then $G(z)=0$, and by \eqref{pr:lip}
	\[
	|G(p_k)-G(p_l)|=\lim_{i\to\infty}|G_i(p_{k,i})-G_i(p_{l,i})|
	\le\lim_{i\to\infty}d_i(p_{k,i},p_{l,i})=d(p_k,p_l).
	\]
	So $G$ extends uniquely to a $1$-Lipschitz map on $X$. If $w_i\to w$, then,
	again by \eqref{pr:lip},
	\[
	|G_i(w_i)-G(w)|\le d_i(w_i,p_{k,i})+|G_i(p_{k,i})-G(p_k)|+d(p_k,w),
	\]
	and hence $\limsup_i|G_i(w_i)-G(w)|\le2d(w,p_k)$. Letting $p_k\to w$ proves
	(2).
	
	(3) By hypothesis $f=0$ outside $\overline B_d(z,R_0)$. By the Tietze
	extension theorem and a cutoff, there is $\hat f\in C_c(Z)$ with $\hat f=f$ on
	$X$ and $\spt\hat f\subseteq Q=\overline B_Z(z,R_0+1)$. For large $i$ the
	functions $f_i$ also vanish outside $Q$. We claim that
	\[
	\sup_{Q\cap Y_i}|f_i-\hat f|\longrightarrow0 .
	\]
	Otherwise there are $c>0$ and, along a subsequence, points $w_i\in Q\cap Y_i$
	with $|f_i(w_i)-\hat f(w_i)|\ge c$. By Lemma~\ref{pr:realization}(3) a further
	subsequence $w_i\to w\in X$. Then $f_i(w_i)\to f(w)$ and
	$\hat f(w_i)\to\hat f(w)=f(w)$, which is a contradiction. Therefore
	\[
	\Bigl|\int f_i\dd\mu_i-\int_Xf\dd\mu\Bigr|
	\le\mu_i(Q)\sup_{Q\cap Y_i}|f_i-\hat f|
	+\Bigl|\int_Z\hat f\dd\mu_i-\int_Z\hat f\dd\mu\Bigr|
	\longrightarrow0 ,
	\]
	where we used (1) and $\mu(Z\setminus X)=0$.
\end{proof}

Let $x\in\Omega$ and $x_i\to x$ with $x_i\in Y_i$. Under \textup{(L)} we have
$d_i(z_i,x_i)<a$ for large $i$. So for $0<\rho\le a$ the ball
$B_{g_i}(x_i,\rho)$ lies in $Y_i$, and every radius $0<s<a$ is good at all
its points. Under \textup{(G)} the same holds, for each fixed $\rho>0$, when
$i$ is large.

\begin{lemma}\label{pr:limit-props}
	\begin{enumerate}
		\item For $u,v\in\Omega$ with $d(u,v)<a$,
		\begin{equation}\label{pr:limit-chord}
			(1-\delta)\,d(u,v)\le|G(u)-G(v)|\le d(u,v).
		\end{equation}
		\item For $x\in\Omega$ and $0<\rho<a$,
		\[
		\mu\bigl(B_d(x,\rho)\bigr)\ge(1-\delta)\,\omega_n\Bigl(\frac\rho4\Bigr)^n>0 .
		\]
		In particular $\Omega\subseteq\spt\mu$.
	\end{enumerate}
\end{lemma}

\begin{proof}
	(1) The upper bound holds because $G$ is $1$-Lipschitz. Take $u_i\to u$ and
	$v_i\to v$. If $0<d(u,v)<a$, then $s_i=d_i(u_i,v_i)\to d(u,v)$, so
	$0<s_i<a$ for large $i$. Then $s_i$ is a good radius at $u_i$, and
	\eqref{pr:chord} gives $|G_i(v_i)-G_i(u_i)|\ge(1-\delta)s_i$. Letting
	$i\to\infty$ and using Lemma~\ref{pr:convergence}(2), we obtain
	\eqref{pr:limit-chord}.
	
	(2) Take $x_i\to x$. For large $i$ we have
	$B_{g_i}(x_i,\rho/4)\subseteq\overline B_Z(x,\rho/2)$. Moreover,
	$\overline B_Z(x,\rho/2)\cap X\subseteq B_d(x,\rho)$. The measure of a compact
	set is upper semicontinuous under weak convergence. Together with
	$\mu(Z\setminus X)=0$ and \eqref{pr:volume}, this gives
	\[
	\mu\bigl(B_d(x,\rho)\bigr)\ge\mu\bigl(\overline B_Z(x,\rho/2)\bigr)
	\ge\limsup_{i\to\infty}\Vol_{g_i}B_{g_i}(x_i,\rho/4)
	\ge(1-\delta)\,\omega_n\Bigl(\frac\rho4\Bigr)^n .
	\]
\end{proof}

\subsection{Planarity and recovery of the metric}\label{app:planarity}

We begin with an identity for the tangent projections. Let
$G:(M,g)\to\R^{n+p}$ be an isometric immersion. Let $P_G(w)$ be the
orthogonal projection onto $dG(T_wM)$, regarded as a symmetric
$(n+p)\times(n+p)$ matrix. Take an orthonormal frame $\{e_\alpha\}$ with
$\nabla e_\alpha=0$ at the point in question, and put $E_\alpha=dG(e_\alpha)$.
Then $P_G=\sum_\alpha E_\alpha\otimes E_\alpha$. By the Gauss formula,
\[
\nabla_XP_G=\sum_{\alpha=1}^n
\bigl(A(X,e_\alpha)\otimes E_\alpha+E_\alpha\otimes A(X,e_\alpha)\bigr).
\]
We use the Hilbert--Schmidt inner product
$\langle u\otimes v,u'\otimes v'\rangle=\langle u,u'\rangle\langle v,v'\rangle$.
Since the $E_\alpha$ are orthonormal and $A(X,e_\alpha)\perp E_\beta$, the two
sums are orthogonal, and each has squared norm $\sum_\alpha|A(X,e_\alpha)|^2$.
Summing over $X$ in an orthonormal frame, we obtain
\begin{equation}\label{app:dP}
	|\nabla P_G|^2=2|A|^2 .
\end{equation}
Hence each matrix entry $q=(P_G)_{kl}$ satisfies
\begin{equation}\label{app:dq}
	|q|\le1,\qquad|\nabla q|\le\sqrt2\,|A| .
\end{equation}

\begin{lemma}\label{pr:planarity}
	Let $G_i:(M_i,g_i)\to\R^{n+p}$ be smooth isometric immersions without
	boundary, and let $B_i\subseteq M_i$ be open sets with compact closure. Let
	$U_1=B_{\mathrm E}(y,r_1)$. Assume that
	\begin{enumerate}
		\item[(a)] $G_i(\partial B_i)\cap U_1=\emptyset$ for all $i$;
		\item[(b)] $\int_{B_i}|A_i|\dd v_{g_i}\to0$;
		\item[(c)] the varifolds $V_i=(G_i)_\#|B_i|\llcorner U_1$ converge to the
		multiplicity-one varifold $|\Gamma|$ of a connected smooth minimal
		submanifold $\Gamma\ni y$, relatively closed in $U_1$.
	\end{enumerate}
	Then $\Gamma=P\cap U_1$ for an affine $n$-plane $P$.
\end{lemma}

\begin{proof}
	Fix $k,l$ and put $q_i=(P_{G_i})_{kl}$. Let $Y\in
	C_c^1(U_1,\R^{n+p})$. By (a), Lemma~\ref{pr:first-var} applies with
	$f=q_i$. By \eqref{app:H-A} and \eqref{app:dq},
	\begin{align*}
		\Bigl|\int_{B_i}q_i\divg_{T_i}Y\dd v_{g_i}\Bigr|
		&=\Bigl|\int_{B_i}\bigl(\langle\nabla q_i,Y^\top\rangle
		+q_i\langle\Hm_i,Y(G_i)\rangle\bigr)\dd v_{g_i}\Bigr|\\
		&\le(\sqrt2+\sqrt n)\,\|Y\|_\infty\int_{B_i}|A_i|\dd v_{g_i}
		\longrightarrow0 ,
	\end{align*}
	where we used (b). The left-hand integral is the integral against $V_i$ of
	the function
	\[
	(\zeta,T)\longmapsto(P_T)_{kl}\tr\bigl(P_TDY(\zeta)\bigr),
	\]
	which is continuous on the Grassmann bundle. By (c), with $q=(P_\Gamma)_{kl}$,
	\[
	\int_\Gamma q\,\divg_\Gamma Y\dd\mathcal H^n=0 .
	\]
	
	Since $\Gamma$ is minimal,
	$\int_\Gamma\divg_\Gamma(qY)\dd\mathcal H^n=0$. So the last identity becomes
	\[
	\int_\Gamma\langle\nabla^\Gamma q,Y\rangle\dd\mathcal H^n=0 .
	\]
	Let $\chi\ge0$ be smooth with compact support in $\Gamma$. We take for $Y$ a
	$C^1_c$ extension to $U_1$ of the tangent field $\chi\nabla^\Gamma q$, and
	obtain
	\[
	\int_\Gamma\chi|\nabla^\Gamma q|^2\dd\mathcal H^n=0 .
	\]
	Since $\chi$ is arbitrary, $\nabla^\Gamma q=0$. Since $\Gamma$ is connected,
	all the entries of $P_\Gamma$ are constant on $\Gamma$.
	
	Let $\zeta\in\Gamma$ and let
	$\sigma$ be a piecewise smooth curve in $\Gamma$ from $y$ to $\zeta$. Then
	$\dot\sigma$ lies in the fixed linear plane $\operatorname{range}P_\Gamma$, so
	\[
	\zeta-y=\int\dot\sigma(t)\dd t\in\operatorname{range}P_\Gamma .
	\]
	Hence $\Gamma$ lies in the affine plane
	$P=y+\operatorname{range}P_\Gamma$. Since $\dim P=\dim\Gamma$, $\Gamma$ is open
	in $P\cap U_1$. By (c) it is also relatively closed. The disk $P\cap U_1$ is
	connected, so $\Gamma=P\cap U_1$.
\end{proof}

\begin{lemma}
	\label{pr:metric-recovery}
	Assume the setting of \S\ref{app:setting}, with the limit
	$(X,d,z,\mu,G)$ of Lemmas~\ref{pr:gromov} and~\ref{pr:convergence}. Let
	$x\in\Omega$, $x_i\to x$ with $x_i\in Y_i$, and $b>0$. Put
	$B_i=B_{g_i}(x_i,b)$, and assume $\overline B_i\subseteq Y_i$. Let
	$U_1=B_{\mathrm E}(y,r_1)$ with $y=G(x)$. Assume that
	\begin{enumerate}
		\item[(a)] $(1-\delta)d_i(u,v)\le|G_i(u)-G_i(v)|$ for $u,v\in\overline B_i$;
		\item[(b)] $\Vol_{g_i}(B_i)\le C_b$ and
		$\int_{B_i}|\Hm_i|\dd v_{g_i}\to0$;
		\item[(c)] $G_i(\partial B_i)\cap U_1=\emptyset$ for all $i$;
		\item[(d)] $V_i=(G_i)_\#|B_i|\llcorner U_1$ converge to $|D|$, where
		$D=P\cap U_1$ is an open disk in an affine $n$-plane $P$.
	\end{enumerate}
	Let $W\subseteq B_d(x,b)$ be open such that $G|_W$ is a homeomorphism onto
	$D$. Then $G|_W$ is an isometry for the restricted distance $d$:
	\[
	d(v,w)=|G(v)-G(w)|\qquad(v,w\in W).
	\]
\end{lemma}

\begin{proof}
	Note that each $w\in W$ is the limit of points $w_i\in Y_i$. Since
	$d_i(x_i,w_i)\to d(x,w)<b$, we have $w_i\in B_i$ for large $i$. Fix $v\in W$
	and $v_i\in B_i$ with $v_i\to v$. Since $G$ is $1$-Lipschitz, it suffices to
	prove
	\begin{equation}\label{app:goal}
		d(v,w)\le|G(v)-G(w)|\qquad(w\in W).
	\end{equation}
	
	Let
	$u_i=d_i(v_i,\cdot)$ on $\overline B_i$. Then $0\le u_i\le2b$, and $u_i$ is
	$1$-Lipschitz for $d_i$. By Rademacher's theorem in local coordinates,
	$|\nabla u_i|\le1$ almost everywhere on $B_i$. Put $L=(1-\delta)^{-1}$. By
	(a), $G_i$ is one-to-one on $\overline B_i$, and
	\[
	|u_i(w)-u_i(w')|\le d_i(w,w')\le L|G_i(w)-G_i(w')|\qquad
	(w,w'\in\overline B_i).
	\]
	So $u_i\circ G_i^{-1}$ is $L$-Lipschitz on $G_i(\overline B_i)$. We extend it to
	$\R^{n+p}$ by
	\[
	\tilde u_i(\zeta)=\inf_{w\in\overline B_i}
	\bigl(u_i(w)+L|\zeta-G_i(w)|\bigr).
	\]
	As an infimum of $L$-Lipschitz functions, $\tilde u_i$ is $L$-Lipschitz. Let
	$w'\in\overline B_i$. Taking $w=w'$ gives $\tilde u_i(G_i(w'))\le u_i(w')$.
	The Lipschitz bound gives $u_i(w')\le u_i(w)+L|G_i(w')-G_i(w)|$ for every
	$w$, hence $\tilde u_i(G_i(w'))\ge u_i(w')$. Thus
	\begin{equation}\label{app:ext}
		\tilde u_i\circ G_i=u_i\quad\text{on }\overline B_i .
	\end{equation}
	Since $\tilde u_i(G_i(x_i))=u_i(x_i)\le2b$ and $G_i(x_i)\to y$, the
	Arzel\`a--Ascoli theorem gives a subsequence along which $\tilde u_i$
	converges locally uniformly to an $L$-Lipschitz function $\tilde u$. For
	$w\in W$ and $w_i\to w$ as above, Lemma~\ref{pr:convergence}(2) and
	\eqref{app:ext} give
	\begin{equation}\label{app:u-limit}
		\tilde u\bigl(G(w)\bigr)=\lim_{i\to\infty}\tilde u_i\bigl(G_i(w_i)\bigr)
		=\lim_{i\to\infty}d_i(v_i,w_i)=d(v,w).
	\end{equation}
	The subsequence may depend on $v$. This does not matter, because $G$ and $d$
	do not change.
	
	Put $u=\tilde u|_D$. Let
	$Y\in C^1_c(D,TP)$. Extend $Y$ to $\hat Y\in C^1_c(U_1,\R^{n+p})$, for
	instance by composing with the orthogonal projection onto $P$ and multiplying
	by a cutoff in the normal directions. By (c), Lemma~\ref{pr:first-var} applies
	with $f=u_i$. Since $|\nabla u_i|\le1$, $|\hat Y^\top|=|P_{T_i}\hat Y|$ and
	$0\le u_i\le2b$, we obtain
	\begin{equation}\label{app:ui-ibp}
		\Bigl|\int_{B_i}u_i\divg_{T_i}\hat Y\dd v_{g_i}\Bigr|
		\le\int_{B_i}|P_{T_i}\hat Y(G_i)|\dd v_{g_i}
		+2b\,\|\hat Y\|_\infty\int_{B_i}|\Hm_i|\dd v_{g_i}.
	\end{equation}
	By \eqref{app:ext}, $u_i=\tilde u_i\circ G_i$ on $B_i$. Replacing it by
	$\tilde u\circ G_i$ changes the left-hand integral by at most
	\[
	n\,C_b\,\|D\hat Y\|_\infty\sup_{\spt\hat Y}|\tilde u_i-\tilde u|
	\longrightarrow0 ,
	\]
	where $\|D\hat Y\|_\infty$ denotes the supremum of the operator norm.
	Both $\tilde u(\zeta)\tr(P_TD\hat Y(\zeta))$ and $|P_T\hat Y(\zeta)|$ are
	continuous and compactly supported on the Grassmann bundle over $U_1$. We let
	$i\to\infty$ in \eqref{app:ui-ibp}, using (b) and (d), and note that
	$P_P\hat Y=Y$ on $D$. This gives
	\[
	\Bigl|\int_Du\,\divg_PY\dd v_P\Bigr|\le\int_D|Y|\dd v_P .
	\]
	Since $u$ is Lipschitz, integration by parts in the plane gives
	\begin{equation}\label{app:weak-grad}
		\Bigl|\int_D\langle\nabla_Pu,Y\rangle\dd v_P\Bigr|\le\int_D|Y|\dd v_P
		\qquad\bigl(Y\in C^1_c(D,TP)\bigr).
	\end{equation}
	
	By approximation in $L^1$,
	\eqref{app:weak-grad} extends to bounded measurable compactly supported
	fields $Y$. Suppose $|\nabla_Pu|>1$ on a set of positive measure. Take $Y$
	equal to $\nabla_Pu/|\nabla_Pu|$ on a compactly contained subset of positive
	measure and zero elsewhere. This contradicts \eqref{app:weak-grad}. Hence
	$|\nabla_Pu|\le1$ almost everywhere on $D$.
	
	Let $\zeta,\zeta'\in D$. The segment $[\zeta,\zeta']$ is a compact subset of
	the open disk $D$. Let $u_\epsilon$ be the convolution of $u$ in the plane
	with a nonnegative smooth mollifier of integral one and support of radius
	$\epsilon$, with $\epsilon$ small. Then $u_\epsilon$ is defined near the
	segment and $|\nabla_Pu_\epsilon|\le1$ there. Therefore
	\[
	|u_\epsilon(\zeta)-u_\epsilon(\zeta')|
	\le|\zeta-\zeta'|\int_0^1
	\bigl|\nabla_Pu_\epsilon\bigl((1-t)\zeta+t\zeta'\bigr)\bigr|\dd t
	\le|\zeta-\zeta'| .
	\]
	Letting $\epsilon\to0$, we get $|u(\zeta)-u(\zeta')|\le|\zeta-\zeta'|$.
	
	Let $w\in W$. Then $G(v),G(w)\in D$. By
	\eqref{app:u-limit}, $u(G(v))=d(v,v)=0$ and $u(G(w))=d(v,w)$. Since $u$ is $1$-Lipschitz on $D$,
	\[
	d(v,w)=u\bigl(G(w)\bigr)-u\bigl(G(v)\bigr)\le|G(w)-G(v)| .
	\]
	This is \eqref{app:goal}.
\end{proof}

\subsection{The flat-limit lemma}\label{app:flat}

\begin{lemma}\label{pr:flat-limit}
	Assume the setting of \S\ref{app:setting}, and let $(X,d,z,\mu,G)$ be the
	limit given by Lemmas~\ref{pr:gromov} and~\ref{pr:convergence}.
	\begin{enumerate}
		\item \emph{Global assertion.} Assume \textup{(G)} and
		\[
		\int_{B_{g_i}(z_i,R)}|A_i|^n\dd v_{g_i}\longrightarrow0
		\qquad\text{for every }R>0 .
		\]
		Then $G$ is an isometry of $(X,d)$ onto a linear $n$-plane $P$,
		$G_\#\mu=\mathcal H^n\llcorner P$, and for every $R>0$,
		\begin{equation}\label{pr:uniform}
			\sup_{u,v\in\overline B_{g_i}(z_i,R)}
			\bigl(d_i(u,v)-|G_i(u)-G_i(v)|\bigr)\longrightarrow0 .
		\end{equation}
		\item \emph{Local assertion.} Assume \textup{(L)} and
		$\int_{B_{g_i}(z_i,4a)}|A_i|^n\dd v_{g_i}\to0$. Then $z$ has an open
		neighborhood $W\subseteq X$ such that $G|_W$ is an isometry, for the
		restricted distance $d$, onto an open disk in an affine $n$-plane.
	\end{enumerate}
\end{lemma}

\begin{proof}
	We first construct an isometric chart near an arbitrary point $x\in\Omega$
	under either hypothesis. Under \textup{(L)}, taking $x=z$ gives the local
	assertion. Under \textup{(G)}, we then prove the global assertion.
	
	Let
	$x\in\Omega$ and $x_i\to x$. Choose $0<b<a/8$ with
	$\overline B_d(x,2b)\subseteq\Omega$, and put
	\[
	B_i=B_{g_i}(x_i,b),\qquad y=G(x),\qquad y_i=G_i(x_i),\qquad
	U=B_{\mathrm E}\bigl(y,(1-\delta)b/2\bigr).
	\]
	By the remark before Lemma~\ref{pr:limit-props}, for large $i$ every radius
	$0<s<a$ is good at every point of $\overline B_i$, and under \textup{(L)}
	$\overline B_i\subseteq Y_i$. In particular,
	\begin{equation}\label{app:Cb}
		\Vol_{g_i}B_i\le C_b=(1+\delta)\,\omega_nb^n .
	\end{equation}
	Under \textup{(G)} the balls $B_i$ lie in $B_{g_i}(z_i,R)$ for a fixed
	$R>d(z,x)+b$ and large $i$. Under \textup{(L)}, $B_i\subseteq
	B_{g_i}(z_i,4a)$. In either case the curvature hypothesis gives
	$\int_{B_i}|A_i|^n\dd v_{g_i}\to0$. By H\"older's inequality and
	\eqref{app:Cb},
	\begin{equation}\label{app:L1}
		\int_{B_i}|A_i|\dd v_{g_i}\le C_b^{1-1/n}
		\Bigl(\int_{B_i}|A_i|^n\dd v_{g_i}\Bigr)^{1/n}\longrightarrow0 .
	\end{equation}
	For $u,v\in\overline B_i$ we have $d_i(u,v)\le2b<a$, so $d_i(u,v)$ is a good
	radius at $u$. By \eqref{pr:chord} and \eqref{pr:lip},
	\begin{equation}\label{app:bilip}
		(1-\delta)\,d_i(u,v)\le|G_i(u)-G_i(v)|\le d_i(u,v)
		\qquad(u,v\in\overline B_i).
	\end{equation}
	In particular, $G_i$ is a bi-Lipschitz homeomorphism of $\overline B_i$ onto
	its image, and a smooth embedding on $B_i$.
	
	Let $w\in\overline B_i$ with $G_i(w)\in U$. By \eqref{app:bilip},
	\[
	(1-\delta)\,d_i(x_i,w)\le|G_i(w)-y_i|<\frac{(1-\delta)b}{2}+|y_i-y| .
	\]
	Since $y_i\to y$ by Lemma~\ref{pr:convergence}(2), we have for large $i$
	\begin{equation}\label{pr:collar}
		G_i^{-1}(U)\cap\overline B_i\subseteq B_{g_i}(x_i,3b/4).
	\end{equation}
	In particular $G_i(\partial B_i)\cap U=\emptyset$, so
	Lemma~\ref{pr:first-var} applies to $B_i$ and $U$. Let
	$V_i=(G_i)_\#|B_i|\llcorner U$. Since $G_i|_{B_i}$ is an embedding, this is
	an integral varifold of multiplicity one. By \eqref{app:first-var}, \eqref{app:Cb} and \eqref{app:L1},
	\[
	\|V_i\|(U)\le C_b,\qquad
	\|\delta V_i\|(U)\le\sqrt n\int_{B_i}|A_i|\dd v_{g_i}\longrightarrow0 .
	\]
	By Theorem~\ref{thm:allard-compact}, after passing to a subsequence, $V_i$
	converges in $U$ to an integral varifold $V$. For every
	$Y\in C^1_c(U,\R^{n+p})$,
	\[
	|\delta V(Y)|=\lim_{i\to\infty}|\delta V_i(Y)|
	\le\|Y\|_\infty\lim_{i\to\infty}\|\delta V_i\|(U)=0 .
	\]
	Thus $V$ is stationary.
	
	We show
	that
	\begin{equation}\label{pr:weight}
		\|V\|=G_\#\bigl(\mu\llcorner B_d(x,b)\bigr)\llcorner U .
	\end{equation}
	Let $\varphi\in C_c(U)$, extended by zero. Choose a continuous
	$\eta:[0,\infty)\to[0,1]$ with $\eta=1$ on $[0,3b/4]$ and $\eta=0$ on
	$[b,\infty)$. By \eqref{pr:collar}, $\varphi(G_i(w))=0$ whenever
	$w\in\overline B_i$ and $d_i(x_i,w)>3b/4$. Hence, by \eqref{app:push},
	\[
	\int_U\varphi\dd\|V_i\|
	=\int_{B_i}\varphi\bigl(G_i(w)\bigr)\dd v_{g_i}(w)
	=\int\eta\bigl(d_i(x_i,w)\bigr)\varphi\bigl(G_i(w)\bigr)\dd\mu_i(w).
	\]
	The integrands on the right vanish outside a fixed bounded neighborhood of
	$z_i$. If $w_i\to w$, they converge to $\eta(d(x,w))\varphi(G(w))$, by
	$d_i(x_i,w_i)=d_Z(x_i,w_i)\to d(x,w)$ and Lemma~\ref{pr:convergence}(2). By
	Lemma~\ref{pr:convergence}(3),
	\[
	\int_U\varphi\dd\|V_i\|\longrightarrow
	\int_X\eta\bigl(d(x,w)\bigr)\varphi\bigl(G(w)\bigr)\dd\mu(w).
	\]
	Now let $w\in B_d(x,b)$ with $G(w)\in U$. By \eqref{pr:limit-chord},
	\begin{equation}\label{app:half}
		d(x,w)\le\frac{|G(w)-y|}{1-\delta}<\frac b2 ,
	\end{equation}
	so $\eta(d(x,w))=1$. Since $\eta(d(x,w))=0$ for $d(x,w)\ge b$, the last
	integral equals $\int_{B_d(x,b)}\varphi(G(w))\dd\mu(w)$. This proves
	\eqref{pr:weight}.
	
	Next we show that
	\begin{equation}\label{pr:support}
		\spt\|V\|\cap U=G\bigl(B_d(x,b)\bigr)\cap U .
	\end{equation}
	By \eqref{app:half}, $G(B_d(x,b))\cap U=G(\overline B_d(x,b/2))\cap U$. This
	set is relatively closed in $U$, since $\overline B_d(x,b/2)$ is compact. So
	by \eqref{pr:weight}, $\spt\|V\|\cap U$ is contained in it. Conversely, let
	$w\in B_d(x,b)$ with $G(w)\in U$, and let $O\ni G(w)$ be open in $U$. Then
	$G^{-1}(O)\cap B_d(x,b)$ contains a ball about $w$. By
	Lemma~\ref{pr:limit-props}(2) this ball has positive $\mu$-measure, so
	$\|V\|(O)>0$. In particular $y\in\spt\|V\|$.
	
	Let
	$0<r<(1-\delta)b/2$ and put $\rho_i=(r+|y_i-y|)/(1-\delta)$. If $w\in B_i$
	and $G_i(w)\in B_{\mathrm E}(y,r)$, then by \eqref{app:bilip}
	\[
	(1-\delta)\,d_i(x_i,w)\le|G_i(w)-y_i|<r+|y_i-y| ,
	\]
	that is, $d_i(x_i,w)<\rho_i$. Since $\rho_i\to r/(1-\delta)<a$, the radius
	$\rho_i$ is good at $x_i$ for large $i$. By \eqref{pr:volume},
	\[
	\|V_i\|\bigl(B_{\mathrm E}(y,r)\bigr)\le\Vol_{g_i}B_{g_i}(x_i,\rho_i)
	\le(1+\delta)\,\omega_n\rho_i^n .
	\]
	The measure of an open ball is lower semicontinuous under weak convergence.
	Hence
	\begin{equation}\label{app:mass-ratio}
		\|V\|\bigl(B_{\mathrm E}(y,r)\bigr)
		\le\liminf_{i\to\infty}\|V_i\|\bigl(B_{\mathrm E}(y,r)\bigr)
		\le C_\delta\,\omega_nr^n,\qquad C_\delta=(1+\delta)(1-\delta)^{-n}.
	\end{equation}
	By \eqref{pr:delta}, $C_\delta<1+\varepsilon_A$. By
	Theorem~\ref{thm:allard-reg}, $\spt\|V\|$ is a $C^{1,\beta}$ graph near $y$.
	
	The multiplicity is one near $y$. Choose $0<\vartheta<1$ with
	$C_\delta(1-\vartheta)^{-n}<2$; this is possible since $C_\delta<2$. For
	$\zeta\in B_{\mathrm E}(y,\vartheta r)$ we have
	$B_{\mathrm E}(\zeta,(1-\vartheta)r)\subseteq B_{\mathrm E}(y,r)$. The
	monotonicity formula and \eqref{app:mass-ratio} give
	\[
	\Theta^n(\|V\|,\zeta)
	\le\frac{\|V\|\bigl(B_{\mathrm E}(\zeta,(1-\vartheta)r)\bigr)}
	{\omega_n\bigl((1-\vartheta)r\bigr)^n}
	\le C_\delta(1-\vartheta)^{-n}<2 .
	\]
	Since $V$ is integral, its density is $1$ at $\|V\|$-almost every point of
	$\spt\|V\|\cap B_{\mathrm E}(y,\vartheta r)$. Hence, near $y$, $V$ is the
	multiplicity-one varifold of a $C^{1,\beta}$ graph. By stationarity the graph
	is a weak solution of the minimal surface system. By elliptic regularity it
	is smooth.
	
	Write the graph near $y$ over its
	tangent plane at $y$ as $v\mapsto y+v+f(v)$, with $f(0)=0$ and $Df(0)=0$. For
	every unit vector $\theta$ in the tangent plane,
	\[
	\frac{\dd}{\dd t}\bigl(t^2+|f(t\theta)|^2\bigr)
	=2t+2\bigl\langle f(t\theta),Df(t\theta)\theta\bigr\rangle
	=2t+o(t)>0
	\]
	uniformly in $\theta$, for small $t>0$. Hence the intersection of the graph
	with a small ball $B_{\mathrm E}(y,r_1)$ corresponds to a star-shaped domain
	in the tangent plane. Fix such $r_1$ so small that
	$U_1=B_{\mathrm E}(y,r_1)\Subset U$ and $V$ is the multiplicity-one
	varifold of a smooth graph in $U_1$.
	Then $\Gamma=\spt\|V\|\cap U_1$ is a connected smooth minimal submanifold
	through $y$, relatively closed in $U_1$, and $V\llcorner U_1=|\Gamma|$. By
	\eqref{pr:collar}, $G_i(\partial B_i)\cap U_1=\emptyset$. By \eqref{app:L1},
	$\int_{B_i}|A_i|\dd v_{g_i}\to0$. Moreover,
	$(G_i)_\#|B_i|\llcorner U_1=V_i\llcorner U_1\to|\Gamma|$. Thus
	Lemma~\ref{pr:planarity} gives an affine $n$-plane $P$ with
	\begin{equation}\label{app:disk}
		V\llcorner U_1=|D|,\qquad D=P\cap U_1 .
	\end{equation}
	
	Put
	\[
	W=B_d(x,b)\cap G^{-1}(U_1).
	\]
	This is an open neighborhood of $x$, since $G(x)=y\in U_1$. By
	\eqref{pr:support} and \eqref{app:disk}, $G(W)=D$. For $v,w\in W$ we have
	$d(v,w)<2b<a$. So, by \eqref{pr:limit-chord}, $G|_W$ is a bi-Lipschitz
	homeomorphism onto $D$. By \eqref{pr:weight} and \eqref{app:disk},
	\begin{equation}\label{app:chart-measure}
		(G|_W)_\#(\mu\llcorner W)=\mathcal H^n\llcorner D .
	\end{equation}
	The hypotheses of Lemma~\ref{pr:metric-recovery} hold. Indeed, (a) follows
	from \eqref{app:bilip}, (b) from \eqref{app:Cb}, \eqref{app:L1} and
	\eqref{app:H-A}, (c) from \eqref{pr:collar}, and (d) from \eqref{app:disk}.
	Hence
	\[
	d(v,w)=|G(v)-G(w)|\qquad(v,w\in W).
	\]
	Under \textup{(L)}, with $x=z$, this proves the local assertion.
	
	Under \textup{(G)}, $\Omega=X$, and the preceding argument applies at every
	$x\in X$. This gives a
	neighborhood $W_x$ and a plane $P_x$ with $G(W_x)$ an open disk in $P_x$. The
	subsequences used for the varifolds may depend on $x$, but $X$, $G$ and $\mu$
	do not change. Suppose that $W_x\cap W_{x'}\ne\emptyset$. Since $G|_{W_x}$ and
	$G|_{W_{x'}}$ are homeomorphisms onto open disks,
	$G(W_x\cap W_{x'})$ is a nonempty open subset of both $P_x$ and $P_{x'}$.
	Hence $P_x=P_{x'}$. Thus $x\mapsto P_x$ is locally constant. Since $X$ is
	connected, it is constant, equal to a plane $P$ with $G(X)\subseteq P$. Since
	$0=G(z)\in P$, $P$ is a linear plane.
	
	Let $\sigma:[0,l]\to X$ be a unit-speed
	minimizing geodesic, which exists because $X$ is geodesic. On every
	sufficiently small subinterval, $\sigma$ stays in one of the sets $W_x$.
	Since $G|_{W_x}$ is an isometry, $|G(\sigma(t))-G(\sigma(t'))|=|t-t'|$ there. For $t<t'<t''$ in such
	a subinterval this gives equality in the triangle inequality,
	\[
	|G(\sigma(t''))-G(\sigma(t))|
	=|G(\sigma(t'))-G(\sigma(t))|+|G(\sigma(t''))-G(\sigma(t'))| .
	\]
	Hence $G\circ\sigma$ is a unit-speed straight line on each such subinterval.
	These lines have the same direction on overlapping subintervals. Hence
	\[
	\bigl|G(\sigma(l))-G(\sigma(0))\bigr|=l=d\bigl(\sigma(l),\sigma(0)\bigr).
	\]
	Since any two points of $X$ are joined by such a $\sigma$, $G$ is an
	isometry.
	
	Since each $G(W_x)$ is an open disk in $P$, $G(X)=\bigcup_xG(W_x)$ is open
	in $P$. It is also closed. Indeed,
	let $G(w_j)\to\xi\in P$. Then $d(w_j,w_k)=|G(w_j)-G(w_k)|$, so $\{w_j\}$ is a
	Cauchy sequence. Since $X$ is complete, $w_j\to w$ with $G(w)=\xi$. Hence
	$G(X)=P$. Since $G$ is injective, $G^{-1}(G(W_x))=W_x$, and by
	\eqref{app:chart-measure}
	\[
	(G_\#\mu)\llcorner G(W_x)=G_\#(\mu\llcorner W_x)
	=\mathcal H^n\llcorner G(W_x).
	\]
	The open disks $G(W_x)$ cover $P$. Hence $G_\#\mu=\mathcal H^n\llcorner P$.
	
	Suppose \eqref{pr:uniform} fails for some $R>0$. Then there are $\epsilon>0$
	and, along a subsequence, points $u_i,v_i\in\overline B_{g_i}(z_i,R)$ with
	\[
	d_i(u_i,v_i)-|G_i(u_i)-G_i(v_i)|\ge\epsilon .
	\]
	By Lemma~\ref{pr:realization}(3) we may assume $u_i\to u$ and $v_i\to v$ in
	$X$. By Lemma~\ref{pr:convergence}(2) and $d_i(u_i,v_i)\to d(u,v)$, we get
	$d(u,v)-|G(u)-G(v)|\ge\epsilon$. This contradicts the fact that $G$ is an isometry.
\end{proof}

\section*{Acknowledgments}
The author thank Prof. Xingwang Xu for introducing the total curvature problem several years ago. Special thanks to Prof. Hongyu Wang and Prof. Peng Lu for their continual support.

\section*{Disclosure on AI assistance}
The principal mathematical ideas were formulated by the author. AI-assisted tools helped discussions on varifolds, bring references of Langer~\cite{Langer}
and Breuning~\cite{Breuning} and explanations, constructions of examples in Theorem \ref{thm:prescribed}  and they were used to help check selected computations of the manuscript. The author verified and completed all mathematical arguments and takes full responsibility for the content.

\end{document}